\documentclass[10pt,letterpaper,leqno]{amsart}
\usepackage[OT1]{fontenc}
\usepackage{amsmath,amssymb,mathtools,needspace}
\usepackage[expansion=false]{microtype}
\usepackage{tikz}
\usepackage[unicode,bookmarksnumbered]{hyperref}

\calclayout
\numberwithin{equation}{section}

\newtheorem{theorem}{Theorem}[section]
\newtheorem{proposition}[theorem]{Proposition}
\newtheorem{lemma}[theorem]{Lemma}
\newtheorem{definition}[theorem]{Definition}

\newcommand{\R}{\mathbb R}
\newcommand{\eps}{\varepsilon}
\newcommand{\dd}{\,d}
\newcommand{\D}{\mathcal D}
\newcommand{\C}{\mathcal C}
\newcommand{\E}{\mathbb E}
\newcommand{\Z}{\mathbb Z}
\DeclareMathOperator{\rank}{rank}
\DeclareMathOperator{\dist}{dist}
\DeclareMathOperator{\RapDec}{RapDec}
\DeclareMathOperator{\supp}{supp}

\hypersetup{
  pdftitle={Sharp Fourier decay of fractal measures on space curves in R\unichar{7496}},
  pdfauthor={Yingyu Zhao and Yunhao Zhao}
}

\title[Fourier decay on space curves]{Sharp Fourier decay of fractal measures\\ on space curves in $\R^d$}
\date{}
\author{Yingyu Zhao}
\address{Yingyu Zhao, Qiuzhen College, Tsinghua University, Beijing, China}
\email{zhao-yy25@mails.tsinghua.edu.cn}
\author{Yunhao Zhao}
\address{Yunhao Zhao, School of Advanced Interdisciplinary Sciences, University of Chinese Academy of Sciences, Beijing, China}
\email{zhaoyunhao23@mails.ucas.ac.cn}

\makeatletter
\newenvironment{sfdovpanel}
  {\par\addvspace{6pt plus 1pt minus 1pt}\noindent
   \begin{minipage}{\linewidth}\def\@captype{figure}\setlength{\abovecaptionskip}{4pt}\setlength{\belowcaptionskip}{0pt}}
  {\end{minipage}\par\addvspace{6pt plus 1pt minus 1pt}}
\makeatother

\newcommand{\slicegeometry}{%
\begin{tikzpicture}[x=1pt,y=1pt,>=stealth,font=\small,inner sep=1.6pt,
                     line join=round,line cap=round]
 \begin{scope}
  \clip (0,0) rectangle (112,112);
  \fill[black!12] (0,82)--(112,26)--(112,30)--(0,86)--cycle;
  \draw[line width=.85pt] (0,84)--(112,28);
  \foreach \a in {11,19,43,48,56,66,89,95}{
   \draw[thin] (\a,{84-.5*\a})--++(63,94.5);
   \draw[thin] (\a,{84-.5*\a})--++(-63,-94.5);
   \fill (\a,{84-.5*\a}) circle (1.5pt);
  }
 \end{scope}
 \draw[line width=.75pt] (0,0) rectangle (112,112);
 \draw[line width=.95pt] (40,40) rectangle (72,72);
 \draw[->] (-5,-5)--(-5,111) node[above]{$x_1$};
 \draw[->] (-5,-5)--(112,-5) node[right]{$x_2$};
 \node[above] at (56,114) {fixed $z$};
 \draw[thin, densely dashed] (72,40)--(207,0) (72,72)--(207,112);
 \draw[->] (124,56)--node[above] {enlarge} (195,56);
 \node[below] at (159.5,54) {$\rho$-square};
 \begin{scope}[xshift=207pt]
  \begin{scope}
   \clip (0,0) rectangle (112,112);
   \foreach \a in {10.5,28,56,91}{
    \draw[thin] (\a,{84-.5*\a})--++(80,120);
    \draw[thin] (\a,{84-.5*\a})--++(-80,-120);
   }
   \fill[black!12,opacity=.8] (0,77)--(112,21)--(112,35)--(0,91)--cycle;
   \draw[line width=.8pt] (0,84)--(112,28);
   \foreach \a in {10.5,28,56,91}{
    \draw[fill=white,line width=.65pt] ({\a-3.5},{80.5-.5*\a}) rectangle ++(7,7);
    \fill (\a,{84-.5*\a}) circle (1.45pt);
   }
  \end{scope}
  \draw[line width=.75pt] (0,0) rectangle (112,112);
  \draw[<->] (0,-6)--node[below]{$\rho$}(112,-6);
  \draw[thin] (112,28)--(126,21) node[right]{$\ell_T$};
  \draw[thin] (59.5,59.5)--(86,70)--(120,70) node[right]{$r$-square};
  \node[above] at (56,114){$T\in\mathcal T_1$ fixed};
 \end{scope}
\end{tikzpicture}
}

\begin{document}
\setlength{\abovedisplayskip}{7pt plus 2pt minus 2pt}
\setlength{\belowdisplayskip}{7pt plus 2pt minus 2pt}
\setlength{\abovedisplayshortskip}{3pt plus 2pt}
\setlength{\belowdisplayshortskip}{5pt plus 2pt minus 1pt}
\raggedbottom
\begin{abstract}
We determine the optimal mean square decay of Fourier transforms of fractal measures along dilates of nondegenerate $C^d$ curves in $\R^d$. For measures of finite $\alpha$-energy we close the gap in the bounds of Choi, Ham and Lee~\cite{CHL} at nonintegral $\alpha$. In the plane, we remove the $R^\eps$ loss in Wolff's estimate~\cite{Wol} for circular averages when $1<\alpha<2$. We identify the sharp logarithmic factors in both the Frostman and energy estimates and characterize when each bound can be attained at every scale by a fixed measure. We also prove sharp bounds for weighted $L^2$ extension and conical averages under weaker rank assumptions. When $1\leqslant\alpha<d-1$, slicing and projection reduce the problem to a third moment estimate for translates of a cone in $\R^3$. For $d-1\leqslant\alpha<d$, we combine a wave packet decomposition with Ren and Wang's planar Furstenberg set estimate to obtain a power saving in the weighted bilinear estimate for separated arcs.
\end{abstract}

\maketitle

\section{Introduction}

\subsection{Fourier decay on space curves}

Mean square decay of Fourier transforms along spheres plays a central role in Mattila's approach to Falconer's distance set problem~\cite{Mat}. In the plane, Wolff~\cite{Wol} established the decay rate $R^{-\alpha/2+\eps}$ for circular averages under the assumption of finite $\alpha$-energy for $1<\alpha<2$. Erdo\u{g}an and Oberlin~\cite[Theorem~1.1]{EO} obtained the same rate for averages over a class of $C^2$ plane curves, including arcs of the parabola, under the~$\alpha$-Frostman~hypothesis.

We study averages of $|\widehat\mu|^2$ along dilates of a regular curve $\gamma\colon[0,1]\to\R^d$, $d\geqslant2$. For a finite complex Borel measure $\mu$ on $\R^d$, we write $\|\mu\|=|\mu|(\R^d)$ for its total variation norm and define its Fourier transform by
\[
 \widehat\mu(\xi)=\int_{\R^d}e^{-2\pi i x\cdot\xi}\dd\mu(x).
\]

\begin{definition}\label{def:frostman}
Let $0<\alpha\leqslant d$. We call a finite complex Borel measure $\mu$ on $\R^d$ an \emph{$\alpha$-Frostman measure} if
\[
 c_\alpha(\mu)=\sup_{x\in\R^d,\,r>0}
 \frac{|\mu|(B(x,r))}{r^\alpha}<\infty .
\]
A nonzero positive $\alpha$-Frostman measure $\mu$ is called \emph{$\alpha$-Ahlfors regular} if there is $c>0$ such that
\[
 \mu(B(x,r))\geqslant cr^\alpha
 \quad\text{for all }x\in\supp\mu,\quad 0<r\leqslant1.
\]
If $0<\alpha<d$, we define its \emph{$\alpha$-energy} by
\[
 I_\alpha(\mu)=\iint |x-y|^{-\alpha}\dd\mu(x)\dd\mu(y).
\]
\end{definition}

\begin{definition}\label{def:decay}
Let $0<\alpha\leqslant d$. We denote by $\beta_F(\alpha,\gamma)$ the supremum of all $\beta'$ for which
\begin{equation}\label{eq:F-decay}
 \int_0^1|\widehat\mu(R\gamma(\xi))|^2\dd\xi
 \lesssim_{\alpha,\beta',\gamma}
 R^{-\beta'}c_\alpha(\mu)\|\mu\|
\end{equation}
holds uniformly for $R\geqslant2$ and all finite complex Borel measures $\mu$ supported in $B^d(0,1)$. If $0<\alpha<d$, we define $\beta_E(\alpha,\gamma)$ to be the corresponding supremum for the estimate
\begin{equation}\label{eq:E-decay}
 \int_0^1|\widehat\mu(R\gamma(\xi))|^2\dd\xi
 \lesssim_{\alpha,\beta',\gamma}
 R^{-\beta'}I_\alpha(|\mu|).
\end{equation}
\end{definition}

The bounds of Choi, Ham and Lee~\cite{CHL} leave open the determination of $\beta_E(\alpha,\gamma)$ for nondegenerate curves and nonintegral $\alpha\in(1,d-1)$. We resolve this question and obtain sharp estimates under both hypotheses for the full range of $\alpha$. Let
\[
 \mathcal F_d=\left\{m+\frac1{d-m}:m=0,\ldots,d-2\right\}.
\]
We write
\begin{equation*}
 L_{d,\alpha}^F(R)=
 \begin{cases}
  \log(2R) & \alpha\in\mathcal F_d,\\
  1 & \text{otherwise},
 \end{cases}
 \quad
 L_\alpha^E(R)=
 \begin{cases}
  1/\log(2R) & \alpha\in\mathbb N,\\
  1 & \text{otherwise}.
 \end{cases}
\end{equation*}

\begin{theorem}\label{thm:main}
Let $\gamma\in C^d([0,1],\R^d)$ satisfy $\det(\gamma',\ldots,\gamma^{(d)})\ne0$ on $[0,1]$.
\begin{enumerate}
\item The decay exponents are given by
\[
 \beta_F(\alpha,\gamma)=\beta_E(\alpha,\gamma)=
 \begin{cases}
  \min\{\alpha,1/d\} & 0<\alpha\leqslant1,\\[2pt]
  \displaystyle\min\left\{\frac{\alpha-m+1}{d-m+1},\frac1{d-m}\right\}
       & m<\alpha\leqslant m+1,\\[5pt]
  (\alpha-d+2)/2 & d-1<\alpha<d,
 \end{cases}
\]
where $m$ ranges over the integers $1,\ldots,d-2$. Also, $\beta_F(d,\gamma)=1$.

\item Every finite complex measure $\mu$ supported in $B^d(0,1)$ satisfies the following estimates for $R\geqslant2$,
\begin{align}
 \int_0^1|\widehat\mu(R\gamma(\xi))|^2\dd\xi
 &\lesssim_{\alpha,\gamma}
 R^{-\beta_F(\alpha,\gamma)}L_{d,\alpha}^F(R)
 c_\alpha(\mu)\|\mu\|,\quad
 0<\alpha\leqslant d,\label{main}\\
 \int_0^1|\widehat\mu(R\gamma(\xi))|^2\dd\xi
 &\lesssim_{\alpha,\gamma}
 R^{-\beta_E(\alpha,\gamma)}L_\alpha^E(R)
 I_\alpha(|\mu|),\quad
 0<\alpha<d.\label{energy}
\end{align}
\end{enumerate}
\end{theorem}

When $\gamma$ is a nondegenerate $C^{d+1}$ curve and $1\leqslant m\leqslant d-2$, the results of Choi, Ham and Lee~\cite[Theorem~1.1, Proposition~4.1]{CHL} give, for $0<\theta<1$,
\[
 \max\left\{\frac{\theta}{d-m},
 \frac{1+\theta}{(d-m)(1+\theta)+1}\right\}
 \leqslant\beta_E(m+\theta,\gamma)
 \leqslant\min\left\{\frac{1+\theta}{d-m+1},\frac1{d-m}\right\}.
\]
The same bounds hold for $\beta_F$ by the weighted estimates in \cite[Theorem~1.2]{CHL} and the examples in Section~\ref{sec:sharp}. Theorem~\ref{thm:main} attains the upper bound for both exponents. When $0<\alpha\leqslant1$, the optimal power in \eqref{energy} follows from Erdo\u{g}an~\cite[Theorem~1]{Erd} and Choi, Ham and Lee~\cite[Proposition~4.1]{CHL}. At $\alpha=1$ we obtain an additional logarithmic gain.

When $d\geqslant3$ and $d-1\leqslant\alpha<d$, the results of Choi, Ham and Lee~\cite[Theorem~1.1, Lemma~3.1 and Theorem~3.2]{CHL} give both estimates up to a factor of $R^\eps$ for nondegenerate $C^{d+1}$ curves. We remove this loss and obtain a further logarithmic gain in \eqref{energy} at $\alpha=d-1$. The case $\alpha=d$ of \eqref{main} follows from Plancherel's theorem.

As Choi, Ham and Lee observed in \cite[Section~6]{CHL}, their bilinear argument uses only the linear independence of $\gamma'$ and $\gamma''$. The next theorem shows how many derivatives suffice in each range of $\alpha$.

\needspace{10\baselineskip}
\begin{theorem}\label{thm:other}
Let $2\leqslant r<d$, $q=d-r$, and let $\gamma\in C^r([0,1],\R^d)$ satisfy $\rank(\gamma',\ldots,\gamma^{(r)})=r$ on $[0,1]$.
\begin{enumerate}
\item The conclusions of Theorem~\ref{thm:main} remain valid for $\alpha\geqslant q+1/r$.

\item When $0<\alpha<q+1/r$, every finite complex measure $\mu$ supported in $B^d(0,1)$ satisfies the following estimate for $R\geqslant2$,
\[
 \int_0^1|\widehat\mu(R\gamma(\xi))|^2\dd\xi
 \lesssim_{\alpha,\gamma}
 R^{-\max\{\alpha-q,0\}}
 \min\left\{c_\alpha(\mu)\|\mu\|,
 \frac{I_\alpha(|\mu|)}{(\log(2R))^{\mathbf1_{\{\alpha=q\}}}}\right\}.
\]
\end{enumerate}
\end{theorem}

We obtain \eqref{main} by duality from the following weighted $L^2$ estimate for the extension operator
\[
 E_R f(x)=\int_0^1 e^{2\pi i R x\cdot\gamma(\xi)} f(\xi)\dd\xi.
\]
A suitable choice of weight gives \eqref{energy} directly from \eqref{extension} except at the indices in $\mathcal F_d\cup\{1,\ldots,d-1\}$, where this argument loses a logarithm.

\begin{theorem}\label{thm:weighted}
Let $0<\alpha\leqslant d$ and let $\nu$ be a positive $\alpha$-Frostman measure supported in $B^d(0,1)$. The following estimates hold for all $f\in L^2([0,1])$ and $R\geqslant2$.
\begin{enumerate}
\item If $\gamma$ is as in Theorem~\ref{thm:main}, then
\begin{equation}\label{extension}
 \int |E_R f|^2\dd\nu
 \lesssim_{\alpha,\gamma}
 R^{-\beta_F(\alpha,\gamma)}L_{d,\alpha}^F(R)c_\alpha(\nu)\|f\|_2^2.
\end{equation}
\item If $\gamma$ is as in Theorem~\ref{thm:other}, then \eqref{extension} holds for $\alpha\geqslant q+1/r$. When $0<\alpha<q+1/r$, we have
\[
 \int |E_R f|^2\dd\nu
 \lesssim_{\alpha,\gamma} R^{-\max\{\alpha-q,0\}}c_\alpha(\nu)\|f\|_2^2.
\]
\end{enumerate}
\end{theorem}

In particular, nonvanishing curvature suffices in \eqref{main}--\eqref{extension} for $\alpha\geqslant d-3/2$. In the plane we obtain $R^{-\alpha/2}$ for every $C^2$ curve of nonvanishing curvature and $1\leqslant\alpha\leqslant2$.

\subsection{Conical averages}

For $1<\alpha<2$, Erdo\u{g}an~\cite[Theorem~4]{Erd} obtained decay $R^{-\alpha/2+\eps}$ on the circular cone for positive measures of finite $\alpha$-energy. D.~Oberlin and R.~Oberlin~\cite[Theorem~1.3]{OO} obtained the same rate for positive $\alpha$-Frostman measures on cones generated by $(1,t,f(t))$ with $|f'|,|f''|\sim1$. Theorem~\ref{thm:radial} removes both $R^\eps$ losses and gives sharp bounds in higher dimensions. At $\alpha=1,2$, the energy estimate on the circular cone gives the stronger decay rate $R^{-\alpha/2}/\log(2R)$.

For $0<\alpha\leqslant d$, let $\beta_d(\alpha)$ be the value of $\beta_F(\alpha,\gamma)$ given by Theorem~\ref{thm:main}\textup{(i)}. For convenience, we extend this definition to $\alpha>d$ by setting
\[
 \beta_d(\alpha)=\alpha-d+1.
\]

\begin{theorem}\label{thm:radial}
Let $d\geqslant3$, $0<\alpha\leqslant d$ and let $\eta\in C^{d-1}([0,1],\R^d)$ satisfy $\det(\eta,\eta',\ldots,\eta^{(d-1)})\ne0$ on $[0,1]$. Then every finite complex measure $\mu$ supported in $B^d(0,1)$ satisfies
\begin{equation}\label{radial}
 \int_1^2\int_0^1|\widehat\mu(Rs\eta(t))|^2\dd t\dd s
 \lesssim_{\alpha,\eta} R^{-\beta_{d-1}(\alpha)}
 \min\{L_{d-1,\alpha}^F(R)c_\alpha(\mu)\|\mu\|,L_\alpha^E(R)I_\alpha(|\mu|)\}
\end{equation}
for all $R\geqslant2$, with only the Frostman bound at $\alpha=d$.

More generally, let $2\leqslant r<d$, $q=d-r$ and suppose that $\eta\in C^{r-1}([0,1],\R^d)$ satisfies $\rank(\eta,\ldots,\eta^{(r-1)})=r$ on $[0,1]$. For $r\geqslant3$, \eqref{radial} holds when $\alpha\geqslant q+1/(r-1)$. For $0<\alpha<q+1/(r-1)$ we have
\begin{equation}\label{radial-low}
 \int_1^2\int_0^1|\widehat\mu(Rs\eta(t))|^2\dd t\dd s
 \lesssim_{\alpha,\eta} R^{-\max\{\alpha-q,0\}}
 \min\left\{c_\alpha(\mu)\|\mu\|,
 \frac{I_\alpha(|\mu|)}
 {(\log(2R))^{\mathbf1_{\{\alpha=q\}}}}\right\}.
\end{equation}
If $r=2$, then \eqref{radial-low} holds for $0<\alpha\leqslant d$, again with only the Frostman bound at $\alpha=d$.
\end{theorem}

All the Frostman bounds hold in weighted $L^2$ form. In particular, under the determinant hypothesis, for $\nu$ as in Theorem~\ref{thm:weighted} and $g\in L^2(d\nu)$,
\begin{equation}\label{coneweighted}
 \int_1^2\int_0^1|\widehat{g\nu}(Rs\eta(t))|^2\dd t\dd s
 \lesssim_{\alpha,\eta}R^{-\beta_{d-1}(\alpha)}L_{d-1,\alpha}^F(R)
 c_\alpha(\nu)\|g\|_{L^2(d\nu)}^2 .
\end{equation}

The next theorem characterizes when averaging over radii in $[R,2R]$ improves \eqref{main}. Write
\[
 V_j(t)=\operatorname{span}\{\gamma'(t),\ldots,\gamma^{(j)}(t)\},
 \quad V_0(t)=\{0\}.
\]

\begin{theorem}\label{thm:fixed}
Let $\gamma$ be as in Theorem~\ref{thm:main} and $0<\alpha\leqslant d$. The estimate
\begin{equation}\label{radialgain}
 \int_1^2\int_0^1|\widehat\mu(Rs\gamma(t))|^2\dd t\dd s
 =o\big(R^{-\beta_d(\alpha)}L_{d,\alpha}^F(R)\big)
 \quad\text{as }R\to\infty
\end{equation}
holds for every fixed $\alpha$-Frostman measure $\mu$ supported in $B^d(0,1)$ if and only if
\begin{equation}\label{position}
 \alpha\geqslant1/d\quad\text{and}\quad
 \gamma(t)\notin V_{d-\lceil\alpha\rceil}(t)
 \quad\text{for every }t\in[0,1].
\end{equation}
If \eqref{position} holds, there exists $\kappa>0$ such that for all $R\geqslant2$ and all $\mu$ as above,
\[
 \int_1^2\int_0^1|\widehat\mu(Rs\gamma(t))|^2\dd t\dd s
 \lesssim_{\alpha,\gamma}
 R^{-\beta_d(\alpha)}c_\alpha(\mu)\|\mu\|
 \begin{cases}
  1&\alpha\in\mathcal F_d,\\
  R^{-\kappa}&\alpha\notin\mathcal F_d.
 \end{cases}
\]
Under the hypotheses of Theorem~\ref{thm:other}, the same conclusions hold for $q+1/r<\alpha\leqslant d$, and also at $\alpha=q+1/r$ if $\gamma\in C^{r,\eps}$ for some $\eps>0$.
\end{theorem}

\subsection{Sharpness}

Section~\ref{sec:sharp} gives matching lower bounds for \eqref{main}--\eqref{radial}, including the logarithmic factors. Under the weaker rank hypotheses, the examples are $(t,\ldots,t^r,0,\ldots,0)$ and the cone generated by $(1,t,\ldots,t^{r-1},0,\ldots,0)$.

A fixed $\alpha$-Ahlfors regular probability measure attains the bound in Theorem~\ref{thm:weighted}\textup{(i)} at every scale. The same holds for the Frostman bound in \eqref{radial} if $\alpha<d$, and for \eqref{main} precisely when \eqref{position} fails (Proposition~\ref{prop:fixedmeasure}). At $\alpha=q+1/r$ in Theorem~\ref{thm:other}, the $C^{r,\eps}$ hypothesis is essential here. For $C^r$ curves the optimal lower bound at all large radii may involve $(\log R)^\tau$ in place of $\log R$ for any $0<\tau<1$ (Proposition~\ref{prop:intermediate}).

For the energy bound, let $\gamma$ be as in Theorem~\ref{thm:main} and write $0<\alpha=m+\theta<d$ with $m=\lfloor\alpha\rfloor$. By Proposition~\ref{prop:fixedenergy},
\[
 \int_0^1|\widehat\mu(R\gamma(t))|^2\dd t
 =o\big(R^{-\beta_d(\alpha)}L_\alpha^E(R)\big)
\]
for every fixed $\mu$ supported in $B^d(0,1)$ with $I_\alpha(|\mu|)<\infty$ if and only if $(d-m)\theta<1$. Otherwise a fixed probability measure of finite $\alpha$-energy attains \eqref{energy} along an unbounded sequence of radii. Attainment at every scale is possible precisely when $\gamma(t_0)\in V_{d-m-1}(t_0)$ for some $t_0$. Proposition~\ref{prop:fixedconeenergy} treats cones.

\subsection{Outline of the proof}\label{sec:outline}

Consider the moment curve $\Gamma(t)=(t,t^2,\ldots,t^d)$ and let $\alpha=m+\theta$, $1\leqslant m\leqslant d-2$, $0\leqslant\theta\leqslant1$. Write $k=d-m$. Let $\mu$ be a constant multiple of $(m+1)$-dimensional Lebesgue measure on the box
\[
 \{0\}^{k-1}\times[0,h]\times[0,1]^m,\quad
 R^{-1/(k+1)}\leqslant h\leqslant1,
\]
normalized by $c_\alpha(\mu)=1$. Then $\|\mu\|\sim h^\theta$. On $0\leqslant t\leqslant c(Rh)^{-1/k}$ the phase is $O(Rht^k+Rt^{k+1})=O(c^k)$. Thus
\[
 \frac1{\|\mu\|}\int_0^1|\widehat\mu(R\Gamma(t))|^2\dd t
 \gtrsim (Rh)^{-1/k}h^\theta=R^{-1/k}h^{\theta-1/k}.
\]
The extreme widths give the two powers in Theorem~\ref{thm:main}. The same factor $R^{-1/k}h^{\theta-1/k}$ will occur in the upper bound.

First take $m=1$, so $d=k+1$. Expanding the square on a short arc with smooth cutoff $\chi$ gives the kernel
\[
 K_1(Rv)=\int e^{-2\pi iR v\cdot\Gamma(t)}\chi(t)\dd t,\quad v=x-y .
\]
At each $t$ the first $k$ phase derivatives vanish simultaneously on the line $\R b(t)$, where $b(t)$ is the normal to $\Gamma'(t),\ldots,\Gamma^{(k)}(t)$ normalized by $b_{k+1}(t)=1$. If $|v|\sim1$, $R^{-1/(k+1)}\leqslant h\ll1$ and $|K_1(Rv)|\gg(Rh)^{-1/k}$, then by van der Corput's lemma there is a $t$ for which
\[
 |v\cdot\Gamma^{(k)}(t)|\leqslant h,\quad
 |v\cdot\Gamma^{(j)}(t)|\leqslant h^2\quad(1\leqslant j<k).
\]
Moving $t$ by $O(h)$ makes the first quantity zero and changes the lower derivatives by $O(h^2)$. Hence $v$ lies within $O(h^2)$ of a generator. For the quartic moment curve, taking $t_*=-v_3/(4v_4)$ gives
\[
 v=v_4(-4t_*^3,6t_*^2,-4t_*,1)+O(h^2).
\]
Eliminating $t_*$ yields $|8v_2v_4-3v_3^2|\lesssim h^2$, so the last three coordinates lie within $O(h^2)$ of a curved cone in $\R^3$.

Let $\mu$ be a positive measure in the unit ball with $c_\alpha(\mu)=1$, $1\leqslant\alpha\leqslant2$. A tube of radius $h$ about a generator has mass $O(h^{\alpha-1})$. A cone with a fixed vertex can carry all of $\mu$, yet the tube bound holds on average over vertices. In $\R^3$, let $\C_{1,h}$ be the $h^2$-neighborhood of the cone on $|v|\sim1$. For $F_{1,h}(x)=\mu(x-\C_{1,h})$ we prove
\[
 \|F_{1,h}\|_{L^3(d\mu)}\lesssim h^{\alpha-1}\|\mu\|^{1/3}.
\]
The third moment counts triples near a common translate of the cone. Three points on distinct generators determine the vertex up to bounded multiplicity. For a circular cone this is the geometry of three tangent circles~\cite{Mar,Sch,OV,Ort}. As the generators approach one another, the pairwise differences lie near the same cone at a larger relative width, allowing induction on $h$ (Section~\ref{sec:three}).

For $m>1$ the first $k$ derivatives have an $m$-dimensional normal space. Affine sections of codimension $m-1$ reduce it to a line. We then average over projections to $\R^3$, since a fixed projection can destroy the Frostman bound even in the quartic example.

Let $\sigma=\mu_{A,z}$ be a section of a smooth positive measure $\mu$, with slope $A$ and intercept $z$, and let $a=\alpha-(m-1)=1+\theta$. For the exceptional directions $\mathcal N_h$ of the projected curve defined by the derivative bounds above, Section~\ref{sec:slicing} gives
\[
 (\sigma\times\sigma)\{x-y\in\mathcal N_h\}
 \lesssim h^{a-1}\sum_{i\in\Z}2^{-|i|/10}\int
 \frac{\sigma(B(x,2^ih))}{(2^ih)^a}\dd\sigma(x).
\]
Averaging over sections replaces $\sigma,a$ in the sum by $\mu,\alpha$, leaving $h^{a-1}=h^\theta$ unchanged. For the kernel $K_1$ of the projected curve in Section~\ref{sec:decay} and $R^{-1}\leqslant u\lesssim1$, we obtain
\begin{align*}
 &\E_A\int_{\R^{m-1}}\iint_{u/2<|x-y|\leqslant u}
   |K_1(R(x-y))|\dd\mu_{A,z}(x)\dd\mu_{A,z}(y)\dd z\\
 &\qquad\lesssim u^{1+\theta}(Ru)^{-1/k}
 \sum_{(Ru)^{-1/(k+1)}\leqslant h\leqslant1}
 h^{\theta-1/k}
 \sum_{i\in\Z}2^{-|i|/10}\int
 \frac{\mu(B(x,2^iuh))}{(2^iuh)^\alpha}\dd\mu(x).
\end{align*}
Bounding the inner sum by $O(c_\alpha(\mu)\|\mu\|)$ costs a logarithm when $\theta=1/k$. The energy estimate avoids this loss since, uniformly in $i,u$,
\[
 \sum_{h\in2^\Z}\int\frac{\mu(B(x,2^iuh))}{(2^iuh)^\alpha}\dd\mu(x)
 \sim I_\alpha(\mu).
\]
For integer $1\leqslant\alpha\leqslant d-2$, take $m=\alpha$ and $\theta=0$. Then $a=1$ and the weight $h^{-1/k}$ favors the smallest width. At unit separation, nesting of the exceptional sets lets us average over larger widths to gain a factor $1/\log R$. On the cone at $\alpha=d-1$, the gain comes from \eqref{radialshell} with $a=2$ and the energy in a thin box.

For curves with $d-1\leqslant\alpha<d$, ordinary stationary points limit absolute kernel bounds to $R^{-1/2}$. We decompose $|E_R f|^2$ by parameter separation $h$. With $s=\beta_d(\alpha)=(\alpha-d+2)/2$, Plancherel on planar sections gives the same bound at each separation,
\[
 h^{\alpha-d+2}(Rh^2)^{-s}=R^{-s},
 \quad R^{-1/2}\leqslant h\leqslant1.
\]
To sum in $h$ it suffices to gain any power of $(Rh^2)^{-1}$.

Suppose two separated arcs nearly saturate the rescaled Plancherel bound. At scale $r=R^{-1/2}$ the wave packets lie near hyperplanes $x\cdot\gamma'(\xi)=p$ which cut each horizontal plane in two transverse families of strips. By a refined sixth moment estimate, a fraction $\approx r^s$ of each family must meet each relevant $r$-cube. Let $\mathcal Q$ be the collection of these cubes. Of the $O(r^{2-d})$ horizontal layers, choose one with the most cubes and project their centers to a set $\mathcal P$ in the plane. By the Frostman bound,
\[
 \#\mathcal P\gtrsim r^{d-2}\#\mathcal Q
 \gtrapprox r^{d-2-\alpha}=r^{-2s}.
\]
Transversality gives the reverse inequality.

On many strips the marked points have dimension $s$ at scale $r$. If the line family also has dimension $s$, the planar Furstenberg estimate only recovers the same lower bound. A short arc estimate lets us discard concentrations in line space and retain a family of dimension $t>s$. Ren and Wang's bound~\cite{RW} now gives
\[
 r^{-2s}r^{-(t-s)/2}=r^{-s-(s+t)/2}
 \lessapprox\#\mathcal P\lessapprox r^{-2s},
\]
a contradiction. Sections~\ref{sec:reduction} and~\ref{sec:gain} give the details.

\subsection{Notation}
We write $A\lesssim B$ if $A\leqslant CB$ and $A\lessapprox B$ if $A\lesssim_\eps R^\eps B$ for every $\eps>0$. The reverse inequalities are denoted by $\gtrsim$ and $\gtrapprox$, and the corresponding two-sided bounds by $\sim$ and $\approx$. We write $A\ll B$, or equivalently $B\gg A$, if $A\leqslant cB$ for a sufficiently small constant $c>0$. Implicit constants may depend on the dimension, $\alpha$, the curves, the cutoffs and fixed support bounds. Subscripts indicate additional dependence. We write $\RapDec(R)$ for $O_N(R^{-N})$ for every $N>0$. Unless specified otherwise, sums over scales are dyadic. We allow equality in $\subset$. A dyadic cube $B$ is half-open with center $q_B$ and side $\ell(B)$. We denote by $|X|_r$ the least number of $r$-balls covering $X$.

\begingroup
\setlength{\abovedisplayskip}{5.5pt plus 2pt minus 2pt}
\setlength{\belowdisplayskip}{5.5pt plus 2pt minus 2pt}

\section{A third moment for translates of a cone}\label{sec:three}

We use a third moment estimate in $\R^3$ to prove \eqref{energyshell}. The weight there depends on the separation $u$ and angular width $h$ through their product $uh$.

\subsection{Intersections of three cones}
Let $I$ be an open interval, $J\subset I$ a compact subinterval and $\Phi\in C^2(I)$ a function with $\Phi''\sim1$. When $v_3\ne0$ and $v_2/v_3\in I$, write $p(v)=v_2/v_3$ and define
\[
 H(v)=v_1-v_3\Phi(p(v)).
\]
Choose $0<h_*\ll1$ so that the closed $2h_*$-neighborhood of $J$ lies in $I$. For $u>0$ and $0<h<h_*$ let
\begin{equation}\label{def:cone}
 \mathcal C_{u,h}=\{v:u/2\leqslant |v|\leqslant u,\ v_3\ne0,\
 \dist(p(v),J)\leqslant h,\ |H(v)|\leqslant uh^2\}.
\end{equation}
This set is symmetric, with $|v_3|\sim u$ since $p(v)$ and $\Phi(p(v))$ are bounded. For $h\geqslant h_*$ let $\mathcal C_{u,h}$ be the full annulus $u/2\leqslant|v|\leqslant u$.

Fix $y_1,y_2,y_3\in\R^3$ and consider the map
\[
 \Psi(x)=(H(x-y_i))_{i=1}^3.
\]
Let $p_i(x)=p(x-y_i)$. The $i$th row of $D\Psi(x)$ is $N(p_i(x))$, where $N(p)=(1,-\Phi'(p),p\Phi'(p)-\Phi(p))$. Order the slopes $p_i=p_i(x)$ so that $p_1\leqslant p_2\leqslant p_3$. Subtracting consecutive rows and using $N'(p)=\Phi''(p)(0,-1,p)$ gives
\begin{equation}\label{normals}
 |\det D\Psi(x)|
 =\int_{p_1}^{p_2}\int_{p_2}^{p_3}
 (t-s)\Phi''(s)\Phi''(t)\dd t\dd s
 \sim\prod_{i<j}|p_i-p_j|.
\end{equation}

\begin{lemma}\label{lem:multiplicity}
For each $w\in\R^3$, the equation $\Psi(x)=w$ has at most $24$ solutions with $\det D\Psi(x)\ne0$.
\end{lemma}

\begin{proof}
Replacing $y_i$ by $y_i+w_i(1,0,0)$ reduces the equation to
\[
 x-y_i=a_i(\Phi(p_i),p_i,1),\quad i=1,2,3,
\]
where $a_i=x_3-(y_i)_3$. As $x_3$ varies, the $a_i$ have at most four sign patterns. By \eqref{normals}, the $p_i$ are distinct at nonsingular solutions. Suppose two such solutions $x,\widetilde x$ have the same signs and ordering of slopes. Then
\[
 v=\widetilde x-x=\widetilde a_i(\Phi(\widetilde p_i),\widetilde p_i,1)
                   -a_i(\Phi(p_i),p_i,1),\quad i=1,2,3.
\]
Write $m_i=\min\{p_i,\widetilde p_i\}$, $M_i=\max\{p_i,\widetilde p_i\}$ and let $L_i$ be the secant of $\Phi$ at $m_i,M_i$ (the tangent if $m_i=M_i$). For $i<j$ we have $m_i<m_j$ and $M_i<M_j$, so strict convexity gives
\[
 L_j(m_i)<\Phi(m_i)=L_i(m_i),\quad
 L_i(M_j)<\Phi(M_j)=L_j(M_j).
\]
Thus the two secants meet strictly between $m_i$ and $M_j$.

If $v_3\ne0$, all three secants pass through $(v_2/v_3,v_1/v_3)$. But $a_i\widetilde a_i>0$ and
\[
 a_i(p_i-v_2/v_3)=\widetilde a_i(\widetilde p_i-v_2/v_3).
\]
Thus $v_2/v_3$ lies outside the interior of each $[m_i,M_i]$. Two of these intervals lie on the same side of $v_2/v_3$, contradicting $m_i<v_2/v_3<M_j$ for their indices $i<j$. If $v_3=0$ and $v_2\ne0$, the secants are parallel with slope $v_1/v_2$, again impossible. Hence $v_3=v_2=0$, which forces $p_i=\widetilde p_i$ and $v_1=0$. There are at most~$4\cdot3!=24$~solutions.
\end{proof}

\begin{lemma}\label{lem:three}
Let $0<h<h_*$ and $C_0h\leqslant\varphi\leqslant\theta$, where $C_0$ is sufficiently large. Let $U$ be the set of $x\in\bigcap_{i=1}^3(y_i+\mathcal C_{1,h})$ such that
\[
 \theta\leqslant\max_{i<j}|p_i(x)-p_j(x)|<2\theta,\quad
 \varphi\leqslant\min_{i<j}|p_i(x)-p_j(x)|<2\varphi .
\]
Then $|U|_{h^2/\theta}\lesssim\varphi^{-1}$.
\end{lemma}

\begin{proof}
Let $\rho=h^2/\theta$ and take a maximal $\rho$-separated set $Z\subset U$. At each $x\in Z$ center a box $P_x$ of dimensions $c\rho\times c\rho\times ch^2$ with third axis parallel to $N(p_1(x))$. Since $\theta\lesssim1$, the boxes are disjoint for sufficiently small $c$.

If $z\in P_x$, Taylor's formula and $|N(p_i(x))-N(p_1(x))|\lesssim\theta$ give
\[
 |H(z-y_i)|\lesssim h^2+\theta\rho+\rho^2\lesssim h^2 .
\]
At least two of the gaps at $x$ are $\geqslant\theta/2$. Since $|p_i(z)-p_i(x)|\lesssim\rho\leqslant C_0^{-2}\varphi$, \eqref{normals} gives $|\det D\Psi(z)|\gtrsim\theta^2\varphi$ throughout $P_x$. The area formula and Lemma~\ref{lem:multiplicity} therefore give
\[
 \#Z\,h^2\rho^2\theta^2\varphi
 \lesssim \sum_{x\in Z}\int_{P_x}|\det D\Psi(z)|\dd z
 \leqslant24\,|[-Ch^2,Ch^2]^3|.
\]
Since $\rho\theta=h^2$, we get $|U|_\rho\leqslant\#Z\lesssim\varphi^{-1}$.
\end{proof}

\subsection{The third moment}
For a finite positive measure $\nu$, write $F_{u,h}(x)=\nu(x-\mathcal C_{u,h})$. At distance $u$, generators with slopes in an interval of length $h$ lie in a tube of radius $O(uh)$. To allow weaker growth bounds away from this scale, we assume
\begin{equation}\label{growth}
 \nu(B(x,r))\leqslant C_\nu r^\alpha
 \left(\frac{r}{uh}+\frac{uh}r\right)^\delta,\quad x\in\R^3,\ r>0.
\end{equation}
For $\alpha=2$ we also exploit the $O(uh^2)$ thickness normal to the tangent plane.

\needspace{9\baselineskip}
\begin{lemma}\label{lem:cone}
Let $1\leqslant\alpha\leqslant2$ and $0\leqslant\delta<\min\{1/2,(3-\alpha)/3\}$. If $u>0$, $0<h\leqslant1$ and $\nu$ satisfies \eqref{growth}, then
\begin{equation}\label{third}
 \|F_{u,h}\|_{L^3(d\nu)}
 \lesssim_{\alpha,\delta} C_\nu u^\alpha h^{\alpha-1}\|\nu\|^{1/3}.
\end{equation}
The same estimate holds if we assume only that every box $P$ of dimensions $a\times a\times ab$, with $a>0$ and $0<b\leqslant1$, satisfies
\begin{equation*}\tag{B}\label{boxgrowth}
 \nu(P)\leqslant C_\nu a^\alpha
 \left(\frac{a}{uh}+\frac{uh}{a}+\frac{b}{h}\right)^\delta .
\end{equation*}
\end{lemma}

\begin{proof}
It suffices to assume \eqref{boxgrowth}, since \eqref{growth} implies it by enclosing $P$ in a ball. We induct on the angular width using the following inclusion. Suppose $v_i,v_j\in\mathcal C_{1,h}$, $h<h_*$, and $|p_i-p_j|\leqslant2\theta$, where $p_i=p(v_i)$, $p_j=p(v_j)$ and $\theta\geqslant h$. If $u/2\leqslant|v_i-v_j|\leqslant u\leqslant2$, then for $C$ sufficiently large,
\begin{equation}\label{paircone}
 v_i-v_j\in\mathcal C_{u,C\theta/u}.
\end{equation}
It suffices to consider $C\theta/u<h_*$. Write $a_i=(v_i)_3$. Since $u\lesssim|a_i-a_j|+\theta$, we have $|a_i-a_j|\sim u$. The identity
\[
 p(v_i-v_j)=p_i+\frac{a_j(p_i-p_j)}{a_i-a_j}
\]
then gives $\dist(p(v_i-v_j),J)\lesssim\theta/u$. The constant and linear terms in the Taylor expansion of $\Phi$ at $p_i$ cancel, giving
\[
 |H(v_i-v_j)|\lesssim h^2+\theta^2+u(\theta/u)^2\lesssim\theta^2/u .
\]

Fix $0<h_0<h_*$ and let $A\geqslant1$ be the least constant in \eqref{third} for all $u>0$, $h_0\leqslant h\leqslant1$ and $\nu$ satisfying \eqref{boxgrowth}. Taking $a=2u$, $b=1$ gives $F_{u,h}\lesssim C_\nu u^\alpha h^{-\delta}$, so $A$ is finite and \eqref{third} holds uniformly for $h\geqslant h_*$. For $h_0\leqslant h<h_*$ we normalize $u=C_\nu=1$ by replacing $\nu$ with $C_\nu^{-1}u^{-\alpha}\nu(u\,\cdot)$.

Expand $\int F_{1,h}^3\dd\nu$ over triples $y_i\in x-\mathcal C_{1,h}$ and write $p_i=p(x-y_i)$. By symmetry we may assume that $|p_1-p_2|$ is the smallest gap. If $|p_1-p_2|\leqslant2C_0h$, then $v=x-y_2$ lies within $O(h)$ of the line $\R(\Phi(p_1),p_1,1)$ and satisfies
\[
 |v\cdot N(p_1)|\leqslant |H(v)|+O(|p_2-p_1|^2)\lesssim h^2 .
\]
For fixed $x,y_1$ we can thus cover the possible $y_2$ by $O(h^{-1})$ boxes of dimensions $h\times h\times h^2$. By \eqref{boxgrowth} and H\"older's inequality,
\begin{align*}
 &\int\iiint_{\substack{y_1,y_2,y_3\in x-\C_{1,h}\\ |p_1-p_2|\leqslant2C_0h}}
 \dd\nu(y_1)\dd\nu(y_2)\dd\nu(y_3)\dd\nu(x)\\
 &\quad\lesssim h^{\alpha-1}\int F_{1,h}^2\dd\nu
 \leqslant h^{\alpha-1}\|\nu\|^{1/3}\|F_{1,h}\|_{L^3(d\nu)}^2
 \leqslant A^2h^{3(\alpha-1)}\|\nu\|.
\end{align*}

Group the other triples by the dyadic sizes $\varphi,\theta$ of the smallest and largest gaps, with $\varphi\geqslant C_0h$. Restrict $U=U(y_1,y_2,y_3)$ in Lemma~\ref{lem:three} to points where $|p_1-p_2|$ is minimal. The lemma covers $U$ by $O(\varphi^{-1})$ balls of radius $\rho=h^2/\theta$. In each ball, Taylor expansion of $H(x-y_1)$ at a point of $U$ confines $U$ to a slab of thickness $O(h^2)$ since $|\nabla H|\geqslant1$ and $\rho^2\lesssim h^2$. By \eqref{boxgrowth} with $a\sim\rho$ and $b\sim\min\{\theta,1\}$,
\[
 \nu(U)\lesssim\varphi^{-1}(h^2/\theta)^\alpha(\theta/h)^\delta .
\]

Fix $y_1$. On $u/2<|y_2-y_1|\leqslant u$, \eqref{paircone} gives $y_2\in y_1-\mathcal C_{u,h'}$ with $h'=\min\{1,C\varphi/u\}\geqslant h$. Since $u\leqslant2$ and $\varphi\geqslant C_0h$,
\[
 \frac ah+\frac ha+\frac bh
 \lesssim\frac{\varphi}{uh}
 \left(\frac a{uh'}+\frac{uh'}a+\frac b{h'}\right).
\]
Thus at width $h'$ and separation $u$, \eqref{boxgrowth} holds with constant $O((\varphi/(uh))^\delta)$. By the definition of $A$,
\begin{align*}
 \left\|\sum_{u\leqslant2} F_{u,h'}\right\|_{L^3(d\nu)}
 &\lesssim A\|\nu\|^{1/3}
 \sum_{u\leqslant2}(\varphi/(uh))^\delta u^\alpha(h')^{\alpha-1}\\
 &\lesssim A\|\nu\|^{1/3}
 (\varphi/h)^\delta\varphi^{\alpha-1}\sum_{u\leqslant2}u^{1-\delta}
 \lesssim A\|\nu\|^{1/3}(\varphi/h)^\delta\varphi^{\alpha-1}.
\end{align*}
For $y_3$ we have the same estimate with $\theta$ in place of $\varphi$. The bound for $\nu(U)$ and H\"older's inequality in $y_1$ now give
\begin{align*}
 \iiint\nu(U(y_1,y_2,y_3))\dd\nu(y_1)\dd\nu(y_2)\dd\nu(y_3)&\lesssim
 \frac{1}{\varphi}\left(\frac{h^2}{\theta}\right)^\alpha
 \left(\frac{\theta}{h}\right)^\delta A^2\|\nu\|
 \left(\frac{\varphi\theta}{h^2}\right)^\delta(\varphi\theta)^{\alpha-1}\\
 &= A^2\|\nu\|h^{2\alpha-3\delta}
 \varphi^{\alpha-2+\delta}\theta^{-1+2\delta}.
\end{align*}
Since $2\delta<1$ and $\alpha+3\delta<3$,
\[
 h^{2\alpha-3\delta}\sum_{\varphi\gtrsim h}
 \varphi^{\alpha-2+\delta}\sum_{\theta\geqslant\varphi}\theta^{-1+2\delta}
 \lesssim_\delta h^{2\alpha-3\delta}\sum_{\varphi\gtrsim h}
 \varphi^{\alpha-3+3\delta}\lesssim_{\alpha,\delta}h^{3(\alpha-1)}.
\]
Combining the two cases yields
\[
 \int F_{1,h}^3\dd\nu\lesssim_{\alpha,\delta} A^2h^{3(\alpha-1)}\|\nu\|.
\]
Hence $A^3\lesssim_{\alpha,\delta}A^2$ uniformly in $h_0$.
\end{proof}

\subsection{From the third moment to the energy estimate}
Under either hypothesis of Lemma~\ref{lem:cone}, $f,g\in L^2(d\nu)$ satisfy
\begin{equation}\label{shellop}
 \iint_{x-y\in\mathcal C_{u,h}}|f(x)g(y)|\dd\nu(x)\dd\nu(y)
 \lesssim_{\alpha,\delta} C_\nu u^\alpha h^{\alpha-1}
 \|f\|_{L^2(d\nu)}\|g\|_{L^2(d\nu)} .
\end{equation}
For Borel sets $E,G$, apply H\"older's inequality on the set of smaller $\nu$-measure and \eqref{third} to $\nu|_{E\cup G}$. By symmetry,
\[
 \int_E\int_G\mathbf1_{\C_{u,h}}(x-y)\dd\nu(y)\dd\nu(x)
 \lesssim C_\nu u^\alpha h^{\alpha-1}
 \min\{\nu(E)^{2/3}\nu(G)^{1/3},\nu(E)^{1/3}\nu(G)^{2/3}\}.
\]
Restricted weak type interpolation between $3/2$ and $3$ gives \eqref{shellop}.

To sum over $h$, we use a density at scale $uh$ in place of the growth constant. Let $1\leqslant\alpha\leqslant2$ and let $\nu\ne0$ be a compactly supported positive measure with $\min\{c_\alpha(\nu),I_\alpha(\nu)\}<\infty$. Fix $\delta>0$ as in Lemma~\ref{lem:cone}. For $l>0$ define
\begin{equation}\label{density}
 D_l(x)=\sum_{j\in\mathbb Z}2^{-\delta|j|}
 \frac{\nu(B(x,2^jl))}{(2^jl)^\alpha}.
\end{equation}
Then $D_l\lesssim_\delta c_\alpha(\nu)$. Since $h\mapsto2^jh$ permutes $2^{\mathbb Z}$, we have for every $u>0$
\begin{equation}\label{densitysum}
 \sum_{h\in 2^{\mathbb Z}}\int D_{uh}\dd\nu
 \lesssim_\delta\iint\sum_{uh\geqslant|x-y|}(uh)^{-\alpha}\dd\nu(x)\dd\nu(y)
 \lesssim_{\alpha,\delta} I_\alpha(\nu).
\end{equation}

Fix $u>0$ and $0<h\leqslant1$. The density $D_{uh}$ is finite $\nu$-almost everywhere and bounded below by a positive constant on $\supp\nu$ by compactness. Let $\dd\sigma=D_{uh}^{-1}\dd\nu$. Given $B(x,r)$, choose $j$ so that $2r\leqslant2^juh<4r$. Then $B(x,r)\subset B(y,2^juh)$ for $y\in B(x,r)$, so
\[
 D_{uh}(y)\gtrsim\left(\frac{r}{uh}+\frac{uh}r\right)^{-\delta}
 \frac{\nu(B(x,r))}{r^\alpha}.
\]
Integrating the reciprocal over $B(x,r)$ gives \eqref{growth} for $\sigma$ with $C_\sigma\lesssim1$. Applying \eqref{shellop} to $fD_{uh}$ in both factors, with $\dd\nu=D_{uh}\dd\sigma$, yields
\begin{equation}\label{energyshell}
 \iint_{x-y\in\mathcal C_{u,h}}|f(x)f(y)|\dd\nu(x)\dd\nu(y)
 \lesssim_{\alpha,\delta} u^\alpha h^{\alpha-1}\int |f|^2D_{uh}\dd\nu .
\end{equation}

At the endpoints we gain a logarithm for compactly supported $\mu$ of finite $\alpha$-energy,
\begin{equation}\label{intshell}
 (|\mu|\times|\mu|)\{x-y\in\mathcal C_{u,h}\}
 \lesssim \frac{u^\alpha h^{\alpha-1}}{\log(2/h)}I_\alpha(|\mu|),
 \quad \alpha=1,2 .
\end{equation}
For $\alpha=1$ and $h'\geqslant h$, we have $\mathcal C_{u,h}\subset\mathcal C_{u,h'}$. Summing \eqref{energyshell} with $\nu=|\mu|$, $f=1$ and using \eqref{densitysum} gives
\[
 \log(2/h)\,(|\mu|\times|\mu|)\{x-y\in\mathcal C_{u,h}\}
 \lesssim u\sum_{h\leqslant h'\leqslant1}\int D_{uh'}\dd|\mu|
 \lesssim u I_1(|\mu|).
\]

The proof for $\alpha=2$ uses a change of weight to estimate the mass of thin boxes. For $0<\alpha<3$ and $0<I_\alpha(|\mu|)<\infty$, let $\dd\nu=U^{-1}\dd|\mu|$, where $U$ is the potential
\[
 U(x)=\int |x-y|^{-\alpha}\dd|\mu|(y).
\]
On a ball $B$ of radius $a$ we have $U\geqslant(2a)^{-\alpha}|\mu|(B)$, so $c_\alpha(\nu)\leqslant2^\alpha$. Since $0<U<\infty$ for $|\mu|$-almost~every~$x$,
\begin{equation}\label{potentialnorm}
 \left\|\frac{\dd\mu}{\dd\nu}\right\|_{L^2(d\nu)}^2
 =\int U^2\dd\nu=\int U\dd|\mu|=I_\alpha(|\mu|).
\end{equation}

Now take $\alpha=2$. By symmetry and $2/(U(x)U(y))\leqslant U(x)^{-2}+U(y)^{-2}$, every Borel set $A$ satisfies
\[
 I_2(\nu|_A)\leqslant
 \int_A U(x)^{-2}\left(\int_A |x-y|^{-2}\dd|\mu|(y)\right)\dd|\mu|(x)
 \leqslant\nu(A).
\]
Suppose $A$ lies in an $a\times a\times ab$ box, $0<b\leqslant1$. At each scale $r=2^{-j}a\in[ab,a]$ we partition the box into $O((a/r)^2)$ sets of diameter $O(r)$. Cauchy--Schwarz gives
\[
 (\nu\times\nu)\{(x,y)\in A^2:|x-y|\leqslant Cr\}
 \gtrsim (r/a)^2\nu(A)^2 .
\]
Multiplying by $r^{-2}$ and summing in $r$ gives
\begin{equation}\label{boxenergy}
 \log(2/b)\,a^{-2}\nu(A)^2
 \lesssim\iint_{A^2}\sum_{\substack{ab\leqslant r\leqslant a\\|x-y|\leqslant Cr}}
 r^{-2}\dd\nu(x)\dd\nu(y)
 \lesssim I_2(\nu|_A)\leqslant\nu(A).
\end{equation}
Since $\log(2/h)/\log(2/b)\lesssim 1+\log(1+b/h)\lesssim(1+b/h)^{1/4}$, \eqref{boxenergy} implies \eqref{boxgrowth} with $\delta=1/4$ and $C_\nu\lesssim1/\log(2/h)$ uniformly in $u$. By \eqref{shellop} with $f=g=U$ and \eqref{potentialnorm},
\[
 (|\mu|\times|\mu|)\{x-y\in\C_{u,h}\}
 =\iint_{x-y\in\C_{u,h}}U(x)U(y)\dd\nu(x)\dd\nu(y)
 \lesssim \frac{u^2h}{\log(2/h)}I_2(|\mu|).
\]

\section{Reduction to a cone in three dimensions}\label{sec:slicing}

We take affine sections to reduce the common null space of the derivatives to a line, then project the family of lines to $\R^3$. To apply \eqref{energyshell}, we need to control the density under both operations.

\subsection{Averaging the densities}

We first express \eqref{density} in terms of a kernel. Fix $\delta=1/10$. For $a\geqslant1$ and $l>0$ let
\[
 W_{a,l}(v)=
 \begin{cases}
  |v|^{-a}\min\{(|v|/l)^\delta,(l/|v|)^\delta\}, & v\ne0,\\
  +\infty, & v=0.
 \end{cases}
\]
For a positive measure $\nu$ and $g\in L^2(d\nu)$ define
\[
 \D_{a,l}(\nu;g)=\iint |g(x)|^2 W_{a,l}(x-y)\dd\nu(y)\dd\nu(x).
\]
Since $a>\delta$, comparison with the first term gives
\[
 \sum_{2^j l\geqslant|v|}2^{-\delta|j|}(2^j l)^{-a}
 \sim W_{a,l}(v),\quad v\ne0.
\]
Taking $\alpha=a$ in \eqref{density} and integrating against $|g|^2\dd\nu$, we obtain in any dimension
\begin{subequations}
\begin{equation}\label{Dcontrol}
 \D_{a,l}(\nu;g)\sim\int |g|^2D_l\dd\nu
 \lesssim c_a(\nu)\|g\|_{L^2(d\nu)}^2.
\end{equation}
For $g=1$, the first comparison and \eqref{densitysum} give
\begin{equation}\label{Dsum}
 \sum_{h\in 2^\Z}\D_{a,uh}(\nu;1)
 \lesssim\sum_{h\in 2^\Z}\int D_{uh}\dd\nu
 \lesssim I_a(\nu),\quad u>0.
\end{equation}
\end{subequations}

Write $\R^d=\R^n\times\R^p$ with $n+p=d$. Suppose $\dd\nu=F(x)\dd x$ with $F$ nonnegative, bounded and supported in a fixed ball. For a $p\times n$ matrix $A$ and $z\in\R^p$, the section of $\nu$ along the plane $w\mapsto(w,z+Aw)$ is given by
\[
 \dd\nu_{A,z}(w)=F(w,z+Aw)\dd w.
\]
We write $g_{A,z}(w)=g(w,z+Aw)$ for the restriction of $g$ to this plane and average $A$ over a fixed bounded open box with normalized Lebesgue measure. When $p=0$ the section is the whole space.

\begin{lemma}\label{lem:averages}
If $K\geqslant0$ is continuous on $(0,\infty)$ and $G\geqslant0$ is Borel, then
\begin{equation}\label{sliceK}
 \begin{aligned}
 &\E_A\int_{\R^p}\iint G_{A,z}(w)K(|w-w'|)\dd\nu_{A,z}(w)\dd\nu_{A,z}(w')\dd z\\
 &\qquad\qquad\lesssim\iint G(x)|x-y|^{-p}K^*(|x-y|)\dd\nu(x)\dd\nu(y),
 \end{aligned}
\end{equation}
where $K^*(u)=\sup_{cu\leqslant v\leqslant u}K(v)$ and $c>0$ depends only on the box. In particular, for $a\geqslant1$,
\begin{equation}\label{densityslice}
 \E_A\int_{\R^p}\D_{a,l}(\nu_{A,z};g_{A,z})\dd z
 \lesssim \D_{a+p,l}(\nu;g).
\end{equation}
If $1\leqslant a\leqslant2$ and $P$ ranges over a bounded open box of $3\times n$ matrices, then
\begin{equation}\label{densityproj}
 \E_P W_{a,l}(Pv)\lesssim W_{a,l}(v),\quad v\ne0.
\end{equation}
\end{lemma}

\begin{proof}
Changing variables to $x=(w,z+Aw)$ and $v=w-w'$ gives
\begin{align*}
 &\E_A\int_{\R^p}\iint G_{A,z}(w)K(|w-w'|)\dd\nu_{A,z}(w)\dd\nu_{A,z}(w')\dd z\\
 &\qquad\qquad=\int G(x)F(x)\int K(|v|)\E_A F(x-(v,Av))\dd v\dd x.
\end{align*}
For $v\ne0$, varying the column of $A$ corresponding to a largest component of $v$ gives
\[
 \E_A F(x-(v,Av))\lesssim |v|^{-p}
 \int_{|b|\lesssim|v|} F(x-(v,b))\dd b .
\]
Since $|(v,b)|\sim|v|$ on this domain, we obtain \eqref{sliceK} and, with $K(|v|)=W_{a,l}(v)$, also \eqref{densityslice}.

The same argument with three rows gives $\mathbb P(|Pv|\leqslant b|v|)\lesssim b^3$ for $0<b\leqslant1$. On $|Pv|\sim b|v|$ the ratio $W_{a,l}(Pv)/W_{a,l}(v)$ is $O(b^{-a-\delta})$. Thus
\[
 \E_P W_{a,l}(Pv)\lesssim W_{a,l}(v)
 \left(1+\sum_{b\leqslant1}b^{3-a-\delta}\right)
 \lesssim W_{a,l}(v).\qedhere
\]
\end{proof}

Write $\zeta=(\zeta_w,\zeta_z)\in\R^n\times\R^p$ and let $\zeta_A=\zeta_w+A^{\mathsf T}\zeta_z$. The identity
\[
 \widehat{g\nu}(\zeta)=\int_{\R^p} e^{-2\pi i z\cdot\zeta_z}
       \widehat{g_{A,z}\nu_{A,z}}(\zeta_A)\dd z
\]
and Cauchy--Schwarz on the bounded $z$-support give
\begin{equation}\label{sliceCS}
 |\widehat{g\nu}(\zeta)|^2
 \lesssim \int_{\R^p}|\widehat{g_{A,z}\nu_{A,z}}(\zeta_A)|^2\dd z .
\end{equation}
For a curve or a cone, choose the $w$-space to be the span of $n$ independent vectors at the center of a short arc. Their projections remain uniformly independent on the arc for $A$ in a sufficiently small box about zero.

\subsection{The exceptional directions}

Let $k\geqslant2$ and $\zeta\in C^k(I,\R^{k+1})$ satisfy
\begin{equation}\label{jet}
 |\det(\zeta,\zeta',\ldots,\zeta^{(k)})|\gtrsim1 .
\end{equation}
For curves we take $\zeta=\gamma_A'$ and for cones $\zeta=\eta_A$. By subdivision and Taylor extension at the endpoints we may take $I$ short with \eqref{jet} valid on a slightly larger interval. Write $P_v(t)=v\cdot\zeta(t)$. For $h\ll1$ let $\mathcal N_h$ consist of the $v$ with $1/2\leqslant |v|\leqslant1$ for which some~$t\in I$~satisfies
\begin{equation}\label{smalljet}
 |P_v^{(k-1)}(t)|\leqslant h,\quad
 \max_{0\leqslant j\leqslant k-2}|P_v^{(j)}(t)|\leqslant h^2 .
\end{equation}
For $h$ above a fixed small threshold, take $\mathcal N_h$ to be the whole annulus.

\begin{lemma}\label{lem:normal}
There is an open box of rank-three linear maps $P\colon\R^{k+1}\to\R^3$ with the following property. For each $P$ in the box one can choose $J$ and $\Phi$ as in Section~\ref{sec:three} so that, for every $h$ below the threshold and every $v\in\mathcal N_h$, we have $|Pv|\sim1$ and
\[
 \dist\bigl(Pv,\{a(\Phi(p),p,1):p\in J,\ a\in\R\}\bigr)\lesssim h^2.
\]
All bounds, including those on $J$ and $\Phi$, are uniform in $P$. The same box and constants work for all sufficiently small $C^k$ perturbations of $\zeta$.
\end{lemma}

\begin{proof}
At any $t$ satisfying \eqref{smalljet}, \eqref{jet} gives $|P_v^{(k)}(t)|\gtrsim1$. For $I$ short this bound holds throughout the enlarged interval. Taking $h$ small compared with the extension of $I$, we find $t_*$ there with $P_v^{(k-1)}(t_*)=0$ and $|t_*-t|\lesssim h$. The derivatives of orders $1,\ldots,k-1$ are $O(h)$ between $t$ and $t_*$, so
\begin{equation}\label{rootmove}
 \max_{0\leqslant j\leqslant k-2}|P_v^{(j)}(t_*)|\lesssim h^2 .
\end{equation}

Fix $t_0\in I$ and write $e_j=\zeta^{(j)}(t_0)$, $0\leqslant j\leqslant k$. Let $b(t)$ be the normal to $\zeta(t),\ldots,\zeta^{(k-1)}(t)$ normalized by $b(t)\cdot e_k=1$. Uniform invertibility near $t_0$ and \eqref{rootmove} give $v=(v\cdot e_k)b(t_*)+O(h^2)$ with $|v\cdot e_k|\sim1$. Differentiation gives $b'\cdot\zeta^{(j)}=0$ for $0\leqslant j\leqslant k-2$ and
\[
 b'\cdot\zeta^{(k-1)}=-b\cdot\zeta^{(k)}\ne0.
\]
Thus $z=b\cdot e_{k-1}$ is a local parameter at $t_0$. The $k-1$ orthogonality relations for $b'$, together with $b_z\cdot e_{k-1}=1$ and $b_z\cdot e_k=0$, determine $b_z$ uniquely. Since the coefficients are $C^1$ in $z$, the map $z\mapsto b$ is $C^2$. Differentiating once more gives
\[
 b_{zz}\cdot\zeta^{(k-2)}
 =-\frac{dt}{dz}\, b_z\cdot\zeta^{(k-1)}\ne0 .
\]
The map with rows $e_{k-2},e_{k-1},e_k$ takes $b$ to $(\Phi(z),z,1)$ with $|\Phi''|\sim1$ near $t_0$. For nearby maps $P$, we still have $|(Pb)_3|\sim1$ and $|dp/dz|\sim1$ for $p=(Pb)_2/(Pb)_3$. As a function of $p$, $(Pb)_1/(Pb)_3$ has second derivative comparable to $1$ after a possible reflection of the first axis. Uniform invertibility of both systems preserves these bounds on a common enlarged interval under small $C^k$ perturbations. The claim follows from $v=(v\cdot e_k)b(t_*)+O(h^2)$.
\end{proof}

\begin{proposition}\label{prop:inc}
Let $\nu$ be a compactly supported positive measure with bounded density in $\R^{k+1}$, $g\in L^2(d\nu)$ and $1\leqslant a\leqslant2$. If $u>0$, $0<h\leqslant1$, then
\begin{equation}\label{Nmass}
 \iint_{x-y\in u\mathcal N_h}|g(x)g(y)|\dd\nu(x)\dd\nu(y)
 \lesssim u^a h^{a-1}\D_{a,uh}(\nu;g).
\end{equation}
When $a=1,2$ we also have
\begin{equation}\label{Nlog}
 (\nu\times\nu)\{x-y\in u\mathcal N_h\}
 \lesssim \frac{u^ah^{a-1}}{\log(2/h)} I_a(\nu).
\end{equation}
\end{proposition}

\begin{proof}
For $h$ bounded below, use $2|g(x)g(y)|\leqslant |g(x)|^2+|g(y)|^2$ and $W_{a,uh}(x-y)\gtrsim u^{-a}$ on the annulus. Otherwise take $P$ as in Lemma~\ref{lem:normal}. For $v\in\mathcal N_h$ we have $Pv=a'(\Phi(p_0),p_0,1)+O(h^2)$ with $p_0\in J$ and $|a'|\sim1$. Since $|(Pv)_3|\sim1$, we have $|p(Pv)-p_0|\lesssim h^2$. The mean value theorem applied to $\Phi$ then gives $|H(uPv)|\lesssim uh^2$. Thus \eqref{def:cone} yields
\[
 P(u\mathcal N_h)\subset\bigcup_{u'\sim u}\C_{u',Ch},
\]
where the union is over a bounded number of dyadic $u'$.

Let $\nu_P=P_\#\nu$ and $g_P=dP_\#(|g|\nu)/d\nu_P$. Conditional Cauchy--Schwarz gives $g_P^2\dd\nu_P\leqslant P_\#(|g|^2\nu)$. For $Ch\leqslant1$, \eqref{energyshell} and $u'Ch\sim uh$ give
\begin{align*}
 \iint_{x-y\in u\mathcal N_h}|g(x)g(y)|\dd\nu(x)\dd\nu(y)&\leqslant\sum_{u'\sim u}\iint_{x-y\in\C_{u',Ch}}
 g_P(x)g_P(y)\dd\nu_P(x)\dd\nu_P(y)\\
 &\lesssim u^a h^{a-1}\D_{a,uh}(\nu_P;g_P)\\
 &\leqslant u^a h^{a-1}
 \iint |g(x)|^2 W_{a,uh}(P(x-y))\dd\nu(x)\dd\nu(y).
\end{align*}
Averaging in $P$ and using \eqref{densityproj} proves \eqref{Nmass}. For $a=1,2$, the same argument with \eqref{intshell} gives
\[
 (\nu\times\nu)\{x-y\in u\mathcal N_h\}
 \lesssim \frac{u^ah^{a-1}}{\log(2/h)}\,\E_P I_a(\nu_P)
 \lesssim \frac{u^ah^{a-1}}{\log(2/h)}I_a(\nu),
\]
since $\mathbb P(|Pv|\leqslant b|v|)\lesssim b^3$ for $v\ne0$ and $a<3$.
\end{proof}

\section{Decay on curves and cones}\label{sec:decay}

We use the same exceptional sets for curves and cones. On cones, radial integration also detects the size of the phase itself.

\subsection{The kernels}

For $\zeta$ as in \eqref{jet}, let $\Gamma'=\zeta$. Choose nonnegative smooth cutoffs $\chi,\psi$ supported in the interior of $I$ and in $(0,\infty)$, respectively, majorizing the indicators of the arc and $[1,2]$. Enlarge $I$ slightly if needed. The curve and cone kernels are
\begin{align*}
 K_1(\lambda v)&=\int e^{-2\pi i\lambda v\cdot\Gamma(t)}\chi(t)\dd t,\\
 K_0(\lambda v)&=\iint e^{-2\pi i\lambda s P_v(t)}\psi(s)\chi(t)\dd s\dd t
 =\int\widehat\psi(\lambda P_v(t))\chi(t)\dd t .
\end{align*}

\begin{lemma}\label{lem:kernel}
Let $\lambda\geqslant1$, $1/2\leqslant|v|\leqslant1$ and $\iota\in\{0,1\}$. Then
\begin{equation}\label{kernels}
 |K_\iota(\lambda v)|\lesssim\lambda^{-1/(k+\iota)} .
\end{equation}
If $v\notin\mathcal N_h$ and $\lambda^{-1/(k+\iota)}\leqslant h\leqslant1$, then
\begin{equation}\label{kernelbetter}
 |K_\iota(\lambda v)|\lesssim
 \begin{cases}
 (\lambda h)^{-1/(k+\iota-1)},& k+\iota\geqslant3,\\
 \lambda^{-2}h^{-3},&k+\iota=2 .
 \end{cases}
\end{equation}
\end{lemma}

\begin{proof}
By \eqref{jet} we can partition $I$ smoothly into a bounded number of intervals on each of which $|P_v^{(i)}|\gtrsim1$ for some $0\leqslant i\leqslant k$. For $i+\iota\geqslant2$, van der Corput's lemma gives $O(\lambda^{-1/(i+\iota)})$, using the double integral for $K_0$. For $i+\iota=1$ we integrate by parts, and for $i=\iota=0$ we use the rapid decay of $\widehat\psi$. This proves \eqref{kernels} and also \eqref{kernelbetter} if $i<k$ and $k+\iota\geqslant3$.

Suppose $k+\iota\geqslant3$ and $|P_v^{(k)}|\gtrsim1$. By Rolle's theorem the levels $\pm h$ of $P_v^{(k-1)}$, the levels $\pm h^2$ of the lower derivatives and the zeros of $P_v'$ and $P_v''$ divide $I$ into $O_k(1)$ intervals. For $v\notin\mathcal N_h$, on each interval either $|P_v^{(k-1)}|\geqslant h$ or $|P_v^{(i)}|\geqslant h^2$ for some $i\leqslant k-2$. Applying the tests above at orders $k+\iota-1$ and $i+\iota$, respectively, and using $\lambda h^{k+\iota}\geqslant1$, we obtain
\[
 |K_\iota(\lambda v)|\lesssim
 (\lambda h)^{-1/(k+\iota-1)}+
 (\lambda h^2)^{-1/(k+\iota-2)}\lesssim
 (\lambda h)^{-1/(k+\iota-1)}.
\]
Here the subdivision gives the monotonicity needed for the first derivative test.

For $k=2$, $\iota=0$, first assume $|P_v''|\gtrsim1$. Choose a $C^1$ cutoff $\chi_1$ supported on $|P_v'|\geqslant h/2$, equal to $\chi$ on $|P_v'|\geqslant h$, with $|\chi_1'|\lesssim h^{-1}$. The support of $\chi-\chi_1$ has length $O(h)$, and $|P_v|\geqslant h^2$ there since $v\notin\mathcal N_h$. Thus
\[
 \left|\int(\chi-\chi_1)(t)\widehat\psi(\lambda P_v(t))\dd t\right|
 \lesssim h(\lambda h^2)^{-2}=\lambda^{-2}h^{-3}.
\]
Since $\int\widehat\psi=\psi(0)=0$, the function $\widehat\psi$ has a Schwartz primitive $\Psi$. Integrating by parts and changing variables on the two monotone branches gives
\begin{align*}
 \left|\int\chi_1(t)\widehat\psi(\lambda P_v(t))\dd t\right|
 &=\lambda^{-1}\left|\int(\chi_1/P_v')'(t)\Psi(\lambda P_v(t))\dd t\right|\\
 &\lesssim \lambda^{-1}h^{-2}\int_{\supp\chi_1}|\Psi(\lambda P_v(t))|\dd t
 \lesssim\lambda^{-2}h^{-3}\|\Psi\|_1 .
\end{align*}
If $|P_v|$ or $|P_v'|$ is bounded below, rapid decay or the same integration by parts gives $O(\lambda^{-2})$.
\end{proof}

\subsection{A bound on each annulus}

Let $\nu,g,a$ be as in Proposition~\ref{prop:inc} and $\lambda=Ru\geqslant1$. For the smallest dyadic $h\geqslant\lambda^{-1/(k+\iota)}$ use \eqref{kernels} on $u\mathcal N_h$. For each larger $h\leqslant1$ use \eqref{kernelbetter} at width $h/2$ on $u(\mathcal N_h\setminus\mathcal N_{h/2})$. The bounds agree up to constants at the smallest width, so for $k+\iota\geqslant3$, \eqref{Nmass} gives
\begin{equation}\label{shell}
 \begin{aligned}
 &\iint_{u/2<|x-y|\leqslant u}
 |K_\iota(R(x-y))g(x)g(y)|\dd\nu(x)\dd\nu(y)\\
 &\qquad\qquad\qquad\qquad\lesssim u^a\lambda^{-1/(k+\iota-1)}
 \sum_{\lambda^{-1/(k+\iota)}\leqslant h\leqslant1}
 h^{a-1-1/(k+\iota-1)}\D_{a,uh}(\nu;g).
 \end{aligned}
\end{equation}
For $k=2$, $\iota=0$, we obtain
\begin{equation}\label{radialshell}
 \begin{aligned}
 &\iint_{u/2<|x-y|\leqslant u}
 |K_0(R(x-y))g(x)g(y)|\dd\nu(x)\dd\nu(y)\lesssim u^a\lambda^{-2}
 \sum_{\lambda^{-1/2}\leqslant h\leqslant1}
 h^{a-4}\D_{a,uh}(\nu;g).
 \end{aligned}
\end{equation}
The sum in \eqref{radialshell} is geometric even at $a=2$. For $g=1$ and $a=1,2$, \eqref{Nlog} allows us to replace $\D_{a,uh}(\nu;1)$ by $I_a(\nu)/\log(2/h)$ in both estimates. For $|v|\leqslant R^{-1}$ we have $W_{a,R^{-1}}(v)\geqslant R^a$. Symmetrizing in $x,y$ gives
\begin{equation}\label{near}
 \iint_{|x-y|\leqslant R^{-1}}
 |K_\iota(R(x-y))g(x)g(y)|\dd\nu(x)\dd\nu(y)
 \lesssim R^{-a}\D_{a,R^{-1}}(\nu;g).
\end{equation}

\subsection{Intermediate dimensions}\label{sec:middle}

We work on arcs where $\gamma',\ldots,\gamma^{(r)}$ for a curve or $\eta,\ldots,\eta^{(r-1)}$ for a cone are linearly independent. We allow $r=d$ and write $q=d-r$ in both cases. We prove \eqref{extension} in its dual form
\begin{equation}\label{dualextension}
 \int_0^1|\widehat{g\nu}(R\gamma(t))|^2\dd t
 \lesssim R^{-\beta_d(\alpha)}L_{d,\alpha}^F(R)
 c_\alpha(\nu)\|g\|_{L^2(d\nu)}^2 .
\end{equation}
Taking $\nu=|\mu|$ and $g=d\mu/d\nu$ gives \eqref{main}. For \eqref{energy} we expand the square before taking absolute values and use $|g|=1$. The dual estimate on a cone is \eqref{coneweighted}.

It suffices to consider bounded densities. Let $\phi_\epsilon(x)=\epsilon^{-d}\phi(x/\epsilon)$ be a smooth approximate identity with $\phi\geqslant0$ supported in $B(0,1)$. Averaging over translates gives $c_\alpha(\nu*\phi_\epsilon)\leqslant c_\alpha(\nu)$. For continuous $g$ we also have
\[
 \int |g|^2\dd(\nu*\phi_\epsilon)\to\int |g|^2\dd\nu .
\]
We can therefore pass to the limit for fixed $R$ and use density in $L^2(d\nu)$. For the energy estimate, $0<\alpha<d$, use
\[
 I_\alpha(|\mu*\phi_\epsilon|)\leqslant I_\alpha(|\mu|*\phi_\epsilon)
 \lesssim I_\alpha(|\mu|),
\]
since $\epsilon^{-d}\int_{|z|\leqslant2\epsilon}|v-z|^{-\alpha}\dd z \lesssim (|v|+\epsilon)^{-\alpha}$.

Suppose $q+1\leqslant\alpha<d-1$. Write $\alpha=m+\theta$ with $m=\lfloor\alpha\rfloor$. On the cone we also allow $\alpha=d-1$ for $r\geqslant3$, taking $m=d-2$ and $\theta=1$ at this endpoint. Take sections of codimension $m-1$ in \eqref{sliceCS}. Their dimension is $k+1$ with $k=d-m$, and the exponent in \eqref{densityslice} is $a=\alpha-(m-1)=1+\theta$. Since $k+1\leqslant r$, we take the $w$-space to be the span of the first $k+1$ independent vectors at the center of the arc. Then $\zeta=\gamma_A'$ or $\eta_A$ satisfies \eqref{jet} uniformly near $A=0$.

On a short arc $J$ we apply \eqref{sliceCS} and expand the square using $\chi,\psi$. With $\Gamma=\gamma_A$ in $K_1$ this gives
\begin{align*}
 &\begin{cases}
 \displaystyle\int_J|\widehat{g\nu}(R\gamma(t))|^2\dd t,&\iota=1,\\[4pt]
 \displaystyle\int_1^2\int_J|\widehat{g\nu}(Rs\eta(t))|^2\dd t\dd s,&\iota=0
 \end{cases}\\
 &\qquad\qquad\lesssim\int_{\R^{m-1}}\iint K_\iota(R(x-y))g_{A,z}(x)\overline{g_{A,z}(y)}
 \dd\nu_{A,z}(x)\dd\nu_{A,z}(y)\dd z .
\end{align*}
We apply \eqref{shell}--\eqref{near} before averaging in $A$.

For the Frostman bound, \eqref{densityslice} and \eqref{Dcontrol} give
\begin{equation}\label{pullback}
 \E_A\int_{\R^{m-1}}\D_{a,uh}(\nu_{A,z};g_{A,z})\dd z
 \lesssim\D_{\alpha,uh}(\nu;g)
 \lesssim c_\alpha(\nu)\|g\|_{L^2(d\nu)}^2 .
\end{equation}
Let $j=k+\iota-1$ and $h_0=\lambda^{-1/(j+1)}$, where $\lambda=Ru$. For $j\geqslant2$, the sum in \eqref{shell} satisfies
\begin{equation}\label{geometric}
 \begin{aligned}
 u^a\lambda^{-1/j}\sum_{h_0\leqslant h\leqslant1}
 h^{\theta-1/j}
 \lesssim u^a
 \begin{cases}
 \lambda^{-(1+\theta)/(j+1)},&\theta<1/j,\\
 \lambda^{-1/j}\log(2\lambda),&\theta=1/j,\\
 \lambda^{-1/j},&\theta>1/j.
 \end{cases}
 \end{aligned}
\end{equation}
Here $\theta=1/j$ is equivalent to $\alpha\in\mathcal F_{m+j}$. For $j=1$, \eqref{radialshell} gives
\[
 u^a\lambda^{-2}\sum_{h_0\leqslant h\leqslant1}h^{a-4}
 \lesssim u^a\lambda^{-a/2}.
\]
Here $a/2=(\alpha-d+3)/2=\beta_{d-1}(\alpha)$, with no logarithmic loss at $\alpha=d-1$.

For the energy bound, retain only the first inequality in \eqref{pullback}, with $|g|=1$ and $\nu=|\mu|$. For $j\geqslant2$, \eqref{Dsum} gives
\begin{align*}
 \lambda^{-1/j}\sum_{h_0\leqslant h\leqslant1}
 h^{\theta-1/j}\D_{\alpha,uh}(\nu;1)
 &\leqslant \lambda^{-1/j}
 \max\{1,h_0^{\theta-1/j}\}\sum_h\D_{\alpha,uh}(\nu;1)\\
 &\lesssim\lambda^{-\min\{1/j,(1+\theta)/(j+1)\}}I_\alpha(\nu).
\end{align*}
This removes the logarithm at $\theta=1/j$. For $j=1$ use $\D_{\alpha,uh}(\nu;1)\leqslant I_\alpha(\nu)$ in \eqref{radialshell}.

For integer $\alpha$, $a=1$ except at $\alpha=d-1$ on the cone, where $a=2$. Apply \eqref{Nlog} before averaging and use \eqref{sliceK} with $K(v)=v^{-a}$ to obtain
\[
 \E_A\int_{\R^{m-1}} I_a(\nu_{A,z})\dd z\lesssim I_\alpha(\nu).
\]
In these cases the smallest width dominates. On $h\sim2^ih_0$, $\log(2\lambda)/\log(2/h)\lesssim 1+i$, so for any $\kappa>0$,
\[
 \sum_{h_0\leqslant h\leqslant1}
 \frac{(h_0/h)^\kappa}{\log(2/h)}
 \lesssim\frac1{\log(2\lambda)}\sum_{i\geqslant0}(1+i)2^{-i\kappa}
 \lesssim_\kappa\frac1{\log(2\lambda)}.
\]
For curves $m+j=d$, and for cones $m+j=d-1$. In either case $\beta_{m+j}(\alpha)<a$, so
\[
 \sum_{R^{-1}\leqslant u\lesssim1}
 u^a(Ru)^{-\beta_{m+j}(\alpha)}(\log(2Ru))^b
 \lesssim R^{-\beta_{m+j}(\alpha)}(\log(2R))^b,\quad b=-1,0,1 .
\]
Since \eqref{near} has the smaller coefficient $R^{-a}$, this proves the estimates in the intermediate range.

\subsection{The first range and the rank assumption}\label{sec:first}

For $r\geqslant2$ take sections of codimension $q=d-r$ in \eqref{sliceCS} to retain all $r$ independent vectors. On a short arc, van der Corput's lemma~\cite[Chapter~VIII]{Stein} and integration by parts give
\[
 \left|\int e^{-2\pi iR v\cdot\gamma_A(t)}\chi(t)\dd t\right|
 \lesssim (1+R|v|)^{-1/r}.
\]
For the cone, some $|v\cdot\eta_A^{(i)}|$, $0\leqslant i\leqslant r-1$, is $\gtrsim|v|$ throughout the arc. Thus
\[
 \left|\iint e^{-2\pi iRs v\cdot\eta_A(t)}\chi(t)\psi(s)\dd t\dd s\right|
 \lesssim(1+R|v|)^{-1/(r-1)}.
\]
Use van der Corput's lemma for $i\geqslant2$. For $i=0,1$ integrate in $s$ and use the rapid decay of $\widehat\psi$, changing variables from $t$ to $v\cdot\eta_A(t)$ if $i=1$. This covers $r=2$ with only~$C^1$~regularity.

Expand the square in \eqref{sliceCS}, symmetrize in $w,w'$ and apply \eqref{sliceK}. A finite covering then gives
\begin{equation}\label{firstkernel}
 \begin{aligned}
 &\begin{cases}
 \displaystyle\int_0^1|\widehat{g\nu}(R\gamma(t))|^2\dd t,
     & b=1/r,\\[4pt]
 \displaystyle\int_1^2\int_0^1|\widehat{g\nu}(Rs\eta(t))|^2\dd t\dd s,
     & b=1/(r-1)
 \end{cases}\\
 &\qquad\qquad\lesssim
 \iint |g(x)|^2\,|x-y|^{-q}(1+R|x-y|)^{-b}\dd\nu(x)\dd\nu(y).
 \end{aligned}
\end{equation}
If $q<\alpha<q+1$, summing over annuli centered at $x\in\supp\nu$ gives
\begin{align*}
 \int |x-y|^{-q}(1+R|x-y|)^{-b}\dd\nu(y)
 &\lesssim c_\alpha(\nu)\left(R^{q-\alpha}+R^{-b}
 \sum_{R^{-1}\leqslant u\lesssim1}u^{\alpha-q-b}\right)\\
 &\lesssim c_\alpha(\nu)R^{-\min\{\alpha-q,b\}}
 (\log(2R))^{\mathbf1_{\{\alpha=q+b\}}}.
\end{align*}
The energy bound follows without the logarithm, since
\begin{align*}
 \iint |x-y|^{-q}(1+R|x-y|)^{-b}\dd\nu(x)\dd\nu(y)
 &\leqslant I_\alpha(\nu)\sup_{0<u\leqslant4}u^{\alpha-q}(1+Ru)^{-b}\\
 &\lesssim R^{-\min\{\alpha-q,b\}}I_\alpha(\nu).
\end{align*}
For $\alpha<q$ we use $\|\widehat\mu\|_\infty^2\leqslant\|\mu\|^2\lesssim I_\alpha(|\mu|)$. For $\alpha\leqslant q$ the weighted estimate follows from
\[
 \|\widehat{g\nu}\|_\infty^2
 \leqslant\|\nu\|\|g\|_{L^2(d\nu)}^2
 \lesssim c_\alpha(\nu)\|g\|_{L^2(d\nu)}^2 .
\]

It remains to gain $1/\log(2R)$ in the energy estimate at $\alpha=q>0$. For $R^{-1}\leqslant l\leqslant1$, let $\mathcal Q_l$ be the grid of $l$-cubes in $\R^q$. For $Q\in\mathcal Q_l$ let $S_{A,Q}=\{(w,z):z-Aw\in Q\}$. Only $O(l^{-q})$ such sets meet the unit ball. Cauchy--Schwarz gives
\[
 |\widehat\mu(\xi)|^2
 \lesssim l^{-q}\sum_{Q\in\mathcal Q_l}
 \left|\int_{S_{A,Q}}e^{-2\pi i x\cdot\xi}\dd\mu(x)\right|^2 .
\]
Expanding the square, we consider pairs $x,y\in S_{A,Q}$ with $x-y=(v,b')$ and $|b'-Av|\lesssim l$. If $|x-y|\gg l$, then $|v|\sim|x-y|$ and for each of the independent vectors $\zeta=(\zeta_w,\zeta_z)$,
\[
 (x-y)\cdot\zeta=v\cdot\zeta_A+(b'-Av)\cdot\zeta_z
 =v\cdot\zeta_A+O(l).
\]
Thus the same derivative bounds give $O((R|x-y|)^{-b})$ for the integrated kernel. Also, by the proof of Lemma~\ref{lem:averages},
\[
 \E_A\sum_{Q\in\mathcal Q_l}\mathbf1_{S_{A,Q}}(x)\mathbf1_{S_{A,Q}}(y)
 \leqslant\mathbb P_A\{|b'-Av|\lesssim l\}
 \lesssim (l/|x-y|)^q .
\]
For $|x-y|\lesssim l$ both factors are bounded. Since $Rl\geqslant1$, averaging over $A$ and summing over $l$ gives, with $b$ as in \eqref{firstkernel},
\begin{align*}
 &\log(2R)
 \begin{cases}
 \displaystyle\int_0^1|\widehat\mu(R\gamma(t))|^2\dd t,
     & b=1/r,\\[4pt]
 \displaystyle\int_1^2\int_0^1|\widehat\mu(Rs\eta(t))|^2\dd t\dd s,
     & b=1/(r-1)
 \end{cases}\\
 &\qquad\qquad\qquad\quad\lesssim
 \iint\sum_{R^{-1}\leqslant l\leqslant1}l^{-q}
 (1+|x-y|/l)^{-q-b}\dd|\mu|(x)\dd|\mu|(y)
 \lesssim I_q(|\mu|).
\end{align*}
Splitting the sum at $l=|x-y|$ proves the last inequality and completes the first range.

\subsection{The last range for cones}\label{sec:lastcone}

Assume only that $\eta\in C^1$ and $\rank(\eta,\eta')=2$. The map $(s,t)\mapsto s\eta(t)$ is locally bi-Lipschitz on $[1,2]\times[0,1]$, so the image $\rho$ of $\dd s\dd t$ satisfies $c_2(\rho)\lesssim1$. More generally, let $\rho$ be a compactly supported positive measure with $c_b(\rho)\lesssim1$. Since the Fourier support of $\widehat\mu(R\,\cdot)$ lies in $B(0,R)$, Lemma~\ref{lem:smooth} below and Fourier inversion give
\begin{equation}\label{surface}
 \begin{aligned}
 \int|\widehat\mu(Rx)|^2\dd\rho(x)
 &\lesssim R^{d-b}\int|\widehat\mu(Rx)|^2(1+|x|^2)^{-d-1}\dd x\\
 &\lesssim R^{d-b}\iint(1+R|x-y|)^{-2d}
              \dd|\mu|(x)\dd|\mu|(y).
 \end{aligned}
\end{equation}
For $\mu=g\nu$, symmetry and the Frostman bound give
\[
 \iint\frac{|g(x)g(y)|}{(1+R|x-y|)^{2d}}\dd\nu(x)\dd\nu(y)
 \lesssim R^{-\alpha}c_\alpha(\nu)\|g\|_{L^2(d\nu)}^2 .
\]
For $\alpha<d$ the energy bound follows from $(1+Ru)^{-2d}\leqslant R^{-\alpha}u^{-\alpha}$. For $b=2$ this proves \eqref{radial} and \eqref{coneweighted} for $d-1<\alpha\leqslant d$. For rank two it proves \eqref{radial-low} for $d-2<\alpha\leqslant d$, with no logarithm at $\alpha=d-1$. Together with Section~\ref{sec:first}, this completes the upper bounds in Theorem~\ref{thm:radial}.

\section{A reduction to separated arcs}\label{sec:reduction}

Throughout this section and the next, let $\gamma\in C^2([0,1],\R^d)$ satisfy $\rank(\gamma',\gamma'')=2$, and let $\nu$ be a positive measure supported in a fixed ball with $c_\alpha(\nu)\leqslant1$. For $d-1\leqslant\alpha<d$ write
\[
 s=\beta_d(\alpha)=\frac{\alpha-d+2}{2}.
\]
Rescaling two arcs of length $h$ at distance $\sim h$ changes the frequency to $Rh^2$ and introduces a factor $h^{\alpha-d+2}$. Since $h^{\alpha-d+2}(Rh^2)^{-s}=R^{-s}$, any extra power of $(Rh^2)^{-1}$ suffices to sum over $h$.

After a finite subdivision, take the tangent and principal normal at each arc's midpoint as the first two coordinate directions. In these coordinates each arc admits a parametrization $\gamma(\xi)=(\xi,\varphi(\xi),\omega(\xi))$ with Jacobian comparable to one. We write
\[
 E_{R,\gamma}f(x)=\int_{\R} e^{2\pi i R x\cdot\gamma(\xi)}f(\xi)\dd\xi ,
\]
omitting $\gamma$ from $E_{R,\gamma}$ when clear. Translating $\gamma$ only modulates $E_R f$. Write $x=(x_1,x_2,z)$ with $z,\omega(\xi)\in\R^{d-2}$. In the plane we omit $z,\omega$ and use a single layer.

Extend $\varphi,\omega$ beyond the endpoints by their quadratic Taylor polynomials. We work uniformly over $C^2$ graphs on $\R$ with $\varphi''\sim1$, $|\omega''|\lesssim1$, a common modulus of continuity for the second derivatives and bounded $C^1$ norms on $[-1,1]$. All parameter supports lie in a fixed bounded interval.

\begin{proposition}\label{prop:gain}
Given $c_0>0$, there exists $\sigma>0$ such that whenever $f_1,f_2\in L^2$ are supported in $c_0$-separated intervals,
\begin{equation}\label{gain}
 \int |E_R f_1\,E_R f_2|\dd\nu
 \lesssim R^{-s-\sigma}\|f_1\|_2\|f_2\|_2,\quad R\geqslant2 .
\end{equation}
The constants depend only on $\alpha,c_0$, the graph bounds (including the modulus of continuity) and the support bounds.
\end{proposition}

We first prove \eqref{gain} with $\sigma=0$ and use it to derive the short arc estimate needed in Section~\ref{sec:gain} for $\sigma>0$.

\subsection{Plancherel on a plane}
For fixed $z$, absorb $e^{2\pi i Rz\cdot\omega(\xi)}$ into $f_i$. We may assume $\xi<u$ on $\supp f_1\times\supp f_2$. By strict convexity, $(\xi,u)\mapsto(\xi+u,\varphi(\xi)+\varphi(u))$ is injective there, with Jacobian $\varphi'(u)-\varphi'(\xi)\gtrsim c_0$. Plancherel gives
\begin{equation}\label{planar}
 \begin{aligned}
 \int_{\R^2}|(E_R f_1\,E_R f_2)(x_1,x_2,z)|^2\dd x_1\dd x_2
 &=R^{-2}\iint\frac{|f_1(\xi)|^2|f_2(u)|^2}{\varphi'(u)-\varphi'(\xi)}\dd\xi\dd u\\
 &\lesssim R^{-2}\|f_1\|_2^2\|f_2\|_2^2 .
 \end{aligned}
\end{equation}

\begin{lemma}\label{lem:smooth}
Let $Y\subset\R^d$ be Borel, $0<\alpha\leqslant d$ and $c_\alpha(\nu)\leqslant1$. If $H\in C_b(\R^d)$ and $\supp\widehat H\subset B(0,CR)$, then for $p\in\{2,6\}$ and $N>0$,
\begin{equation}\label{smooth}
 \int_Y|H|^p\dd\nu\lesssim_N R^{d-\alpha}
 \int_{\R^d}\frac{|H(x)|^p}{(1+R\dist(x,Y))^N}\dd x .
\end{equation}
\end{lemma}

\begin{proof}
Choose a Schwartz function $\psi$ with $\widehat\psi=1$ near $B(0,C)$. Since $H=H*(R^d\psi(R\cdot))$, H\"older and Fubini reduce \eqref{smooth} to
\[
 \int_Y\frac{R^d\dd\nu(y)}{(1+R|x-y|)^{N+d+1}}
 \lesssim \frac{R^d\sum_{j\geqslant0}2^{-(d+1)j}(2^j/R)^\alpha}
 {(1+R\dist(x,Y))^N}
 \lesssim\frac{R^{d-\alpha}}{(1+R\dist(x,Y))^N}.\qedhere
\]
\end{proof}

Since $\|\nu\|\lesssim1$ and $\supp\widehat{E_R f_1\,E_R f_2}\subset B(0,CR)$, Cauchy--Schwarz, \eqref{smooth} with $Y=\supp\nu$, $N=d+1$, and \eqref{planar} give
\[
 \left(\int |E_R f_1\,E_R f_2|\dd\nu\right)^2
 \lesssim\int |E_R f_1\,E_R f_2|^2\dd\nu
 \lesssim R^{d-\alpha}R^{-2}\|f_1\|_2^2\|f_2\|_2^2 .
\]
This proves \eqref{gain} with $\sigma=0$ since $d-2-\alpha=-2s$.

\subsection{Rescaling and summation}
Assume \eqref{gain} for $c_0=1/2$ and some $\sigma\geqslant0$. By subdivision we may take $\supp f$ in a unit interval $I_0$. As in \cite[Section~6.2]{CHL}, subdivide $I_0^2$ dyadically, stopping at $I\times J$ of side $h$ as soon as $\dist(I,J)\geqslant h$ or $1\leqslant Rh^2<4$. Each $I$ has $O(1)$ partners $J$ at distance $O(h)$.

With $\xi_0$ the center of $I$ and $L=Rh^2$, let
\[
 g_{\xi_0,h}(u)=
 \frac{g(\xi_0+hu)-g(\xi_0)-hu g'(\xi_0)}{h^2},\quad g\in\{\varphi,\omega\}.
\]
The graph $\widetilde\gamma(u)=(u,\varphi_{\xi_0,h}(u),\omega_{\xi_0,h}(u))$ obeys the same bounds since $g_{\xi_0,h}''(u)=g''(\xi_0+hu)$. On both intervals take $\xi=\xi_0+hu$ and $y=(x\cdot\gamma'(\xi_0)/h,x_2,\ldots,x_d)$, so $Rx\cdot(\gamma(\xi)-\gamma(\xi_0))=Ly\cdot\widetilde\gamma(u)$. We rescale $f_I=f\mathbf1_I$ by $\widetilde f_I(u)=h^{1/2}f_I(\xi_0+hu)$ so that $\|\widetilde f_I\|_2=\|f_I\|_2$. Changing variables in the integral gives
\[
 |E_R f_I(x)|=h^{1/2}|E_{L,\widetilde\gamma}\widetilde f_I(y)|,
\]
and likewise for $J$. Let $\widetilde\nu$ be the image of $\nu$ under $x\mapsto y$. The preimage of a ball of radius $a$ lies in a box of dimensions $ha\times a\times\cdots\times a$ up to a bounded shear and a constant dilation. Covering it by $O(h^{1-d})$ balls of radius $O(ha)$ gives
\begin{equation}\label{rescaledmeasure}
 \widetilde\nu(B(y,a))\lesssim h^{1-d}(ha)^\alpha=h^{\alpha-d+1}a^\alpha .
\end{equation}

Since $\supp\widetilde\nu$ may have length $O(h^{-1})$ in $y_1$, we localize to unit cubes. This thickens the frequency support by $O(1)$.

Let $G\in L^2(\R^d)$ be continuous with $\supp\widehat G$ within $O(1)$ of $L\gamma(I')$, where $I'$ is bounded and $L\geqslant1$. Write \mbox{$\zeta=L\gamma(\xi)+(0,v)$}, $v\in\R^{d-1}$. On $\supp\widehat G$ we have $|v|\lesssim1$ and $\dist(\xi,I')\lesssim L^{-1}$. Let $f_v(\xi)=L\widehat G(L\gamma(\xi)+(0,v))$. Since $\dd\zeta=L\dd\xi\dd v$, Fourier inversion gives
\begin{equation}\label{thick}
 G(y)=\int_{\R^{d-1}}e^{2\pi i v\cdot(y_2,\ldots,y_d)} E_L f_v(y)\dd v .
\end{equation}
By Plancherel, $\int_{\R^{d-1}}\|f_v\|_2^2\dd v=L\|G\|_2^2$. For $G_1,G_2$ with $\dist(I'_1,I'_2)\geqslant1$ and $L$ large, the supports of $f_{1,v}$ and $f_{2,w}$ are $1/2$-separated for all $v,w$. Thus \eqref{gain} and Cauchy--Schwarz in \eqref{thick} give
\begin{equation}\label{thickbil}
 \int |G_1G_2|\dd\nu
 \lesssim L^{-s-\sigma}\prod_{i=1}^2\int_{\R^{d-1}}\|f_{i,v}\|_2\dd v
 \lesssim L^{1-s-\sigma}\|G_1\|_2\|G_2\|_2 .
\end{equation}
For $L\sim1$ the same bound follows from Fourier inversion even without separation.

Choose a Schwartz function $\chi_0$ with $\supp\widehat{\chi_0}\subset B(0,1)$ and $|\chi_0|\geqslant1$ on $[-1,1]^d$. Let $\chi_k(y)=\chi_0(y-k)$ for the centers $k$ of the unit grid cubes meeting $\supp\widetilde\nu$. Since $|(k_2,\ldots,k_d)|\lesssim1$, Plancherel in $y_1$ gives
\[
 L\sum_k\|\chi_k E_{L,\widetilde\gamma}\widetilde f_I\|_2^2
 \lesssim L\int_{\R^d}
 \frac{|E_{L,\widetilde\gamma}\widetilde f_I(y)|^2}{(1+|(y_2,\ldots,y_d)|)^{d+1}}\dd y\lesssim\|\widetilde f_I\|_2^2 .
\]
The rescaled intervals are separated by at least one unless $L<4$. On each cube apply \eqref{thickbil} for $\widetilde\gamma$, translating the cube to the origin and normalizing by \eqref{rescaledmeasure}. Cauchy--Schwarz in $k$ gives
\begin{equation}\label{rescaledpair}
 \begin{aligned}
 \int |E_R f_I\,E_R f_J|\dd\nu
 &\lesssim h^{\alpha-d+2}L^{1-s-\sigma}
 \sum_k\|\chi_k E_{L,\widetilde\gamma}\widetilde f_I\|_2
       \|\chi_k E_{L,\widetilde\gamma}\widetilde f_J\|_2\\
 &\lesssim h^{\alpha-d+2} L^{-s-\sigma}\|f_I\|_2\|f_J\|_2\\
 &= R^{-s}(Rh^2)^{-\sigma}\|f_I\|_2\|f_J\|_2 .
 \end{aligned}
\end{equation}
At each $h$, bounded overlap and Cauchy--Schwarz give $\sum_{(I,J):\,|I|=h}\|f_I\|_2\|f_J\|_2\lesssim\|f\|_2^2$. Summing \eqref{rescaledpair} yields
\begin{equation}\label{sumh}
 \int |E_R f|^2\dd\nu\lesssim R^{-s}\|f\|_2^2
 \sum_{R^{-1/2}\leqslant h\leqslant1}(Rh^2)^{-\sigma}.
\end{equation}
The sum is $O_\sigma(1)$ for $\sigma>0$ and $O(\log R)$ for $\sigma=0$.

\subsection{One short arc}
\begin{lemma}\label{lem:short}
Let $f_1,f_2$ be as in Proposition~\ref{prop:gain}. If $\supp f_1$ lies in an interval of length $O(\rho)$ with $R^{-1}\leqslant\rho\leqslant1$, then
\begin{equation}\label{short}
 \int|E_R f_1\,E_R f_2|^2\dd\nu
 \lesssim R^{-2s}\rho^{1-s}\log(2/\rho)\|f_1\|_2^2\|f_2\|_2^2 .
\end{equation}
\end{lemma}

\begin{proof}
Let $\xi_0$ be the center of the short interval and
\[
 H(x)=e^{-2\pi i R x\cdot\gamma(\xi_0)}E_R f_1(x)E_R f_2(x).
\]
Then $\supp\widehat H$ lies within $O(R\rho)$ of $R\gamma(\supp f_2)$. On a grid cube $B$ of side $\ell=(R\rho)^{-1}$ let $G(y)=\chi_0(y)H(q_B+\ell y)$. In these coordinates $\nu|_B$ has Frostman constant at most $\ell^\alpha$, and $\supp\widehat G$ lies within $O(1)$ of $\rho^{-1}\gamma(\supp f_2)$. For $\rho\leqslant1/2$, Cauchy--Schwarz in \eqref{thick} and \eqref{sumh} with $\sigma=0$ at frequency~$\rho^{-1}$~give
\begin{align*}
 \int_B |H|^2\dd\nu
 &\lesssim \ell^\alpha\rho^s\log(2/\rho)\,\rho^{-1}\|G\|_2^2\\
 &=\ell^{\alpha-d}\rho^{s-1}\log(2/\rho)
 \int_{\R^d}\left|\chi_0\left(\frac{x-q_B}{\ell}\right)H(x)\right|^2\dd x .
\end{align*}
Fourier inversion gives the same bound when $\rho>1/2$. Summing over grid cubes meeting $\supp\nu$ and applying \eqref{planar}, we get
\[
 \sum_B\int\left|\chi_0\left(\frac{x-q_B}{\ell}\right)H(x)\right|^2\dd x
 \lesssim\int_{\R^d}\frac{|H(x)|^2}{(1+|z|)^{d+1}}\dd x\lesssim R^{-2}\|f_1\|_2^2\|f_2\|_2^2 .
\]
This proves \eqref{short} since $\ell^{\alpha-d}\rho^{s-1}R^{-2}=R^{-2s}\rho^{1-s}$.
\end{proof}

\section{Wave packets and the bilinear estimate}\label{sec:gain}

We prove Proposition~\ref{prop:gain} by contradiction. Near equality in the bound with $\sigma=0$ would give $\approx r^{-2s}$ marked squares in one plane at scale $r=R^{-1/2}$. Lemma~\ref{lem:short} will let us discard concentrations in the space of lines, forcing more marks by \eqref{furstenberg}.

We may take $r$ dyadic. If $R'$ is the next power of four, the dilation $D(x)=(R/R')x$ gives $E_{R'}f(Dx)=E_R f(x)$ while $c_\alpha(D_\#\nu)=(R'/R)^\alpha c_\alpha(\nu)\lesssim1$. By a finite covering we may assume $\supp\nu\subset B(0,1/2)$, since translations only modulate the $f_i$.

\subsection{Wave packets on a plane}
For each grid interval $J$ of length $r$ meeting the parameter interval, let $\xi_J$ be its center and $L_J(\xi)=\gamma(\xi_J)+(\xi-\xi_J)\gamma'(\xi_J)$. Define $\Delta_J$ by
\[
 R(\gamma(\xi)-L_J(\xi))=(0,\Delta_J(\xi)).
\]
Since $Rr^2=1$, Taylor's formula gives $|\Delta_J(\xi)|\lesssim1$ on $16J$.

For $x'=(x_2,z)$ let $\chi(x')=\chi_0(0,x')$, with $\chi_0$ as in Section~\ref{sec:reduction}. Then $|\chi|\geqslant1$ on $[-1,1]^{d-1}$ and $\supp\widehat\chi\subset B(0,1)$. For $g$ supported in $16J$, Fourier inversion gives
\begin{equation}\label{phase}
 \chi(x')E_R g(x)=\int_{\R^{d-1}}e^{2\pi i v\cdot x'}
 E_{R,L_J}\big(g\,\widehat\chi(v-\Delta_J)\big)(x)\dd v .
\end{equation}
The integrand vanishes for $|v|\gg1$. Interchanging $\gamma$ and $L_J$ replaces $\Delta_J$ by $-\Delta_J$.

As in \cite[Section~2.3]{ZZsix}, fix $\psi\in C_c^\infty((-8,8))$ equal to one on $[-2,2]$. With $\xi_T=\xi_J$ and $p_T\in(r/16)\mathbb Z$, define
\[
 \psi_T(\xi)=r^{-1/2}\psi((\xi-\xi_T)/r)e^{-2\pi i R p_T(\xi-\xi_T)}.
\]
For fixed $v$, expand $\mathbf1_J f\,\widehat\chi(v-\Delta_J)$ in a Fourier series on $16J$. Since $Rp_T$ ranges over $(16r)^{-1}\mathbb Z$, multiplication by $\psi((\xi-\xi_J)/r)$ gives
\[
 \mathbf1_J f\,\widehat\chi(v-\Delta_J)
 =\sum_{\xi_T=\xi_J}c_v(T)\psi_T .
\]
By Parseval, the coefficients satisfy
\[
 \sum_{\xi_T=\xi_J}|c_v(T)|^2
 \lesssim\int_J|f(\xi)\widehat\chi(v-\Delta_J(\xi))|^2\dd\xi .
\]
Summing over $J$ gives $\sup_v\sum_T|c_v(T)|^2\lesssim\|f\|_2^2$.

Identify $T=(\xi_T,p_T)$ with the hyperplane $x\cdot\gamma'(\xi_T)=p_T$. At height $z$ its trace in $(x_2,x_1)$ coordinates is
\begin{equation}\label{slice:line}
 x_1=\ell_T(x_2)=p_T-\varphi'(\xi_T)x_2-z\cdot\omega'(\xi_T) .
\end{equation}
Substituting the expansion into \eqref{phase} and summing over $J$, we obtain
\[
 \chi(x')E_R f(x)=\int_{\R^{d-1}}e^{2\pi i v\cdot x'}
 \sum_T c_v(T)\Phi_T(x)\dd v,
\]
where the individual wave packets are
\[
 \Phi_T(x)=E_{R,L_J}\psi_T(x)=r^{1/2}e^{2\pi i R x\cdot\gamma(\xi_T)}
 \widehat\psi\left(\frac{\ell_T(x_2)-x_1}{r}\right).
\]
Since $|x_1-\ell_T(x_2)|\sim\dist(x,T)$, for every $A>0$ we have
\begin{equation}\label{decay}
 |\Phi_T(x)|\lesssim_A r^{1/2}
 \left(1+\frac{\dist(x,T)}r\right)^{-A}.
\end{equation}
The spacing in $p_T$ gives $\sum_{\xi_T=\xi_J}|\Phi_T(x)|^2\lesssim r$ for each $J$, so $\sum_T|\Phi_T(x)|^2\lesssim1$ after summing over $J$. For $C$ sufficiently large, \eqref{decay} and Cauchy--Schwarz give
\[
 \sup_v\sup_{x\in B(0,2)}
 \sum_{|p_T|>C}|c_v(T)\Phi_T(x)|=\RapDec(R)\|f\|_2 .
\]
This leaves $O(r^{-2})$ wave packets.

To apply \eqref{sumh} and \eqref{short} to a subfamily $\mathcal T$ with coefficients $c(T)$, let
\[
 g_v=\sum_J\widehat\chi(v+\Delta_J)
        \sum_{T\in\mathcal T:\,\xi_T=\xi_J}c(T)\psi_T .
\]
Then $g_v$ is supported on the retained $16J$ and vanishes for $|v|\gg1$. Reversing \eqref{phase} gives
\begin{equation}\label{bessel}
 \chi(x')\sum_{T\in\mathcal T}c(T)\Phi_T(x)
 =\int_{\R^{d-1}}e^{2\pi i v\cdot x'}E_R g_v(x)\dd v .
\end{equation}
By bounded overlap and orthogonality on each $16J$ before multiplication by $\psi$,
\[
 \|g_v\|_2^2\lesssim\sum_J\left\|
 \sum_{T\in\mathcal T:\,\xi_T=\xi_J}c(T)\psi_T
 \right\|_2^2\lesssim\sum_{T\in\mathcal T}|c(T)|^2 .
\]

Fix $0<\eta<1/20$. On horizontal slices we use \cite[Lemma~3.3]{ZZsix}, which adapts the refined decoupling argument of \cite[Theorem~4.2]{GIOW}.

\begin{lemma}\label{lem:tangent}
Let $|z|\leqslant3$, $\#\mathcal T\lesssim r^{-2}$ and $M\geqslant1$. Suppose $\mathcal S$ is a family of grid squares of side $r$ in $[-4,4]^2$ whose centers $(x_{2,S},x_{1,S})$ satisfy
\[
 \#\{T\in\mathcal T:|x_{1,S}-\ell_T(x_{2,S})|
                       \leqslant R^\eta r\}\leqslant M.
\]
Then for $|a_T|\leqslant1$,
\begin{equation}\label{tangent}
 \int_{\bigcup\mathcal S}
 \left|\sum_{T\in\mathcal T}a_T\Phi_T(x_1,x_2,z)\right|^6
 \dd x_1\dd x_2
 \lesssim_\eta R^{-2+\eta}M^2\#\mathcal T .
\end{equation}
\end{lemma}

\begin{proof}
Use coordinates $(U,V)=(Rx_1,Rx_2)$ and write $u_T=R\ell_T(0)$. For $\xi_T=\xi_J$ we have
\[
 \Phi_T(x_1,x_2,z)
 =e^{2\pi i Rz\cdot\omega(\xi_T)}r^{-1/2}
 \int e^{2\pi i[U\xi+V(L_J(\xi))_2-u_T(\xi-\xi_T)]}
 \psi((\xi-\xi_T)/r)\dd\xi .
\]
Up to a constant phase this is a planar wave packet as in \cite[Definition~3.2]{ZZsix}. The spacings $r$ in $\xi_T$ and $1/(16r)$ in $u_T$ at fixed $\xi_T$ give $O(1)$ pairs per $r\times r^{-1}$ rectangle. The rescaled squares have side $r^{-1}$, $|V|\lesssim R$ and $\#\mathcal S+\#\mathcal T\lesssim R$. The multiplicity is still at most $M$, since every $T$ with $|U+V\varphi'(\xi_T)-u_T|\leqslant r^{-1-\eta}$ satisfies
\[
 |x_1-\ell_T(x_2)|\leqslant r^{1-\eta}\leqslant R^\eta r .
\]
Split the $\xi_T$ among $O(1)$ unit intervals and translate each interval to $[-1/2,1/2]$. This only introduces a common modulation on each piece, and the translated graphs retain uniform $C^2$ bounds and a common modulus of continuity for $\varphi''$. Now \cite[Lemma~3.3]{ZZsix} gives \eqref{tangent} since $\dd x_1\dd x_2=R^{-2}\dd U\dd V$ and $r^{-\eta}\leqslant R^\eta$.
\end{proof}

For an $r$-cube $Q$, write $Q\leftrightarrow T$ if $\dist(q_Q,T)\leqslant R^\eta r$. We keep $N$ fixed when passing to subfamilies.

\begin{lemma}\label{lem:refined}
Let $\#\mathcal T\leqslant N\lesssim r^{-2}$ and $M\geqslant1$. Suppose $Y\subset B(0,2)$ is a union of $r$-cubes $Q$ with $\#\{T\in\mathcal T:Q\leftrightarrow T\}\leqslant M$. Then for $|c(T)|\lesssim N^{-1/2}$,
\begin{equation}\label{refined}
 \int_Y\left|\sum_{T\in\mathcal T}c(T)\Phi_T(x)\right|^6\dd\nu(x)
 \lesssim_\eta R^{d-2-\alpha+\eta}(M/N)^2 .
\end{equation}
\end{lemma}

\begin{proof}
Let $Y_r$ be the $r$-neighborhood of $Y$ and $F=\sum_{T\in\mathcal T}c(T)\Phi_T$. At height $|z|\leqslant3$, each grid $r$-square $S$ meeting $Y_r$ has $|(x_{1,S},x_{2,S},z)-q_Q|\lesssim r$ for some $Q\subset Y$. If $|x_{1,S}-\ell_T(x_{2,S})|\leqslant R^{\eta/2}r$ then $\dist(q_Q,T)\leqslant R^{\eta/2}r+O(r)\leqslant R^\eta r$ for large $R$. Integrating \eqref{tangent} with $\eta/2$ in $z$ gives
\[
 \int_{Y_r}|F(x)|^6\dd x
 \lesssim_\eta R^{-2+\eta/2}N^{-3}M^2\#\mathcal T .
\]
By Cauchy--Schwarz, $\|F\|_\infty\lesssim1$. Since $\supp\widehat F\subset B(0,CR)$ and $Rr=R^{1/2}$, \eqref{smooth} gives
\[
 \begin{aligned}
 \int_Y |F|^6\dd\nu
 &\lesssim R^{d-\alpha}\int_{Y_r}|F|^6\dd x+\RapDec(R)\\
 &\lesssim_\eta R^{d-2-\alpha+\eta/2}N^{-3}M^2\#\mathcal T+\RapDec(R)\\
 &\lesssim_\eta R^{d-2-\alpha+\eta}(M/N)^2 .
 \end{aligned}\qedhere
\]
\end{proof}

\subsection{A Furstenberg estimate for marked points}
We use counting versions of Ren and Wang's definitions \cite[Definition~1.3 and p.~3]{RW}, with $0<s\leqslant n$ and uniform bounds as $r=R^{-1/2}\to0$.

\begin{definition}[Frostman set]\label{def:discrete-frostman}
A nonempty finite set $F\subset\R^n$ is \emph{$(r,s)$-Frostman}~if
\[
 \sup_{w\in\R^n}\#(F\cap B(w,\rho))\lessapprox\rho^s\#F,
 \quad r\leqslant\rho\leqslant1 .
\]
For a family of lines $x_1=a_1x_2+a_2$ we impose this condition on the set of pairs $(a_1,a_2)$.
\end{definition}

\begin{definition}[Katz--Tao set]\label{def:kt}
A nonempty finite set $F\subset\R^n$ is an \emph{$(r,s)$-Katz--Tao set} if
\[
 \sup_{w\in\R^n}\#(F\cap B(w,\rho))\lessapprox(\rho/r)^s,
 \quad r\leqslant\rho\leqslant1 .
\]
\end{definition}

The two conditions are equivalent when $\#F\approx r^{-s}$. We use the following consequence of Ren and Wang~\cite[Theorem~4.1]{RW}.

\begin{lemma}\label{lem:marks}
Let $0<s\leqslant t<1$ and let $\mathcal L$ be an $(r,t)$-Frostman family of lines $x_1=\ell_T(x_2)$ with bounded slopes and intercepts. Suppose $\mathcal P\subset(-1,1)^2$ is $r$-separated and each $T\in\mathcal L$ has an $(r,s)$-\mbox{Katz--Tao} set $\mathcal P_T\subset\mathcal P$ of $\approx r^{-s}$ marked points within distance $\lessapprox r$ of $\ell_T$. Then
\begin{equation}\label{furstenberg}
 \#\mathcal P\gtrapprox r^{-s-(s+t)/2}.
\end{equation}
\end{lemma}

\begin{proof}
Fix $T\in\mathcal L$ and let $D_T$ be a maximal $r$-separated subset of the $x_2$-projection of $\mathcal P_T$. Since the slopes are bounded, the marks above any interval $I$ of length $\rho\in[r,1]$ lie in $\lessapprox1$ disks of radius $\rho$. The Katz--Tao bound gives
\[
 \#(D_T\cap I)\leqslant
 \#\{(x_2,x_1)\in\mathcal P_T:x_2\in I\}
 \lessapprox(\rho/r)^s .
\]
The $r$-neighborhood of $D_T$ covers the projection, with $\lessapprox1$ marks per interval of radius $r$. Hence $\#D_T\approx r^{-s}$ and $D_T$ is $(r,s)$-Frostman.

As in \cite[Section~7.1, p.~29]{ZZpar}, associate to $\ell_T(m)=a_1m+a_2$ the dual point $b_T=(-a_1,a_2)$. The line through $b_T$ of slope $m\in D_T$ has intercept $\ell_T(m)$. A fixed translation and dilation place the $b_T$ in $(0,1)^2$, preserving slopes and inducing a bi-Lipschitz map on line parameters.

Let $\lambda=(\#\mathcal L)^{-1}\sum_T\delta_{b_T}$. Dyadic $r$-squares of mass below $r^3$ have total mass $O(r)$. Grouping the rest by mass gives a family $\mathcal B$ with $\lambda(B)\sim\lambda(\bigcup\mathcal B)/\#\mathcal B$ for $B\in\mathcal B$ and $\lambda(\bigcup\mathcal B)\gtrapprox1$. Thus
\[
 \frac{\#\{B\in\mathcal B:B\cap B(w,\rho)\ne\varnothing\}}{\#\mathcal B}
 \lesssim\frac{\lambda(B(w,\rho+2r))}{\lambda(\bigcup\mathcal B)}
 \lessapprox\rho^t,\quad r\leqslant\rho\leqslant1 .
\]
Choose one $b_T$ per square and retain $M=\min_T\#D_T\approx r^{-s}$ slopes at each. The $r$-separation of the slopes gives $M$ distinct dyadic $r$-tubes meeting the square. A disk of radius $\rho$ meets $\lessapprox\rho^s M$ of their parameter squares by the $(r,s)$-Frostman bound for $D_T$. For any $\eps>0$ these losses are admissible in \cite[Definition~3.1 and Theorem~4.1]{RW} for small $r$. In the original coordinates each $(m,\ell_T(m))$ lies within $\lessapprox r$ of a mark, so the theorem gives
\[
 \#\mathcal P
 \gtrapprox\big|\{(m,\ell_T(m)):T\in\mathcal L,\ m\in D_T\}\big|_r
 \gtrapprox M r^{-\min\{t,1,(s+t)/2\}}
 \approx r^{-s-(s+t)/2}.\qedhere
\]
\end{proof}

\subsection{The distribution of wave packets}
\begin{proof}[Proof of Proposition~\ref{prop:gain}]
Suppose \eqref{gain} fails for some $c_0>0$ and every $\sigma>0$. Along a sequence $\eta\to0^+$ choose arbitrarily large $R=R(\eta)$, admissible $\gamma,\nu$ and $L^2$-normalized $f_i$ supported in $c_0$-separated intervals such that
\begin{equation}\label{failure}
 \int |E_R f_1\,E_R f_2|\dd\nu\geqslant R^{-s-\eta/2}.
\end{equation}
Take $R^\eta$ larger than $(\log R)^{10}$ and the constant in \eqref{refined}. Along this sequence $R^{C\eta}\lessapprox1$ for every fixed~$C$.

Since $|\chi|\geqslant1$ on the projection of $\supp\nu$, the wave packet expansion and Fubini's theorem give, for some $|v_1|,|v_2|\lesssim1$,
\[
 R^{-s-\eta/2}\lesssim
 \int\prod_{i=1}^2\left|
 \sum_{|p_T|\leqslant C} c_{v_i}(T)\Phi_T(x)\right|\dd\nu(x),
\]
where $c_{v_i}(T)$ are the coefficients of $f_i$, henceforth denoted by $c(T)$. For large $R$ depending on $\eta$, \eqref{decay} with $A>110d/\eta$ gives
\[
 \sup_{x\in B(0,2)}
 \sum_{\dist(x,T)>R^\eta r/2}|c(T)\Phi_T(x)|
 \leqslant R^{-100d}.
\]
Discard $|c(T)|<R^{-100d}$ at cost $O(R^{-90d})$ and group the rest dyadically by modulus. Among the $O((\log R)^2)$ pairs of groups, choose $\mathcal T_1,\mathcal T_2$ of sizes $N_1,N_2$ so that the sums $F_i=\sum_{T\in\mathcal T_i}c(T)\Phi_T$ satisfy
\begin{equation}\label{families}
 \int |F_1F_2|\dd\nu\gtrsim R^{-s-\eta}.
\end{equation}
Within each group the moduli are comparable, so Parseval gives $|c(T)|\lesssim N_i^{-1/2}$. Enlarging the original intervals by $9r$ covers the corresponding $\supp\psi_T$ while retaining separation $c_0/2$.

For each dyadic cube $B$ of side $r\leqslant\rho\leqslant1$ meeting $\supp\nu$, let
\[
 a_i(B)=\frac1{N_i}\#\{T\in\mathcal T_i:\dist(q_B,T)\leqslant C R^\eta\rho\},
\]
with $C$ sufficiently large. Fix $T_i\in\mathcal T_i$. In each horizontal layer, the centers $q_B$ for which both $T_i$ are counted lie in two strips of width $O(R^\eta\rho)$. Their intersection contains $O(R^{2\eta})$ grid points since
\[
 |\varphi'(\xi_{T_1})-\varphi'(\xi_{T_2})|
 \sim|\xi_{T_1}-\xi_{T_2}|\gtrsim c_0 .
\]
Summing over $O(\rho^{2-d})$ layers and averaging over pairs gives
\begin{equation}\label{trans}
 \sum_{\ell(B)=\rho}a_1(B)a_2(B)\lesssim R^{2\eta}\rho^{2-d} .
\end{equation}

On $B\cap\supp\nu$ the wave packets not counted by $a_i(B)$ contribute $O(R^{-100d})$ to $F_i$. For the remaining family, \eqref{bessel} gives $\|g_v\|_2^2\lesssim a_i(B)$. Under $x=q_B+\rho y$ the image of $\nu|_B$ has Frostman constant $\leqslant\rho^\alpha$ and $g_v$ acquires the factor $e^{2\pi i R q_B\cdot\gamma(\xi)}$. By Minkowski and \eqref{sumh} with $\sigma=0$ at frequency $R\rho$,
\begin{equation}\label{local}
 \begin{aligned}
 \int_B|F_i|^2\dd\nu
 &\lesssim\rho^\alpha (R\rho)^{-s}\log(2R)\sup_v\|g_v\|_2^2+R^{-90d}\\
 &\lesssim R^{-s}\rho^{d-2+s}\log(2R)a_i(B)+R^{-90d}.
 \end{aligned}
\end{equation}
At $\rho=1$ this gives $\int|F_i|^2\dd\nu\lesssim R^{-s}\log(2R)$. On cubes meeting too many wave packets of the first family, \eqref{local} and \eqref{trans} give
\begin{align*}
 \sum_{\substack{\ell(B)=\rho\\a_1(B)>R^{6\eta}\rho^s}}
 \int_B |F_2|^2\dd\nu
 &\lesssim R^{-s-6\eta}\rho^{d-2}\log(2R)
     \sum_{\ell(B)=\rho}a_1(B)a_2(B)+R^{-80d}\\
 &\lesssim R^{-s-4\eta}\log(2R).
\end{align*}
By Cauchy--Schwarz and the global bound on $F_1$,
\[
 \sum_{r\leqslant\rho\leqslant1}
 \sum_{\substack{\ell(B)=\rho\\a_1(B)>R^{6\eta}\rho^s}}
 \int_B|F_1F_2|\dd\nu
 \lesssim R^{-s-2\eta}(\log R)^2.
\]
The same estimate holds with the families interchanged. Removing both collections of cubes from $\supp\nu$ leaves a set $X$ on which the lower bound in \eqref{families} still holds. Every dyadic cube $B$ of side $r\leqslant\rho\leqslant1$ meeting $X$ satisfies
\begin{equation}\label{good}
 a_i(B)\leqslant R^{6\eta}\rho^s,\quad i=1,2.
\end{equation}

To improve on $r^{-2s}$ in \eqref{furstenberg}, fix $s<t<1$. In the $(\xi_T,p_T)$-plane select the maximal dyadic squares $P$ satisfying
\begin{equation}\label{heavy}
 \#(\mathcal T_1\cap P)>R^{10\eta}N_1\rho^t,\quad r\leqslant\rho=\ell(P)\leqslant1 .
\end{equation}
For $F_P=\sum_{T\in\mathcal T_1\cap P}c(T)\Phi_T$, the functions $g_v$ in \eqref{bessel} are supported in a common interval of length $\rho+16r$ and satisfy $\|g_v\|_2^2\lesssim\#(\mathcal T_1\cap P)/N_1$. Using \eqref{bessel} also for $F_2$, we deduce from Minkowski's inequality and Lemma~\ref{lem:short} with separation $c_0/2$ that
\[
 \int|F_P F_2|^2\dd\nu\lesssim
 R^{-2s}\rho^{1-s}\log(2/\rho)\frac{\#(\mathcal T_1\cap P)}{N_1}.
\]
By disjointness, $\sum_P\#(\mathcal T_1\cap P)\leqslant N_1$.

Fix $x\in X$ and let $B$ be its $\rho$-cube. If $\ell(P)=\rho$ and $\dist(x,T)\leqslant R^\eta r$ for some $T\in\mathcal T_1\cap P$, then $a_1(B)$ counts every $T'\in\mathcal T_1\cap P$ since
\[
 \dist(q_B,T')\lesssim R^\eta r+|q_B-x|+|\xi_T-\xi_{T'}|+|p_T-p_{T'}|
 \lesssim R^\eta\rho .
\]
By disjointness, \eqref{good} and \eqref{heavy},
\[
 \#\{P:\ell(P)=\rho,\ \dist(x,T)\leqslant R^\eta r
       \text{ for some }T\in\mathcal T_1\cap P\}
 \leqslant\frac{N_1a_1(B)}{R^{10\eta}N_1\rho^t}
 \leqslant R^{-4\eta}\rho^{s-t}.
\]
All other squares of side $\rho$ contribute $O(R^{-100d})$ at $x$. Applying Cauchy--Schwarz first in $P$ and then in $x$, we obtain
\begin{align*}
 \int_X\left|\sum_{\ell(P)=\rho}F_P\right||F_2|\dd\nu
 &\lesssim R^{-2\eta}\rho^{(s-t)/2}
 \left(\sum_{\ell(P)=\rho}\int |F_P F_2|^2\dd\nu\right)^{1/2}+R^{-80d}\\
 &\lesssim R^{-s-2\eta}\rho^{(1-t)/2}\sqrt{\log(2/\rho)}+R^{-80d}.
\end{align*}
Since $t<1$, the sum over $\rho$ is $O_t(R^{-s-2\eta})$. Discard the selected wave packets without changing $N_i$, $a_i(B)$ or the coefficients. With $\mathcal T_1,F_1$ denoting the remaining family and sum, we still have
\[
 \int_X|F_1F_2|\dd\nu\gtrsim R^{-s-\eta}.
\]

A disk of radius $\rho$ meets $O(1)$ dyadic squares of side in $[\rho,2\rho)$. Each failed \eqref{heavy} or now contains no member of $\mathcal T_1$, so
\begin{equation}\label{parameter}
 \#(\mathcal T_1\cap B(w,\rho))\lessapprox N_1\rho^t,\quad
 r\leqslant\rho\leqslant1 .
\end{equation}
We now find $\approx N_1$ lines carrying $\approx r^{-s}$ marks each in one horizontal layer.

\needspace{8\baselineskip}
By \eqref{decay}, $r$-cubes with zero multiplicity in either family contribute $O(R^{-90d})$. Group the remaining cubes meeting $X$ by dyadic multiplicities $M_1,M_2$, so that within each group $\mathcal Q$,
\begin{equation*}
 M_i\leqslant\#\{T\in\mathcal T_i:Q\leftrightarrow T\}
 <2M_i,\quad Q\in\mathcal Q,\ i=1,2.\tag{U1}\label{U1}
\end{equation*}
For one of the $O((\log R)^2)$ groups, $Y=X\cap\bigcup_{Q\in\mathcal Q}Q$ satisfies
\begin{equation*}
 \int_Y|F_1F_2|\dd\nu\gtrapprox R^{-s}.\tag{U2}\label{U2}
\end{equation*}
By \eqref{U2} and Cauchy--Schwarz,
\[
 R^{-2s}\lessapprox\left(\int_Y |F_1F_2|\dd\nu\right)^2
 \leqslant\prod_{i=1}^2\int_Y |F_i|^2\dd\nu .
\]
At $\rho=1$, \eqref{local} gives $\int_Y |F_i|^2\dd\nu\lessapprox R^{-s}$ for each $i$. Hence both factors are $\approx R^{-s}$. H\"older and Lemma~\ref{lem:refined} on $\bigcup\mathcal Q\subset B(0,2)$ with $M=2M_i$ give
\[
 R^{-3s}\lessapprox\left(\int_Y|F_i|^2\dd\nu\right)^3
 \leqslant\nu(Y)^2\int_Y|F_i|^6\dd\nu
 \lessapprox\nu(Y)^2R^{-2s}(M_i/N_i)^2 .
\]
Thus $\nu(Y)M_i/N_i\gtrapprox r^s$. Since $\nu(Y)\lesssim1$ and $M_i/N_i\leqslant a_i(Q)\lessapprox r^s$ by \eqref{good}, we obtain
\begin{equation}\label{sat}
 M_i/N_i\approx r^s,\quad i=1,2.
\end{equation}
We also have $\nu(Y)\approx1$, so $\nu(Q)\lesssim r^\alpha$ implies $\#\mathcal Q\gtrapprox r^{-\alpha}$. Choose a height $z$ with the largest number of cubes, and let $\mathcal P$ consist of the projections $q=(x_2,x_1)$ of their centers $q_Q=(x_1,x_2,z)$. There are $O(r^{2-d})$ horizontal layers, so
\[
 \#\mathcal P\gtrsim r^{d-2}\#\mathcal Q\gtrapprox r^{d-2-\alpha}=r^{-2s}.
\]
Write $q\leftrightarrow T$ if $Q\leftrightarrow T$, in which case $|x_1-\ell_T(x_2)|\lesssim R^\eta r$. By \eqref{U1} each point belongs to at least $M_1M_2$ pairs of strips, each pair containing $O(R^{2\eta})$ points as in \eqref{trans}. Hence by \eqref{sat},
\begin{equation}\label{planarsize}
 r^{-2s}\lessapprox\#\mathcal P
 \lesssim R^{2\eta}\frac{N_1N_2}{M_1M_2}\lessapprox r^{-2s}.
\end{equation}

Fix $T\in\mathcal T_1$ and let $\mathcal P_T=\{q\in\mathcal P:q\leftrightarrow T\}$. Each mark is incident to at least $M_2$ transverse strips (Figure~\ref{fig:slice}).

\begin{sfdovpanel}
\centering
\slicegeometry
\caption{The marked $r$-squares incident to $T$ in a $\rho$-square. One transverse line is shown at each mark.}\label{fig:slice}
\end{sfdovpanel}

For a disk $B'$ of radius $r\leqslant\rho\leqslant1$ meeting $\mathcal P_T$, choose a cube $Q$ above a mark in $\mathcal P_T\cap B'$ and let $B$ be its dyadic ancestor of side in $[\rho,2\rho)$. Then $B$ meets $X$ and all centers over $\mathcal P_T\cap B'$ lie within $O(\rho)$ of $q_B$. Hence $a_2(B)$ counts every transverse strip incident to these marks. Counting incidences as in \eqref{trans} and using \eqref{good} and \eqref{sat}, we get
\[
 M_2\#(\mathcal P_T\cap B')\lesssim R^{2\eta} N_2a_2(B)
 \lessapprox N_2\rho^s\approx M_2(\rho/r)^s .
\]
Each nonempty $\mathcal P_T$ satisfies Definition~\ref{def:kt} and $\#\mathcal P_T\lessapprox r^{-s}$ by a finite covering. Conversely, \eqref{U1} and \eqref{planarsize} give
\[
 \sum_{T\in\mathcal T_1}\#\mathcal P_T
 \geqslant M_1\#\mathcal P\gtrapprox N_1r^{-s}.
\]
Dyadic pigeonholing yields $\mathcal L\subset\mathcal T_1$ with $\#\mathcal L\approx N_1$ and $\#\mathcal P_T\approx r^{-s}$ for every $T\in\mathcal L$.

By \eqref{slice:line}, the line parameters are given by the map
\[
 (\xi_T,p_T)\longmapsto(-\varphi'(\xi_T),p_T-z\cdot\omega'(\xi_T)),
\]
which is uniformly bi-Lipschitz since $\varphi''\sim1$ and $|\omega''|\lesssim1$. Hence \eqref{parameter} and $\#\mathcal L\approx N_1$ make the lines $(r,t)$-Frostman. Since $\mathcal P\subset(-1,1)^2$ is $r$-separated and $R^\eta r\lessapprox r$, Lemma~\ref{lem:marks} and \eqref{planarsize} give
\[
 r^{-2s}r^{-(t-s)/2}=r^{-s-(s+t)/2}
 \lessapprox\#\mathcal P\lessapprox r^{-2s}.
\]
This would imply $R^{(t-s)/4}\lessapprox1$, contrary to $t>s$.
\end{proof}

\subsection{The linear estimates}

\begin{proof}[Upper bounds in Theorems~\ref{thm:main}--\ref{thm:weighted}]
For $d-1\leqslant\alpha<d$, the sum in \eqref{sumh} is bounded since $\sigma>0$ by Proposition~\ref{prop:gain}. Restoring the Frostman constant gives
\begin{equation}\label{linear}
 \int |E_R f|^2\dd\nu
 \lesssim R^{-s}c_\alpha(\nu)\|f\|_2^2.
\end{equation}
At $\alpha=d$, $\dd\nu\lesssim c_d(\nu)\dd x$ by Lebesgue differentiation. Plancherel in $x_1$ gives
\[
 \int|E_R f|^2\dd\nu
 \lesssim c_d(\nu)\int_{[-C,C]^{d-1}}\!\int_\R
 |E_R f(x_1,x')|^2\dd x_1\dd x'
 \lesssim c_d(\nu) R^{-1}\|f\|_2^2 .
\]
This proves \eqref{extension} and hence \eqref{main}. The gain in \eqref{gain} fails at $\alpha=d$ since the $L^2$-normalized indicators of two separated intervals of length $c/R$ give $|E_R f_i|\sim R^{-1/2}$ on the unit ball for $c\ll1$.

For \eqref{energy} assume $0<I_\alpha(|\mu|)<\infty$ and let $U(x)=\int|x-y|^{-\alpha}\dd|\mu|(y)$, $\dd\nu=U^{-1}\dd|\mu|$. As in \eqref{potentialnorm}, $c_\alpha(\nu)\lesssim1$ and $\|\dd\mu/\dd\nu\|_{L^2(d\nu)}^2=I_\alpha(|\mu|)$. For $d-1<\alpha<d$, duality in \eqref{linear} yields
\[
 \int_0^1|\widehat\mu(R\gamma(\xi))|^2\dd\xi
 \lesssim R^{-s}c_\alpha(\nu)\left\|\frac{\dd\mu}{\dd\nu}\right\|_{L^2(d\nu)}^2
 \lesssim R^{-s}I_\alpha(|\mu|).
\]

At $\alpha=d-1$, let $A$ be a Borel subset of a box of dimensions $ha\times a\times\cdots\times a$ up to a bounded shear. For $ha\leqslant l\leqslant a$ we can cover $A$ by $O((a/l)^{d-1})$ sets of diameter $O(l)$. As in \eqref{boxenergy}, this gives
\[
 \log(2/h)a^{1-d}\nu(A)^2
 \lesssim I_{d-1}(\nu|_A)
 \leqslant \nu(A).
\]
Applying this to the preimage of $B(y,a)$ in \eqref{rescaledmeasure} gives
\[
 \widetilde\nu(B(y,a))\lesssim a^{d-1}/\log(2/h).
\]
Using this in \eqref{rescaledpair} and noting that $\log(2R)/\log(2/h)\lesssim1+j$ for $h\sim 2^jR^{-1/2}$, we get
\begin{align*}
 \int |E_R f|^2\dd\nu
 &\lesssim R^{-1/2}\|f\|_2^2
 \sum_{R^{-1/2}\leqslant h\leqslant1}
 \frac{(Rh^2)^{-\sigma}}{\log(2/h)}\\
 &\lesssim \frac{R^{-1/2}}{\log(2R)}\|f\|_2^2
 \sum_{j\geqslant0}(1+j)2^{-2j\sigma}
 \lesssim_\sigma \frac{R^{-1/2}}{\log(2R)}\|f\|_2^2.
\end{align*}
Duality now proves \eqref{energy} at $\alpha=d-1$.
\end{proof}

\section{Lower bounds}\label{sec:sharp}

\begin{proposition}\label{thm:sharpness}
Let $\gamma$ be as in Theorem~\ref{thm:main}.
\begin{enumerate}
\item For $0<\alpha\leqslant d$ there is an $\alpha$-Ahlfors regular probability measure $\nu$ on $B^d(0,1)$ such that for each $R\geqslant2$ some probability measure $\mu_R$ satisfies $\tfrac13\nu\leqslant\mu_R\leqslant3\nu$ and
\begin{equation}\label{generallower}
 \int_0^1|\widehat{\mu_R}(R\gamma(t))|^2\dd t
 \gtrsim_{\alpha,\gamma}
 R^{-\beta_d(\alpha)}L_{d,\alpha}^F(R).
\end{equation}
The same measure $\nu$ satisfies
\begin{equation}\label{weightlower}
 \|E_R\|_{L^2([0,1])\to L^2(d\nu)}^2
 \sim_{\alpha,\gamma}
 R^{-\beta_d(\alpha)}L_{d,\alpha}^F(R)
 \quad\text{for all }R\geqslant2.
\end{equation}

\item Given $0<\alpha<d$ and $R\geqslant2$, there exists a probability measure $\lambda_R$ supported in $B^d(0,1)$ with finite $\alpha$-energy such that
\begin{equation}\label{energylower}
 \int_0^1|\widehat{\lambda_R}(R\gamma(t))|^2\dd t
 \gtrsim_{\alpha,\gamma}
 R^{-\beta_d(\alpha)}L_\alpha^E(R)I_\alpha(\lambda_R).
\end{equation}
\end{enumerate}
\end{proposition}

Suppose that $\eta$ satisfies the determinant hypothesis of Theorem~\ref{thm:radial} and that $0<\alpha<d$. There is an $\alpha$-Ahlfors regular probability measure $\nu$ on $B^d(0,1)$ such that
\begin{equation}\label{coneflower}
 \int_1^2\int_0^1|\widehat\nu(Rs\eta(t))|^2\dd t\dd s
 \gtrsim R^{-\beta_{d-1}(\alpha)} L_{d-1,\alpha}^F(R)
\end{equation}
for all $R\geqslant2$. For each $R$, some probability measure $\lambda_R$ on $B^d(0,1)$ of finite $\alpha$-energy satisfies
\begin{equation}\label{coneelower}
 \int_1^2\int_0^1|\widehat{\lambda_R}(Rs\eta(t))|^2\dd t\dd s
 \gtrsim R^{-\beta_{d-1}(\alpha)} L_\alpha^E(R)I_\alpha(\lambda_R).
\end{equation}
At $\alpha=d$, \eqref{coneflower} holds with $\mu_R$ as in Proposition~\ref{thm:sharpness}\textup{(i)}, and the dependence on $R$ is necessary.

\subsection{Fourier mass on a line}

Fix $0<c<1/(100d)$. For $0<\theta\leqslant1$ let $\lambda_\theta$ be a $\theta$-Ahlfors regular probability measure on $[0,c]$, with $\lambda_1$ normalized Lebesgue measure. Suppressing the dependence on $c$ and the regularity constants, we have
\begin{equation}\label{fouriermass}
 A_\theta(T)=\int_0^T|\widehat{\lambda_\theta}(u)|^2\dd u\sim_\theta T^{1-\theta},
 \quad T\geqslant1 .
\end{equation}
Since $\tfrac12\mathbf1_{[-T/2,T/2]}(u)\leqslant(1-|u|/T)_+ \leqslant\mathbf1_{[-T,T]}(u)$, evenness and Fourier inversion give
\[
 A_\theta(T/2)\leqslant
 T\iint\left(\frac{\sin(\pi T(x-y))}{\pi T(x-y)}\right)^2
         \dd\lambda_\theta(x)\dd\lambda_\theta(y)
 \leqslant2A_\theta(T).
\]
The middle term is comparable to $T^{1-\theta}$. Restrict to $|x-y|\leqslant1/(2T)$ for the lower bound and use regularity on $|x-y|\leqslant1/T$ and the annuli $|x-y|\sim2^i/T$, $i\geqslant0$, for the upper bound. Comparing at $T$ and $2T$ proves \eqref{fouriermass}.

On $[0,1]$, $|\widehat{\lambda_\theta}|\sim1$ and $A_\theta(u)\sim u$. For $0<a<1$ and $T\geqslant1$, integration by parts gives
\begin{equation}\label{partial}
 \int_0^T|\widehat{\lambda_\theta}(u)|^2u^{a-1}\dd u
 =T^{a-1}A_\theta(T)+(1-a)\int_0^T A_\theta(u)u^{a-2}\dd u
 \sim_{a,\theta}1+\int_1^T u^{a-\theta-1}\dd u .
\end{equation}
Thus $a=\theta$ gives the logarithm in \eqref{main}. Both estimates are unchanged up to constants if the upper limit $T$ is replaced by $c_1T$ for fixed $c_1>0$.

\subsection{Translation in frequency}

To translate the curve while preserving positivity, fix $t_0\in[0,1]$ and a probability measure $\tau$ on $B^d(0,1)$. For $0\leqslant\phi<2\pi$ let
\[
 \dd\tau^{(\phi)}(x)=
 \left(1+\frac12\cos(2\pi R\gamma(t_0)\cdot x+\phi)\right)\dd\tau(x).
\]
Taking the first Fourier coefficient in $\phi$ gives
\[
 \frac1{2\pi}\int_0^{2\pi}\widehat{\tau^{(\phi)}}(R\gamma(t))e^{-i\phi}\dd\phi
 =\frac14\widehat\tau(R(\gamma(t)-\gamma(t_0))).
\]
Since $\tfrac12\tau\leqslant\tau^{(\phi)}\leqslant\tfrac32\tau$, $\mu_R=\tau^{(\phi)}/\|\tau^{(\phi)}\|$ satisfies $\tfrac13\tau\leqslant\mu_R\leqslant3\tau$. By Parseval's identity in $\phi$ and integration in $t$, some $\phi$ gives
\begin{equation}\label{modulation}
 \int_0^1|\widehat{\mu_R}(R\gamma(t))|^2\dd t
 \geqslant\frac1{36}\int_0^1|\widehat\tau(R(\gamma(t)-\gamma(t_0)))|^2\dd t .
\end{equation}
In particular, $c_\alpha(\mu_R)\leqslant3c_\alpha(\tau)$ and $I_\alpha(\mu_R)\leqslant9I_\alpha(\tau)$. For cones the same argument applies with $s\eta(t)$ in place of $\gamma(t)$ and any fixed vector in place of $\gamma(t_0)$.

\subsection{Products on the normal space}\label{sec:products}

For \eqref{generallower} and for \eqref{coneflower} with $\alpha\leqslant d-1$, write $\alpha=m+\theta$, $m=\lceil\alpha\rceil-1$, so $0<\theta\leqslant1$ and $\theta=1$ at integer $\alpha$.

Work to the right of $t_0$, reversing the parametrization if necessary. For curves let $F(t)=\gamma(t_0+t)-\gamma(t_0)$ and $j=d-m$, and for cones let $F(t)=\eta(t_0+t)$ and $j=d-1-m$. In both cases
\[
 W=\big(\operatorname{span}\{F^{(i)}(0):0\leqslant i<j\}\big)^{\perp}
\]
has dimension $m+1$. Choose an orthonormal basis $e,n_1,\ldots,n_m$ of $W$ with $e$ in the direction of $\operatorname{proj}_W F^{(j)}(0)$. For $0<t<c_0$, Taylor's formula gives
\begin{equation}\label{normalcoordinates}
 e\cdot F(t)\sim t\,e\cdot F'(t)\sim t^j,\quad
 |n_i\cdot F(t)|\lesssim t^{j+1}\quad(1\leqslant i\leqslant m).
\end{equation}
The product $\nu=\lambda_\theta\otimes\lambda_1^{\otimes m}$ in this basis is $\alpha$-Ahlfors regular, with
\[
 \widehat\nu(RsF(t))=
 \widehat{\lambda_\theta}(Rs e\cdot F(t))
 \prod_{i=1}^m\widehat{\lambda_1}(Rs n_i\cdot F(t)).
\]
Take $w=c_0$ if $m=0$ and $w=c_0 R^{-1/(j+1)}$ otherwise. For $1\leqslant s\leqslant2$ and $0\leqslant t\leqslant w$, \eqref{normalcoordinates} gives $Rs|n_i\cdot F(t)|\leqslant1$ if $c_0$ is small. Changing variables to $u=Rs e\cdot F(t)$ gives
\begin{equation}\label{productlower}
 \int_0^w|\widehat\nu(Rs F(t))|^2\dd t
 \gtrsim R^{-1/j}\int_0^{c_1 Rw^j}
 |\widehat{\lambda_\theta}(u)|^2u^{1/j-1}\dd u.
\end{equation}
Since $Rw^j\sim R$ for $m=0$ and $Rw^j\sim R^{1/(j+1)}$ otherwise, \eqref{partial} for $j\geqslant2$ and \eqref{fouriermass} for $j=1$ yield
\[
 \int_0^w|\widehat\nu(RsF(t))|^2\dd t
 \gtrsim
 \begin{cases}
 R^{-\theta}&m=0,\ \theta<1/j,\\
 R^{-(1+\theta)/(j+1)}&m\geqslant1,\ \theta<1/j,\\
 R^{-1/j}\log(2R)&j\geqslant2,\ \theta=1/j,\\
 R^{-1/j}&\theta>1/j\text{ or }j=\theta=1.
 \end{cases}
\]
Integrating in $s$ proves \eqref{coneflower}. For curves, take $s=1$ and apply \eqref{modulation} with $\tau=\nu$ to obtain \eqref{generallower}. Since $d\mu_R/d\nu\leqslant3$ and $\|\mu_R\|=1$, duality gives
\[
 \|E_R\|_{L^2([0,1])\to L^2(d\nu)}^2
 \geqslant
 \frac{\displaystyle\int_0^1|\widehat{\mu_R}(R\gamma(t))|^2\dd t}
 {\displaystyle\int |d\mu_R/d\nu|^2\dd\nu}
 \geqslant \frac13\int_0^1|\widehat{\mu_R}(R\gamma(t))|^2\dd t.
\]
Together with \eqref{extension}, this proves \eqref{weightlower}.

\subsection{The conical average above dimension \texorpdfstring{$d-1$}{d-1}}

For $\theta=\alpha-d+1\in(0,1)$ we construct a $\theta$-Ahlfors regular probability measure $\sigma$ on $[0,c]$ such that
\begin{equation}\label{bandmass}
 \int_{5T/4}^{7T/4}|\widehat\sigma(u)|^2\dd u\gtrsim_\theta T^{1-\theta},
 \quad T\geqslant1.
\end{equation}
Fix $M>1$ large. Choose $0\leqslant\phi\in C^\infty_c((5/4,7/4))$ positive on $[4/3,5/3]$ and finitely many $b_i>0$ with $[1,M]\subset\bigcup_i b_i[4/3,5/3]$. Let $\sigma_i$ be the images of $\lambda_\theta$ under $x\mapsto a_i+b_ix$, choosing $a_i$ so the supports are at least one unit apart. For $i\ne j$,
\[
 \left|\int \phi(u/T)\widehat{\sigma_i}(u)
             \overline{\widehat{\sigma_j}(u)}\dd u\right|
 \leqslant T\iint |\widehat\phi(T(x-y))|\dd\sigma_i(x)\dd\sigma_j(y)
 \lesssim_N T^{-N}.
\]
The covering and \eqref{fouriermass} give, for sufficiently large $M$,
\[
 \sum_i\int\phi(u/T)|\widehat{\sigma_i}(u)|^2\dd u
 =\int\sum_i b_i^{-1}\phi(v/(b_iT))|\widehat{\lambda_\theta}(v)|^2\dd v
 \gtrsim A_\theta(MT)-A_\theta(T)\gtrsim T^{1-\theta}.
\]
Normalizing $\sum_i\sigma_i$ and rescaling into $[0,c]$ gives a $\theta$-Ahlfors regular probability $\sigma$ satisfying \eqref{bandmass} for large $T$. Since $\widehat\sigma$ is entire and $\widehat\sigma(0)=1$, the integral is positive for every $T>0$. Compactness extends the bound to $T\geqslant1$, or to $T\geqslant T_0>0$ with a constant depending on $T_0$.

Fix $t_0\in(0,1)$ and let $T=R|\eta(t_0)|$, $e=\eta(t_0)/|\eta(t_0)|$. Take $\nu$ to be the product of $\sigma$ along $e$ and normalized volume on a small cube in $e^\perp$. If $|t-t_0|\leqslant c_0/R$, then $Rs|\eta(t)-(e\cdot\eta(t))e|\lesssim c_0$ for $1\leqslant s\leqslant2$. For small $c_0$ the Fourier transform of the transverse factor is therefore bounded away from zero. In the $e$ direction we have
\[
 [5T/4,7T/4]\subset [R e\cdot\eta(t),2R e\cdot\eta(t)].
\]
Changing variables to $u=Rs e\cdot\eta(t)$ and applying \eqref{bandmass}, we obtain
\[
 \int_1^2\int_0^1|\widehat\nu(Rs\eta(t))|^2\dd t\dd s
 \gtrsim R^{-2}\int_{5T/4}^{7T/4}|\widehat\sigma(u)|^2\dd u
 \gtrsim R^{-2} T^{1-\theta}\sim R^{-1-\theta}.
\]

At $\alpha=d$, take normalized volume $\nu$ on a small cube. Applying \eqref{modulation} with translation vector $\tfrac32\eta(t_0)$ gives $\tfrac13\nu\leqslant\mu_R\leqslant3\nu$ and, for small $c_0$,
\begin{align*}
 \int_1^2\int_0^1|\widehat{\mu_R}(Rs\eta(t))|^2\dd t\dd s
 &\gtrsim \iint_{\substack{|s-3/2|\leqslant c_0/R\\
                        |t-t_0|\leqslant c_0/R}}
 |\widehat\nu(R(s\eta(t)-\tfrac32\eta(t_0)))|^2\dd t\dd s
 \gtrsim R^{-2}.
\end{align*}

For a fixed $d$-Frostman measure $\mu$, however, $\widehat\mu\in L^2(\R^d)$. Let $\rho$ be the image of $\dd t\dd s$ under $(t,s)\mapsto s\eta(t)$ on $[0,1]\times[1,2]$. Since $0\notin\supp\rho$, \eqref{smooth} gives
\[
 R^2\int|\widehat\mu(Rx)|^2\dd\rho(x)
 \lesssim\int\frac{|\widehat\mu(y)|^2}{(1+\dist(y,R\supp\rho))^{d+1}}\dd y
 \to0
\]
by dominated convergence.

\subsection{Examples of finite energy}

For finite $\alpha$-energy we need a box of dimension $m+1>\alpha$. We now take $m=\lfloor\alpha\rfloor$ and $\theta=\alpha-m$, so $\theta=0$ at integer $\alpha$. For $0<h\leqslant1$ let $\tau_h$ be normalized volume on a $ch\times c\times\cdots\times c$ box in an $(m+1)$-plane with one vertex at the origin. For $x\in\supp\tau_h$ and $0<l\leqslant1$ we have
\[
 \tau_h(B(x,l))\sim l^m\min\{1,l/h\}.
\]
Integrating this estimate in $l$ gives
\begin{equation}\label{thinenergy}
 I_\alpha(\tau_h)\sim 1+h^{-1}\int_0^h l^{-\theta}\dd l+
              \int_h^1 l^{-1-\theta}\dd l
 \sim_\alpha
 \begin{cases}
 h^{-\theta}&0<\theta<1,\\
 \log(2/h)&\theta=0 .
 \end{cases}
\end{equation}

Let $j=d-m$ for curves and $j=d-1-m$ for cones. If $j\geqslant1$, place the box in the space $W$ of Section~\ref{sec:products} with its short side along $e$. For $1\leqslant s\leqslant2$ and $0\leqslant t\leqslant c_0(Rh)^{-1/j}$, \eqref{normalcoordinates} gives
\[
 \sup_{x\in\supp\tau_h} Rs|x\cdot F(t)|
 \lesssim Rht^j+\mathbf1_{\{m>0\}}Rt^{j+1}\lesssim c_0^j
\]
provided $h\geqslant R^{-1/(j+1)}$ for $m>0$, or $h\geqslant R^{-1}$ for $m=0$. Thus $|\widehat{\tau_h}(RsF(t))|\gtrsim1$ throughout this interval for small $c_0$.

Choose $h=1$ if $\theta\geqslant1/j$ and the smallest admissible $h$ otherwise. Using \eqref{thinenergy}, we obtain
\begin{align*}
 \frac{1}{I_\alpha(\tau_h)}\int_0^{c_0}|\widehat{\tau_h}(RsF(t))|^2\dd t
 &\gtrsim \frac{(Rh)^{-1/j}}{I_\alpha(\tau_h)}\sim
 \begin{cases}
 R^{-\alpha}&m=0,\ \theta<1/j,\\
 R^{-(1+\theta)/(j+1)}L_\alpha^E(R)&m\geqslant1,\ \theta<1/j,\\
 R^{-1/j}&\theta\geqslant1/j.
 \end{cases}
\end{align*}
At $s=1$, \eqref{modulation} gives \eqref{energylower} with $I_\alpha(\lambda_R)\leqslant9I_\alpha(\tau_h)$, proving Proposition~\ref{thm:sharpness}. For cones, integration in $s$ gives \eqref{coneelower} with $\lambda_R=\tau_h$.

For cones with $m=d-1$, take $h=R^{-1}$ and the short side parallel to $\eta(t_0)$. For small $c$, $|\widehat{\tau_h}(Rs\eta(t))|\gtrsim1$ when $|t-t_0|\leqslant c_0/R$ and $1\leqslant s\leqslant2$. By \eqref{thinenergy},
\[
 \int_1^2\int_0^1|\widehat{\tau_h}(Rs\eta(t))|^2\dd t\dd s
 \gtrsim R^{-1}\sim R^{-1-\theta} L_\alpha^E(R)I_\alpha(\tau_h),
\]
as required in \eqref{coneelower}.

\subsection{Fewer independent derivatives}\label{sec:ranklower}

Let $q=d-r>0$, with $r\geqslant2$ for curves and $r\geqslant3$ for cones. If $m\geqslant q+1$ and $j\geqslant1$, \eqref{normalcoordinates} still holds since $j+1\leqslant r$ for curves and $j+1\leqslant r-1$ for cones. The cone examples for $\alpha>d-1$ and the energy example at $\alpha=d-1$ use only one derivative. This covers $\alpha>q+1$ and the energy bound at $\alpha=q+1$.

For $\alpha=q+\theta$, $0<\theta\leqslant1$, take $m=q$ in Section~\ref{sec:products}. Now $j=r$ for curves and $j=r-1$ for cones. Taylor's formula still gives $e\cdot F(t)\sim t\,e\cdot F'(t)\sim t^j$, but in the remaining directions we only have
\[
 \max_{1\leqslant i\leqslant q}|n_i\cdot F(t)|=o(t^j).
\]
This suffices to take $w=c_0R^{-1/j}$ in \eqref{productlower}, which gives
\[
 \int_0^{c_0 R^{-1/j}}|\widehat\nu(RsF(t))|^2\dd t
 \gtrsim R^{-1/j},\quad 1\leqslant s\leqslant2.
\]
This proves the Frostman lower bound for $\theta>1/j$. For $1/j\leqslant\theta<1$, normalized volume on a small cube in $W$ has finite $(q+\theta)$-energy and gives the same bound since $R|\operatorname{proj}_W F(t)|\lesssim c_0^j$.

At $\theta=1/j$, fix $A\geqslant2$ and take $w=A R^{-1/j}$. For $R$ sufficiently large depending on $A$,
\[
 R\max_i\sup_{0\leqslant t\leqslant w}|n_i\cdot F(t)|\leqslant1/2 .
\]
Thus \eqref{productlower} and \eqref{partial} give, for the same $\nu$ and every $s\in[1,2]$,
\begin{equation}\label{largeA}
 R^{1/j}\int_0^w|\widehat\nu(RsF(t))|^2\dd t
 \gtrsim \int_0^{c_1 A^j}|\widehat{\lambda_{1/j}}(u)|^2u^{1/j-1}\dd u
 \gtrsim\log A .
\end{equation}
As $A$ is arbitrary, $R^{-1/j}$ alone cannot suffice in the Frostman estimate. For curves, \eqref{modulation} rules out $\beta'=1/r$ in \eqref{eq:F-decay}, though the supremum is $1/r$ since $\log(2R)\lesssim_\eps R^\eps$.

If $F\in C^{j,\eps}$, then $|n_i\cdot F(t)|\lesssim t^{j+\eps}$. Taking $w=c_0R^{-1/(j+\eps)}$ gives
\[
 R^{1/j}\int_0^w|\widehat\nu(RsF(t))|^2\dd t
 \gtrsim \log(2+Rw^j)\sim_\eps\log(2R).
\]
Thus the full logarithm is sharp, also in \eqref{weightlower} for curves.

For the remaining exponents, sharpness for the class follows from
\[
 \gamma(t)=(t,\ldots,t^r,0,\ldots,0),\quad
 \eta(t)=(1,t,\ldots,t^{r-1},0,\ldots,0).
\]
For $\alpha=q+\theta$, $0<\theta\leqslant1/j$, take $\mu=\sigma\otimes\lambda_1^{\otimes q}$, using the examples in dimension $r$ for $\sigma$. The averages are unchanged and $c_{q+\theta}(\mu)\lesssim c_\theta(\sigma)$. Integrating in the last $q$ coordinates gives
\[
 I_{q+\theta}(\mu)\lesssim\iint\int_{\R^q}
 \frac{\dd z\dd\sigma(x)\dd\sigma(y)}
 {(|x-y|^2+|z|^2)^{(q+\theta)/2}}
 \lesssim I_\theta(\sigma).
\]
For $\alpha\leqslant q$, the Fourier transform of any $\alpha$-Ahlfors regular probability on $\{0\}^r\times[0,c]^q$ equals one on $\R^r\times\{0\}^q$. Normalized volume on this cube has finite $\alpha$-energy for $\alpha<q$. At $\alpha=q$ extend the cube by $c/R$ in the first coordinate and take normalized volume $\mu$ on the resulting box. Since $Rx_1\leqslant c$ on $\supp\mu$, \eqref{thinenergy} gives
\[
 \int_0^1|\widehat\mu(R\gamma(t))|^2\dd t
 \gtrsim 1\sim \frac{I_q(\mu)}{\log(2R)}.
\]
On the cone, $Rs x\cdot\eta(t)=Rs x_1\leqslant2c$ for $1\leqslant s\leqslant2$, so
\[
 \int_1^2\int_0^1|\widehat\mu(Rs\eta(t))|^2\dd t\dd s
 \gtrsim 1\sim \frac{I_q(\mu)}{\log(2R)}.
\]

For cones of rank $r=2$, take $\eta(t)=(1,t,0,\ldots,0)$ and normalized volume $\mu$ on $[0,c/R]^2\times[0,c]^q$. Since $Rs|x\cdot\eta(t)|\leqslant4c$ on $\supp\mu$ for $s\in[1,2]$ and $t\in[0,1]$,
\[
 \int_1^2\int_0^1|\widehat\mu(Rs\eta(t))|^2\dd t\dd s
 \gtrsim1.
\]
For $\alpha=q+b$ with $0<b\leqslant2$, the bound
\[
 \mu(B(x,l))\lesssim l^q\min\{1,(Rl)^2\}
 \leqslant R^b l^{q+b},\quad 0<l\leqslant1,
\]
gives $c_{q+b}(\mu)\lesssim R^b$ and, for $0<b<2$,
\[
 I_{q+b}(\mu)\lesssim_b R^2\int_0^{1/R}l^{1-b}\dd l+
 \int_{1/R}^1 l^{-1-b}\dd l\lesssim_b R^b .
\]

\section{Sharpness for a fixed measure}\label{sec:avoid}

The modulation in \eqref{modulation} depends on $R$. The next proposition identifies when it can be omitted.

\begin{proposition}\label{prop:fixedmeasure}
Let $\gamma$ and $\alpha$ be as in Theorem~\ref{thm:fixed}. There exists an $\alpha$-Ahlfors regular probability $\nu$ supported in $B^d(0,1)$ satisfying \eqref{generallower} with $\mu_R=\nu$ for all $R\geqslant2$ if and only if \eqref{position} fails.

Under the hypotheses of Theorem~\ref{thm:other} with $\alpha=q+1/r$, there exists such a probability satisfying
\begin{equation}\label{diverge}
 R^{1/r}\int_0^1|\widehat\nu(R\gamma(t))|^2\dd t
 \to\infty\quad\text{as }R\to\infty
\end{equation}
if and only if $\gamma(t_0)\in V_{r-1}(t_0)$ for some $t_0\in[0,1]$.
\end{proposition}

\subsection{The lower bounds}

Write $\alpha=m+\theta$ with $m=\lceil\alpha\rceil-1$, $0<\theta\leqslant1$ and $k=d-m$. If $\gamma(t_0)\in V_{k-1}(t_0)$, the product measure $\nu$ of Section~\ref{sec:products} is supported in $V_{k-1}(t_0)^\perp$, so
\[
 \widehat\nu(R\gamma(t_0+t))
 =\widehat\nu(R(\gamma(t_0+t)-\gamma(t_0))).
\]
Thus \eqref{productlower} and Section~\ref{sec:ranklower} give \eqref{generallower} with $\mu_R=\nu$. At $\alpha=q+1/r$, even for $C^r$ curves, \eqref{largeA} holds for each fixed $A$ and all sufficiently large $R$. Letting $A\to\infty$ gives \eqref{diverge}.

For $0<\alpha<1/d$, choose an interior point $t_0$ where $\gamma(t_0)$ and $\gamma'(t_0)$ are independent. Otherwise $\gamma/|\gamma|$ would be locally constant wherever defined, contradicting $\rank(\gamma',\gamma'')=2$. For a unit vector $e\perp\gamma(t_0)$ with $e\cdot\gamma'(t_0)>0$, take $\nu$ to be the image of $\lambda_\alpha$ under $u\mapsto ue$. By \eqref{fouriermass},
\[
 \int_0^1|\widehat\nu(R\gamma(t))|^2\dd t
 \gtrsim R^{-1}\int_0^{c_0R}|\widehat{\lambda_\alpha}(u)|^2\dd u
 \gtrsim R^{-\alpha}.
\]
These lower bounds persist after averaging over $[R,2R]$, so an upper bound for the radial average will give the converse.

\subsection{The gain from radial integration}

Assume \eqref{position}. By homogeneity and the approximation in Section~\ref{sec:middle}, we may take $\mu$ of bounded density with $c_\alpha(\mu)\|\mu\|=1$. Since $k-1=d-\lceil\alpha\rceil$, \eqref{position} and the rank hypothesis give
\[
 \rank(\gamma,\gamma',\ldots,\gamma^{(k-1)})
 =\rank(\gamma',\ldots,\gamma^{(k)})=k.
\]

If $k=1$, then $\alpha>d-1$ and $\inf|\gamma|>0$. Let $u=\gamma/|\gamma|$. At any point where $u'(t)=0$, the curvature assumption gives
\[
 u''(t)=|\gamma(t)|^{-1}\operatorname{proj}_{u(t)^\perp}\gamma''(t)\ne0 .
\]
Applying the first or second derivative sublevel estimate in one coordinate on each of finitely many arcs gives
\[
 |\{t:|u(t)-v|\leqslant l\}|\lesssim l^{1/2},\quad 0<l\leqslant1.
\]
Since $|s\gamma(t)|\gtrsim1$, the condition $|s\gamma(t)-x|\leqslant l\ll1$ implies
\[
 \left|u(t)-\frac{x}{|x|}\right|\lesssim l .
\]
For each such $t$, the admissible $s$ satisfy $\big|s-|x|/|\gamma(t)|\big|\lesssim l$. Thus the image of $\dd s\dd t$ is $3/2$-Frostman. By \eqref{surface},
\[
 \int_1^2\int_0^1|\widehat\mu(Rs\gamma(t))|^2\dd t\dd s\lesssim R^{d-3/2-\alpha}
 =R^{-(1+\theta)/2-\theta/2}.
\]

For $k\geqslant2$ and $\theta\geqslant1/k$, take sections of codimension $m$. Applying \eqref{firstkernel} to the cone generated by $\gamma$ with $b=1/(k-1)$ gives
\begin{equation}\label{positionlarge}
 \begin{aligned}
 &\int_1^2\int_0^1|\widehat\mu(Rs\gamma(t))|^2\dd t\dd s\lesssim R^{-\theta}+R^{-1/(k-1)}
 \sum_{R^{-1}\leqslant u\lesssim1}u^{\theta-1/(k-1)}
 \lesssim
 \begin{cases}
 R^{-1/k}&\theta=1/k,\\
 R^{-1/k-\kappa}&\theta>1/k
 \end{cases}
 \end{aligned}
\end{equation}
for some $\kappa>0$. At $\theta=1/k$, \eqref{positionlarge} saves the logarithm and, when $\alpha=q+1/r$, rules out \eqref{diverge} even for $C^r$ curves.

Suppose $k\geqslant2$ and $\theta<1/k$. Then $m\geqslant1$ by \eqref{position}, and $m\geqslant q+1$ in Theorem~\ref{thm:other}. In either case $\gamma',\ldots,\gamma^{(k+1)}$ are independent.

If $\gamma(t_0)\notin V_k(t_0)$, then $\gamma,\ldots,\gamma^{(k)}$ are independent on a short interval $J$ about $t_0$. On sections of codimension $m-1$, \eqref{firstkernel} with $b=1/k$ gives
\[
 \int_1^2\int_J|\widehat\mu(Rs\gamma(t))|^2\dd t\dd s
 \lesssim R^{-1-\theta}+R^{-1/k}
 \sum_{R^{-1}\leqslant u\lesssim1}u^{1+\theta-1/k}
 \lesssim R^{-1/k}.
\]
This suffices since $\beta_d(\alpha)=(1+\theta)/(k+1)<1/k$.

If $\gamma(t_0)\in V_k(t_0)$, write
\begin{equation}\label{relation}
 \gamma(t_0)=\sum_{i=1}^k a_i\gamma^{(i)}(t_0).
\end{equation}
By \eqref{position}, $a_k\ne0$. Choose the coordinates in \eqref{sliceCS} so that $\gamma_A',\ldots,\gamma_A^{(k+1)}$ remain independent near $t_0$ on sections of codimension $m-1$. By \eqref{relation}, $D(t)=\det(\gamma_A(t),\ldots,\gamma_A^{(k)}(t))$ satisfies $D(t_0)=0$ and
\begin{align*}
 |D'(t_0)|
 &=|\det(\gamma_A,\ldots,\gamma_A^{(k-1)},\gamma_A^{(k+1)})(t_0)|=|a_k|\,|\det(\gamma_A',\ldots,\gamma_A^{(k+1)})(t_0)|\gtrsim1.
\end{align*}
Let $b(t)$ be a $C^1$ unit normal to $\gamma_A,\ldots,\gamma_A^{(k-1)}$ on a common neighborhood of $t_0$. Since $D$ has a simple zero at $t_0$ and $\gamma_A,\ldots,\gamma_A^{(k-1)}$ are uniformly independent,
\begin{equation}\label{normalfreeze}
 |b(t)\cdot\gamma_A^{(k)}(t)|\sim |D(t)|\sim|t-t_0|.
\end{equation}
Differentiating $|b|^2=1$ and $b\cdot\gamma_A^{(i)}=0$ for $0\leqslant i<k$ gives $b'\perp b,\gamma_A,\ldots,\gamma_A^{(k-2)}$ and
\[
 b'\cdot\gamma_A^{(k-1)}=-b\cdot\gamma_A^{(k)} .
\]
Integrating $|b'(t)|\lesssim|t-t_0|$ now gives $|b(t)-b(t_0)|\lesssim |t-t_0|^2$.

Let $P_v(t)=v\cdot\gamma_A(t)$ with $1/2\leqslant|v|\leqslant1$. If at some $t$
\[
 \max_{0\leqslant i<k}|P_v^{(i)}(t)|\leqslant h^2,\quad |P_v^{(k)}(t)|\leqslant h,
\]
then $v=(v\cdot b(t))b(t)+O(h^2)$ with $|v\cdot b(t)|\sim1$. The bound on $P_v^{(k)}$ and \eqref{normalfreeze} imply $|t-t_0|\lesssim h$. Substituting this into the estimate for $b(t)-b(t_0)$ gives
\[
 \dist(v,\R b(t_0))\lesssim h^2 .
\]
For the radial kernel $K_0$ with phase $sP_v(t)$, the derivative tests in Lemma~\ref{lem:kernel} now give, for $\lambda\geqslant1$ and $\lambda^{-1/(k+1)}\leqslant h\leqslant1$,
\[
 |K_0(\lambda v)|\lesssim
 \begin{cases}
 \lambda^{-1/(k+1)}&\text{for all }v,\quad 1/2\leqslant|v|\leqslant1,\\
 (\lambda h)^{-1/k}&\text{if }\dist(v,\R b(t_0))>Ch^2 .
 \end{cases}
\]
Indeed, some $|P_v^{(i)}|$, $1\leqslant i\leqslant k+1$, is bounded below. When only the last derivative is large, the same Rolle argument applies.

Let $\sigma=(|\mu|)_{A,z}$ and $a=\alpha-(m-1)=1+\theta$. Partition the section into cubes of side $\sim uh^2$. Since $W_{a,uh^2}\gtrsim(uh^2)^{-a}$ on $Q-Q$ by Section~\ref{sec:slicing},
\begin{align*}
 (\sigma\times\sigma)&
 \{\dist(x-y,\R b(t_0))\leqslant Cuh^2,\ |x-y|\sim u\}\\
 &\quad\leqslant
 \sum_{\substack{\ell(Q)=\ell(Q')\sim uh^2\\
 \dist(Q,Q')\lesssim u\\
 \dist(Q-Q',\R b(t_0))\lesssim uh^2}}
 \frac{\sigma(Q)^2+\sigma(Q')^2}{2}
 \lesssim \frac{u}{uh^2}
 \sum_{\ell(Q)\sim uh^2}\sigma(Q)^2\\
 &\quad\lesssim h^{-2}(uh^2)^a
 \sum_{\ell(Q)\sim uh^2}
 \iint_{Q\times Q}W_{a,uh^2}(x-y)\dd\sigma(x)\dd\sigma(y)
 \lesssim u^a h^{2\theta}\D_{a,uh^2}(\sigma;1).
\end{align*}

By \eqref{densityslice} and \eqref{Dcontrol},
\[
 \E_A\int_{\R^{m-1}}\D_{a,uh^2}(\sigma;1)\dd z
 \lesssim \D_{\alpha,uh^2}(|\mu|;1)
 \lesssim c_\alpha(\mu)\|\mu\|=1.
\]
On a short interval $J$ about $t_0$, \eqref{sliceCS} and the summation in \eqref{shell} with $\lambda=Ru$ give
\begin{align*}
 \int_1^2\int_J|\widehat\mu(Rs\gamma(t))|^2\dd t\dd s
 &\lesssim R^{-a}
 +\sum_{R^{-1}\leqslant u\lesssim1}u^a(Ru)^{-1/k}
 \sum_{(Ru)^{-1/(k+1)}\leqslant h\leqslant1}h^{2\theta-1/k}\\
 &\lesssim R^{-\min\{1/k,(1+2\theta)/(k+1)\}}\log(2R).
\end{align*}
Both exponents exceed $\beta_d(\alpha)$. A finite cover of $[0,1]$ gives \eqref{radialgain} and completes the proofs of Theorem~\ref{thm:fixed} and Proposition~\ref{prop:fixedmeasure}.

\needspace{22\baselineskip}
\subsection{A fixed measure of finite energy}

The boxes in \eqref{thinenergy} may depend on $R$ even when $\gamma(0)=0$. As in that construction, we now take $\theta=0$ at integer $\alpha$.

\begin{proposition}\label{prop:fixedenergy}
Let $\gamma$ be as in Theorem~\ref{thm:main} and $0<\alpha<d$. Write $m=\lfloor\alpha\rfloor$, $\theta=\alpha-m$ and $j=d-m$. Consider measures $\mu$ supported in $B^d(0,1)$ with $I_\alpha(|\mu|)<\infty$.
\begin{enumerate}
\item If $j\theta<1$, then every such $\mu$ satisfies
\begin{equation}\label{energysmall}
 \int_0^1|\widehat\mu(R\gamma(t))|^2\dd t
 =o\big(R^{-\beta_d(\alpha)}L_\alpha^E(R)\big).
\end{equation}
\item If $j\theta\geqslant1$, a fixed probability measure of finite $\alpha$-energy attains the bound in \eqref{energylower} along an unbounded sequence of radii. A single such measure can attain it for every $R\geqslant2$ if and only if $\gamma(t_0)\in V_{j-1}(t_0)$ for some $t_0$. If there is no such $t_0$, every $\mu$ as above satisfies
\[
 \int_1^2\int_0^1|\widehat\mu(Rs\gamma(t))|^2\dd t\dd s=o(R^{-1/j}).
\]
\end{enumerate}
Under the hypotheses of Theorem~\ref{thm:other}, the same conclusions hold for $\alpha\geqslant q=d-r$, with $\beta_d(\alpha)$ replaced by $\alpha-q$ when $q\leqslant\alpha<q+1/r$.
\end{proposition}

\begin{proof}
Take $q=d-r$, allowing $r=d$. We start with \textup{(ii)}. Since $j\theta\geqslant1$, we have $j\geqslant2$ and the exponent in \eqref{energy} is $1/j$. Fix $t_0$ and let $W=V_{j-1}(t_0)^\perp$. Normalized volume on a small cube in $W$ has finite $\alpha$-energy since $\dim W=m+1>\alpha$. For $|t-t_0|\leqslant c_0 R^{-1/j}$,
\[
 R|\operatorname{proj}_W(\gamma(t)-\gamma(t_0))|
 \lesssim R|t-t_0|^j\leqslant c_0^j .
\]
If $\gamma(t_0)\in V_{j-1}(t_0)$, the Fourier transform of this measure is bounded away from zero on the arc for $c_0$ small, giving \eqref{energylower} for every $R\geqslant2$.

Now suppose $\gamma(t)\notin V_{j-1}(t)$ for every $t$. Choose the first axis of the cube along $\operatorname{proj}_W\gamma(t_0)$ and replace normalized length in this coordinate by the law of $c\sum_{i\geqslant1}\xi_i N^{-i}$, where the $\xi_i$ are independent and uniform on $\{0,\ldots,N-2\}$. Choose $N$ so that $\log(N-1)/\log N>\theta$. Each basic interval of length $cN^{-i}$ has mass $(N-1)^{-i}$, so the product $\nu$ is Frostman of exponent $m+\log(N-1)/\log N>\alpha$ and has finite $\alpha$-energy. For $R_n=N^n/(c|\operatorname{proj}_W\gamma(t_0)|)$,
\[
 |\widehat\nu(R_n\gamma(t_0))|
 =\prod_{i=1}^\infty
 \left|\frac1{N-1}\sum_{a=0}^{N-2}e^{-2\pi ia/N^i}\right|>0 .
\]
No factor vanishes and each differs from one by $O_N(N^{-2i})$. By the projection bound and Lipschitz continuity of $\widehat\nu$ on $W$, this lower bound persists for $|t-t_0|\leqslant c_0R_n^{-1/j}$. Hence
\[
 \int_0^1|\widehat\nu(R_n\gamma(t))|^2\dd t\gtrsim R_n^{-1/j}.
\]

On the other hand, $\gamma,\ldots,\gamma^{(j-1)}$ are independent, so \eqref{firstkernel} on sections of codimension $m$ gives
\begin{align*}
 &R^{1/j}\int_1^2\int_0^1|\widehat\mu(Rs\gamma(t))|^2\dd t\dd s\lesssim
 \iint \frac{R^{1/j}}{|x-y|^{m}(1+R|x-y|)^{1/(j-1)}}
      \dd|\mu|(x)\dd|\mu|(y)\to0 .
\end{align*}
The limit follows by dominated convergence with majorant $C|x-y|^{-\alpha}$ since $\theta\geqslant1/j$. This rules out a lower bound at all large radii.

For \textup{(i)}, suppose $j\theta<1$. If $m=q$ and $\theta>0$, then \eqref{firstkernel} and dominated convergence give
\[
 R^\theta\int_0^1|\widehat\mu(R\gamma(t))|^2\dd t
 \lesssim\iint |x-y|^{-\alpha}
 \frac{(R|x-y|)^\theta}{(1+R|x-y|)^{1/j}}\dd|\mu|(x)\dd|\mu|(y)
 \to0 .
\]
For $\alpha=q>0$, restrict the sum in Section~\ref{sec:first} to the $\gtrsim\log R$ scales $R^{-1}\leqslant l\leqslant R^{-1/2}$. For $u>0$,
\[
 \sum_{R^{-1}\leqslant l\leqslant R^{-1/2}}l^{-q}(1+u/l)^{-q-1/j}
 \lesssim u^{-q}\min\{1,(R^{1/2}u)^{-1/j}\}.
\]
Thus dominated convergence again gives
\begin{align*}
 &\log R\int_0^1|\widehat\mu(R\gamma(t))|^2\dd t\lesssim\iint |x-y|^{-q}
 \min\{1,(R^{1/2}|x-y|)^{-1/j}\}\dd|\mu|(x)\dd|\mu|(y)\to0.
\end{align*}

For $m>q$ we localize the energy. With $\delta=1/10$ as in Section~\ref{sec:slicing}, define
\[
 U_{a,b}^\sigma(x)=\int |x-y|^{-a}\min\{1,(b/|x-y|)^\delta\}\dd\sigma(y)
\]
and let $I_a(\sigma;b)=\int U_{a,b}^\sigma\dd\sigma$. By dominated convergence, $I_\alpha(|\mu|;b)\to0$ as $b\to0^+$. The proofs of \eqref{densityslice} and \eqref{densityproj} still apply since the kernel increases by at most a factor $O(l^{-a-\delta})$ when $|Pv|\sim l|v|$ and $l\leqslant1$. Comparing kernels gives $\D_{a,b}(\sigma;1)\leqslant I_a(\sigma;b)$. Summing over $h'$ yields
\begin{equation}\label{truncated}
 \sum_{h'\leqslant\sqrt h}\D_{a,uh'}(\sigma;1)
 \lesssim I_a(\sigma;u\sqrt h).
\end{equation}
For $\alpha\leqslant d-1$ the ball estimate in Section~\ref{sec:middle} applied to both powers $\alpha$ and $\alpha+\delta<d$ gives $I_\alpha(|\mu|*\phi_\epsilon;b)\lesssim I_\alpha(|\mu|;b)$ uniformly in $b,\epsilon$. Thus we may again assume bounded density in this range.

Suppose $q+1\leqslant\alpha<d-1$. On sections $\sigma=(|\mu|)_{A,z}$ of codimension $m-1$ we have $a=1+\theta$. For $a=1$, sum \eqref{Nmass} over $h\leqslant h'\leqslant\sqrt h$. Since $\mathcal N_h\subseteq\mathcal N_{h'}$, \eqref{truncated} gives
\[
 \log(2/h)(\sigma\times\sigma)\{x-y\in u\mathcal N_h\}
 \lesssim u\sum_{h\leqslant h'\leqslant\sqrt h}
 \D_{1,uh'}(\sigma;1)
 \lesssim u I_1(\sigma;u\sqrt h).
\]
For $a>1$ it suffices to use \eqref{Nmass} at width $h$ and $\D_{a,uh}(\sigma;1)\leqslant I_a(\sigma;u\sqrt h)$. In both cases averaging as in \eqref{densityslice} gives
\[
 \E_A\int_{\R^{m-1}}
 (\sigma\times\sigma)\{x-y\in u\mathcal N_h\}\dd z
 \lesssim u^a h^{a-1}L_\alpha^E(1/h)I_\alpha(|\mu|;u\sqrt h).
\]
Let $h_0=(Ru)^{-1/(j+1)}$ and $\kappa=1/j-\theta>0$. At $h\sim2^ih_0$ the weight in \eqref{shell} satisfies
\[
 u^a(Ru)^{-1/j}h^{\theta-1/j}
 \sim R^{-\beta_d(\alpha)}u^{a-\beta_d(\alpha)}2^{-i\kappa}.
\]
Moreover, for $i\geqslant0$,
\[
 \frac{L_\alpha^E(1/h)}{L_\alpha^E(R)}
 \leqslant 1+\frac{\max\{\log(Rh),0\}}{\log(2/h)}
 \lesssim 1+|\log u|+i .
\]
Combining the annular estimates with \eqref{near}, we obtain
\begin{align*}
 &\frac{R^{\beta_d(\alpha)}}{L_\alpha^E(R)}
   \int_0^1|\widehat\mu(R\gamma(t))|^2\dd t\lesssim R^{\beta_d(\alpha)-a}\log(2R) I_\alpha(|\mu|)\\
   &\qquad\qquad\qquad\qquad\qquad\qquad+
 \sum_{R^{-1}\leqslant u\lesssim1}
 \sum_{\substack{i\geqslant0\\2^ih_0\leqslant1}}
 u^{a-\beta_d(\alpha)}(1+|\log u|+i)2^{-i\kappa}
 I_\alpha(|\mu|;u\sqrt{2^ih_0}).
\end{align*}
For fixed $u,i$ the last energy tends to zero. Replacing it by $I_\alpha(|\mu|)$ gives a summable majorant since $a>\beta_d(\alpha)$ and $\kappa>0$. This proves \eqref{energysmall}.

Finally, suppose $d-1\leqslant\alpha<d$. Fix $0<b<1/2$ and let $U=U_{\alpha,b}^{|\mu|}$ and $\dd\nu=U^{-1}\dd|\mu|$. As in \eqref{potentialnorm}, we have $c_\alpha(\nu)\lesssim_b1$ and
\[
 \left\|\frac{\dd\mu}{\dd\nu}\right\|_{L^2(d\nu)}^2=I_\alpha(|\mu|;b).
\]
For $h\ll b^2$ the image measure in \eqref{rescaledmeasure} satisfies, uniformly in $b$,
\[
 \widetilde\nu(B(y,l))\lesssim h^{\alpha-d+1}l^\alpha L_\alpha^E(1/h),
 \quad l\lesssim1 .
\]
For $\alpha>d-1$ the covering in \eqref{rescaledmeasure} suffices, since $U\gtrsim(hl)^{-\alpha}|\mu|(B)$ on each ball $B$ of radius $O(hl)\ll b$. At $\alpha=d-1$ the preimage of $B(y,l)$ lies in a box $P$ of dimensions $hl\times l\times\cdots\times l$ up to a bounded shear. Restricting the covering argument in \eqref{boxenergy} to $hl\leqslant v\leqslant\min\{l,cb\}$ gives
\[
 l^{1-d}\nu(P)^2
 \sum_{hl\leqslant v\leqslant\min\{l,c b\}}1
 \lesssim\iint_{\substack{x,y\in P\\|x-y|\leqslant b}}
 |x-y|^{1-d}\dd\nu(x)\dd\nu(y)
 \lesssim\nu(P).
\]
There are $\gtrsim\log(2/h)$ scales since $h\ll b^2$, so $\widetilde\nu(B(y,l))\leqslant\nu(P)\lesssim l^{d-1}/\log(2/h)$.

Use the resulting ball bounds in \eqref{rescaledpair} for $h\ll b^2$. For the other widths Proposition~\ref{prop:gain} gives
\[
 c_\alpha(\nu)\sum_{b^2\lesssim h\leqslant1}(Rh^2)^{-\sigma}
 \lesssim_b R^{-\sigma}.
\]
By \eqref{sumh} and the summation after \eqref{linear},
\[
 \int|E_R f|^2\dd\nu
 \lesssim R^{-\beta_d(\alpha)}
 \big(L_\alpha^E(R)+C_b R^{-\sigma}\big)\|f\|_2^2 .
\]
By duality,
\[
 \limsup_{R\to\infty}\frac{R^{\beta_d(\alpha)}}{L_\alpha^E(R)}
 \int_0^1|\widehat\mu(R\gamma(t))|^2\dd t
 \lesssim I_\alpha(|\mu|;b).
\]
Letting $b\to0^+$ proves \eqref{energysmall}.
\end{proof}

\begin{proposition}\label{prop:fixedconeenergy}
Let $\eta$ satisfy the determinant hypothesis of Theorem~\ref{thm:radial} and let $0<\alpha<d$. Write $m=\lfloor\alpha\rfloor$, $\theta=\alpha-m$ and $j=d-1-m$. Consider measures $\mu$ supported in $B^d(0,1)$ with $I_\alpha(|\mu|)<\infty$.
\begin{enumerate}
\item If $j\theta<1$, then every such $\mu$ satisfies
\begin{equation}\label{conefixedsmall}
 \int_1^2\int_0^1|\widehat\mu(Rs\eta(t))|^2\dd t\dd s
 =o\big(R^{-\beta_{d-1}(\alpha)}L_\alpha^E(R)\big).
\end{equation}
\item If $j\theta\geqslant1$, a fixed probability measure of finite $\alpha$-energy attains the bound in \eqref{coneelower} for every $R\geqslant2$.
\end{enumerate}
Under the rank $r$ hypothesis of Theorem~\ref{thm:radial} with $r\geqslant3$, the same conclusions hold for $\alpha\geqslant q=d-r$, with $\beta_{d-1}(\alpha)$ replaced by $\alpha-q$ when $q\leqslant\alpha<q+1/(r-1)$.
\end{proposition}

\begin{proof}
Take $q=d-r$, allowing $r=d$. For \textup{(ii)}, $j\theta\geqslant1$ implies $2\leqslant j\leqslant r-1$. Let $\mu$ be normalized volume on a small cube about the origin in $W=\operatorname{span}\{\eta(0),\ldots, \eta^{(j-1)}(0)\}^\perp$. Then $I_\alpha(\mu)<\infty$ since $\dim W=m+1>\alpha$. For $1\leqslant s\leqslant2$ and $0\leqslant t\leqslant c_0R^{-1/j}$, Taylor's formula gives
\[
 Rs|\operatorname{proj}_W\eta(t)|\lesssim Rt^j\lesssim c_0^j.
\]
For small $c_0$ we have $|\widehat\mu(Rs\eta(t))|\gtrsim1$ there, whence
\[
 \int_1^2\int_0^1|\widehat\mu(Rs\eta(t))|^2\dd t\dd s
 \gtrsim R^{-1/j}=R^{-\beta_{d-1}(\alpha)}L_\alpha^E(R).
\]

For \textup{(i)}, suppose $j\theta<1$. If $m=q$, apply \eqref{firstkernel} with $b=1/(r-1)=1/j$ as in Proposition~\ref{prop:fixedenergy}, restricting to $R^{-1}\leqslant l\leqslant R^{-1/2}$ at $\alpha=q$. This gives
\[
 \int_1^2\int_0^1|\widehat\mu(Rs\eta(t))|^2\dd t\dd s
 =
 \begin{cases}
 o(R^{-\theta})&0<\theta<1/j,\\
 o(1/\log R)&\theta=0.
 \end{cases}
\]
For $d-1<\alpha<d$, \eqref{surface} gives
\[
 R^{\alpha-d+2}\int_1^2\int_0^1|\widehat\mu(Rs\eta(t))|^2\dd t\dd s
 \lesssim\iint R^\alpha(1+R|x-y|)^{-2d}\dd|\mu|(x)\dd|\mu|(y)
 \to0
\]
by dominated convergence with majorant $|x-y|^{-\alpha}$.

For $q+1\leqslant\alpha<d-1$ we use the sections of codimension $m-1$ and the bound with $a=1+\theta$ from Proposition~\ref{prop:fixedenergy}. At $\alpha=d-1$ we have $j=0$ and take three-dimensional sections, so $a=2$. For a measure $\sigma$ in $\R^3$ we need \eqref{intshell} with the truncated energy $I_2(\sigma;u\sqrt h)$.

Let $b=u\sqrt h$, $U=U_{2,b}^\sigma$ and $\dd\nu=U^{-1}\dd\sigma$. For a box $P$ of dimensions $l\times l\times le$, $0<e\leqslant1$, suppose first that $l\leqslant b$. Since $|x-y|\lesssim b$ on $P\times P$, symmetrization and \eqref{boxenergy} give
\[
 l^{-2}\log(2/e)\nu(P)^2\lesssim I_2(\nu|_P)
 \lesssim\int_P U^{-2}U\dd\sigma=\nu(P).
\]
The inequality $\log(2/h)/\log(2/e)\lesssim_\delta(1+e/h)^\delta$ yields \eqref{boxgrowth} with $C_\nu\lesssim1/\log(2/h)$. If $l>b$, then
\[
 \nu(P)\lesssim l^2(l/b)^\delta
 =l^2h^{\delta/2}(l/(uh))^\delta
 \lesssim \frac{l^2}{\log(2/h)}(l/(uh))^\delta.
\]
Thus \eqref{shellop} with $f=g=U$ gives
\[
 (\sigma\times\sigma)\{x-y\in\C_{u,h}\}
 \lesssim\frac{u^2h}{\log(2/h)}\int U^2\dd\nu
 =\frac{u^2h}{\log(2/h)}I_2(\sigma;u\sqrt h).
\]

For $q+1\leqslant\alpha\leqslant d-1$, averaging over projections and sections as in Proposition~\ref{prop:inc} and \eqref{densityslice} gives, with $\sigma=(|\mu|)_{A,z}$,
\[
 \E_A\int(\sigma\times\sigma)\{x-y\in u\mathcal N_h\}\dd z
 \lesssim u^a h^{a-1}L_\alpha^E(1/h)I_\alpha(|\mu|;u\sqrt h).
\]
For $j\geqslant2$ we sum \eqref{shell} as for curves, with $h_0=(Ru)^{-1/(j+1)}$ and $\kappa=1/j-\theta$. For $j=0,1$ we have $\beta_{d-1}(\alpha)=a/2$ and take $\kappa=4-a$. At $h\sim2^i(Ru)^{-1/2}$ the weight in \eqref{radialshell} satisfies
\[
 u^a(Ru)^{-2}h^{a-4}
 \sim R^{-a/2}u^{a/2}2^{-i\kappa}.
\]
Since $\kappa>0$ and $a>\beta_{d-1}(\alpha)$ in both cases, dominated convergence as in Proposition~\ref{prop:fixedenergy} proves \eqref{conefixedsmall}.
\end{proof}

\subsection{Intermediate logarithmic growth}

The rate in \eqref{diverge} depends on the contact of $\gamma$ with $V_r(0)$ when $\gamma(0)=0$.

\begin{proposition}\label{prop:intermediate}
Let $2\leqslant r<d$, $\alpha=d-r+1/r$ and $0<\tau<1$. There exist a curve $\gamma\in C^r([0,1],\R^d)$ with $\gamma(0)=0$, $\rank(\gamma',\ldots,\gamma^{(r)})=r$ everywhere, and an $\alpha$-Ahlfors regular probability $\nu$ supported in $B^d(0,1)$ such that
\begin{equation}\label{interlower}
 \int_0^1|\widehat\nu(R\gamma(t))|^2\dd t
 \sim_\tau R^{-1/r}(\log R)^\tau,\quad R\geqslant2 .
\end{equation}
Every finite complex measure $\mu$ supported in $B^d(0,1)$ satisfies
\begin{equation}\label{interupper}
 \int_1^2\int_0^1|\widehat\mu(Rs\gamma(t))|^2\dd t\dd s
 \lesssim_\tau R^{-1/r}(\log R)^\tau c_\alpha(\mu)\|\mu\|,\quad R\geqslant2 .
\end{equation}
\end{proposition}

\begin{proof}
Up to rescaling $[0,c_0]$ to $[0,1]$, take $\gamma(0)=0$ and
\[
 \gamma(t)=(t,t^2,\ldots,t^r,t^r B(t),0,\ldots,0),\quad t>0,
\]
where $B(t)=\exp(-(\log(e/t))^\tau)$. On dyadic intervals the variation of $B$ is controlled by $Q(t)=tB'(t)=\tau(\log(e/t))^{\tau-1}B(t)$. All positive-order derivatives of $\log Q$ with respect to $\log t$ tend to zero as $t\to0^+$. Thus $t^i B^{(i)}(t)=O_i(Q(t))$ for $1\leqslant i\leqslant r$. Since $Q(t)\leqslant B(t)$, the product rule gives
\[
 (t^rB(t))^{(i)}=O_i(t^{r-i}B(t)).
\]
It follows that $\gamma\in C^r$, and the first $r$ coordinates give the rank condition.

Take the product $\nu$ of $\lambda_{1/r}$ in coordinate $r$ and normalized length in each of the last $d-r$ coordinates, with the others zero. Let $l=R^{-1/r}$ and enlarge $[0,l]$ to $[0,Al]$ with $A=B(l)^{-1/(2r)}$. For $R\gg_\tau1$ we have $Al<c_0$. Since $Q(t)/B(t)\leqslant1$, $B(Al)\leqslant A B(l)$ and
\[
 Rt^rB(t)\leqslant A^{r+1}B(l)\leqslant1,\quad 0\leqslant t\leqslant Al .
\]
Hence $|\widehat{\lambda_1}(Rt^rB(t))|\gtrsim1$. With $u=Rt^r$, \eqref{partial} gives
\[
 \int_0^{Al}|\widehat\nu(R\gamma(t))|^2\dd t
 \gtrsim l\int_0^{A^r}|\widehat{\lambda_{1/r}}(u)|^2u^{1/r-1}\dd u
 \gtrsim l\log A\sim_\tau l(\log R)^\tau .
\]
Conversely, $B(t)\geqslant B(l)$ for $t\geqslant l$. Using $|\widehat{\lambda_1}(u)|\lesssim(1+|u|)^{-1}$ and \eqref{fouriermass} gives
\begin{align*}
 \int_0^{c_0}|\widehat\nu(R\gamma(t))|^2\dd t
 &\lesssim l+l\int_1^\infty
 \frac{|\widehat{\lambda_{1/r}}(u)|^2u^{1/r-1}}{(1+uB(l))^2}\dd u\\
 &\lesssim l+l\sum_{i\geqslant0}(1+2^iB(l))^{-2}
 \lesssim l\log(2/B(l))\sim_\tau l(\log R)^\tau .
\end{align*}

This proves \eqref{interlower}. For \eqref{interupper}, let $\pi$ project onto the first $r+1$ coordinates. Inside the unit ball, the preimage of a $\rho$-ball, $\rho\leqslant1$, is covered by $O(\rho^{r+1-d})$ balls of radius $O(\rho)$. Consequently, for $a=1+1/r$,
\[
 c_a(\pi_\#\mu)\lesssim c_\alpha(\mu).
\]
Since $\gamma$ lies in the first $r+1$ coordinates, projection preserves the average, and $\|\pi_\#\mu\|\leqslant\|\mu\|$. We continue to write $\mu$ for the projected measure. By approximation and homogeneity we may assume that $\mu$ has bounded density in $\R^{r+1}$ and $c_a(\mu)=1$. Then
\[
 \int_1^2\int_0^l|\widehat\mu(Rs\gamma(t))|^2\dd t\dd s
 \leqslant l\|\mu\|^2\lesssim l\|\mu\|.
\]
For $l\leqslant h\leqslant c_0$ we claim that
\begin{equation}\label{arcgain}
 \int_1^2\int_{h/2}^h|\widehat\mu(Rs\gamma(t))|^2\dd t\dd s
 \lesssim l(1+Rh^rQ(h))^{-\kappa}\|\mu\|
\end{equation}
for some $\kappa>0$.

Let $t=hv$ and $b=h^rQ(h)$. After the shear $x_r\mapsto x_r+B(h)x_{r+1}$ the phase divided by $Rsv$ is
\begin{equation}\label{arcphase}
 \sum_{i=1}^r h^ix_i v^{i-1}+b x_{r+1} f_h(v),
\end{equation}
where $f_h(v)=v^{r-1}(B(hv)-B(h))/Q(h)$. With $\rho=sv$ we have $\dd t\dd s=(h/v)\dd v\dd\rho$ on $1/2\leqslant v\leqslant1$, $v\leqslant\rho\leqslant2v$. The bounds on the logarithmic derivatives of $Q$ give
\[
 f_h(v)=v^{r-1}\int_1^v\frac{Q(hu)}{Q(h)}\frac{\dd u}u
 \to v^{r-1}\log v\quad\text{in }C^r([1/4,2]).
\]
Let $G_h(v)=(1,v,\ldots,v^{r-1},f_h(v))$. Since $(v^{r-1}\log v)^{(r)}=(r-1)!/v$, for sufficiently small $c_0$ and all $h\leqslant c_0$ we have
\[
 |\det(G_h,\ldots,G_h^{(r)})|\gtrsim1.
\]
Choose nonnegative smooth cutoffs $\chi,\psi$ supported in $(1/4,2)$ and $(0,\infty)$ with $\chi(v)\psi(\rho)\geqslant1$ on the integration region. Let $\sigma$ be the total variation of the sheared measure and let
\[
 K_h(z)=\iint e^{-2\pi iR\rho
  (\sum_{i=1}^r h^iz_i v^{i-1}+b z_{r+1} f_h(v))}
  \chi(v)\psi(\rho)\dd v\dd\rho .
\]
Since $h/v\leqslant2h$, expanding the square gives
\[
 \int_1^2\int_{h/2}^h|\widehat\mu(Rs\gamma(t))|^2\dd t\dd s
 \leqslant2h\iint |K_h(x-y)|\dd\sigma(x)\dd\sigma(y).
\]
If $M(z)=\max_{1\leqslant i\leqslant r}h^i|z_i|\leqslant m$, then $z$ lies within $O(m/h^r)$ of the last axis. Covering this tube by balls gives
\begin{equation}\label{arctube}
 (\sigma\times\sigma)\{M(x-y)\leqslant m\}
 \lesssim (m/h^r)^{a-1}\|\mu\|.
\end{equation}

For $M(z)>C\max\{b,R^{-1}\}$, divide \eqref{arcphase} with $x=z$ by $M(z)$. The largest polynomial coefficient then has modulus one. By the nonvanishing of the Wronskian of $1,v,\ldots,v^{r-1}$ and uniform $C^r$ bounds, some derivative of order $0,\ldots,r-1$ is bounded away from zero on each of a bounded number of subintervals. The perturbation is $O(b/M(z))$ in $C^r$, so Section~\ref{sec:first} gives
\[
 |K_h(z)|\lesssim (RM(z))^{-1/(r-1)} .
\]
Summing dyadically by \eqref{arctube} gives
\begin{align*}
 \iint_{M(x-y)>C\max\{b,R^{-1}\}}
 |K_h(x-y)|\dd\sigma(x)\dd\sigma(y)
 &\lesssim \|\mu\|\sum_{m\gtrsim\max\{b,R^{-1}\}}
 (Rm)^{-1/(r-1)}(m/h^r)^{1/r}\\
 &\lesssim \|\mu\|(Rh^r)^{-1/r}(1+Rb)^{1/r-1/(r-1)}.
\end{align*}
If $Rb\leqslant1$, then $|K_h|\lesssim1$ and \eqref{arctube} give
\[
 \iint_{M(x-y)\leqslant C/R}|K_h(x-y)|\dd\sigma(x)\dd\sigma(y)
 \lesssim(\sigma\times\sigma)\{M(x-y)\leqslant C/R\}
 \lesssim(Rh^r)^{-1/r}\|\mu\|.
\]

For $Rb>1$ and $M(z)\leqslant Cb$, use the dilation
\[
 D(x)=(hx_1/b,h^2x_2/b,\ldots,h^rx_r/b,x_{r+1}).
\]
The preimage of a ball of radius $\rho$ lies in a box of length $2\rho$ and transverse widths at most $2\rho b/h^r$. Thus for $\widetilde\sigma=D_\#\sigma$,
\[
 c_a(\widetilde\sigma)\lesssim(h^r/b)(b/h^r)^a=(b/h^r)^{1/r}.
\]
Here $|Dz|\lesssim1$ and $K_h$ becomes the radial kernel for $G_h$ at frequency $Rb$. By $C^r$ convergence, \eqref{shell}, \eqref{radialshell} and \eqref{near} apply uniformly with $k=r$, $\iota=0$, $g=1$. Only bounded separations occur, regardless of the diameter of $\supp\widetilde\sigma$. Here $a\notin\mathcal F_r$ and
\[
 \beta_r(a)=\min\{(1+1/r)/r,1/(r-1)\}=1/r+1/r^2.
\]
Summing in the separation as in Section~\ref{sec:middle} gives
\[
 \iint_{M(x-y)\leqslant Cb}|K_h(x-y)|\dd\sigma(x)\dd\sigma(y)
 \lesssim (Rb)^{-\beta_r(a)}c_a(\widetilde\sigma)\|\mu\|
 \lesssim (Rh^r)^{-1/r}(Rb)^{-1/r^2}\|\mu\| .
\]
The two regions together give
\[
 h\iint |K_h(x-y)|\dd\sigma(x)\dd\sigma(y)
 \lesssim h(Rh^r)^{-1/r}(1+Rb)^{-1/r^2}\|\mu\|
 =l(1+Rb)^{-1/r^2}\|\mu\|.
\]
This proves \eqref{arcgain} with $\kappa=1/r^2$. Since $Q$ is increasing and $Rl^r=1$, summing \eqref{arcgain} yields
\begin{align*}
 \int_1^2\int_0^{c_0}|\widehat\mu(Rs\gamma(t))|^2\dd t\dd s
 &\lesssim l\|\mu\|\left(1+\sum_{i\geqslant0}
 (1+2^{ir}Q(l))^{-\kappa}\right)\\
 &\lesssim l\|\mu\|\log(2/Q(l))
 \lesssim_\tau R^{-1/r}(\log R)^\tau\|\mu\|.
\end{align*}
Rescaling the interval and restoring the Frostman constant give \eqref{interupper}.
\end{proof}

\par\endgroup

\textbf{AI assistance.} The authors acknowledge the use of OpenAI tools for language editing, \LaTeX{} formatting, organization, and assistance with mathematical derivations and proof checks. The authors take full responsibility for all mathematical statements and proofs and for the final manuscript.


\begin{thebibliography}{GIOW20}
\raggedright
\bibitem[CHL17]{CHL}
Y.~Choi, S.~Ham and S.~Lee, \emph{Averaged decay estimates for Fourier transforms of measures over curves with nonvanishing torsion}, J. Fourier Anal. Appl. \textbf{23} (2017), no.~5, \href{https://doi.org/10.1007/s00041-016-9497-3}{1028--1061}.

\bibitem[Erd04]{Erd}
M.~B.~Erdo\u{g}an, \emph{A note on the Fourier transform of fractal measures}, Math. Res. Lett. \textbf{11} (2004), no.~2--3, \href{https://doi.org/10.4310/MRL.2004.v11.n3.a3}{299--313}.

\bibitem[EO13]{EO}
M.~B.~Erdo\u{g}an and D.~M.~Oberlin, \emph{Restricting Fourier transforms of measures to curves in $\R^2$}, Canad. Math. Bull. \textbf{56} (2013), no.~2, \href{https://doi.org/10.4153/CMB-2011-171-5}{326--336}.

\bibitem[GIOW20]{GIOW}
L.~Guth, A.~Iosevich, Y.~Ou and H.~Wang, \emph{On Falconer's distance set problem in the plane}, Invent. Math. \textbf{219} (2020), no.~3, \href{https://doi.org/10.1007/s00222-019-00917-x}{779--830}.

\bibitem[Mar87]{Mar}
J.~M.~Marstrand, \emph{Packing circles in the plane}, Proc. London Math. Soc. (3) \textbf{55} (1987), no.~1, \href{https://doi.org/10.1112/plms/s3-55.1.37}{37--58}.

\bibitem[Mat87]{Mat}
P.~Mattila, \emph{Spherical averages of Fourier transforms of measures with finite energy; dimensions of intersections and distance sets}, Mathematika \textbf{34} (1987), no.~2, \href{https://doi.org/10.1112/S0025579300013462}{207--228}.

\bibitem[OO15]{OO}
D.~Oberlin and R.~Oberlin, \emph{Application of a Fourier restriction theorem to certain families of projections in $\R^3$}, J. Geom. Anal. \textbf{25} (2015), no.~3, \href{https://doi.org/10.1007/s12220-014-9480-7}{1476--1491}.

\bibitem[OV20]{OV}
T.~Orponen and L.~Venieri, \emph{Improved bounds for restricted families of projections to planes in $\R^3$}, Int. Math. Res. Not. \textbf{2020}, no.~19, \href{https://doi.org/10.1093/imrn/rny193}{5797--5813}.

\bibitem[Ort26]{Ort}
A.~Ortiz, \emph{A sharp weighted Fourier extension estimate for the cone in $\R^3$ based on circle tangencies}, J. Anal. Math. \textbf{159} (2026), no.~2, \href{https://doi.org/10.1007/s11854-026-0448-x}{747--800}.

\bibitem[RW23]{RW}
K.~Ren and H.~Wang, \emph{Furstenberg sets estimate in the plane}, \href{https://arxiv.org/abs/2308.08819v3}{arXiv:2308.08819v3}, 2023 (revised 2025).

\bibitem[Sch98]{Sch}
W.~Schlag, \emph{A geometric proof of the circular maximal theorem}, Duke Math. J. \textbf{93} (1998), no.~3, \href{https://doi.org/10.1215/S0012-7094-98-09318-8}{505--533}.

\bibitem[Ste93]{Stein}
E.~M.~Stein, \emph{Harmonic Analysis: Real-Variable Methods, Orthogonality, and Oscillatory Integrals}, Princeton Mathematical Series, vol.~43, \href{https://press.princeton.edu/books/hardcover/9780691032160/harmonic-analysis}{Princeton University Press}, Princeton, NJ, 1993.

\bibitem[Wol99]{Wol}
T.~Wolff, \emph{Decay of circular means of Fourier transforms of measures}, Int. Math. Res. Not. \textbf{1999}, no.~10, \href{https://doi.org/10.1155/S1073792899000288}{547--567}.

\bibitem[ZZ26a]{ZZpar}
Y.~Zhao and Y.~Zhao, \emph{Sharp Fourier decay of fractal measures on the paraboloid in $\R^3$}, \href{https://arxiv.org/abs/2612.20943v1}{arXiv:2612.20943v1}, 2026.

\bibitem[ZZ26b]{ZZsix}
Y.~Zhao and Y.~Zhao, \emph{Sharp $L^6$ Fourier estimates for Frostman measures on planar curves}, \href{https://arxiv.org/abs/2612.20912v1}{arXiv:2612.20912v1}, 2026.
\end{thebibliography}
\end{document}